\documentclass[11pt,a4paper]{article}
\usepackage[T1]{fontenc}
\usepackage{lmodern,microtype,amsmath,amssymb,amsthm,mathtools,mathrsfs}
\usepackage[margin=27mm]{geometry}
\usepackage{enumitem,booktabs,longtable}
\usepackage[colorlinks=true,linkcolor=blue,citecolor=blue,urlcolor=blue]{hyperref}
\allowdisplaybreaks\emergencystretch=3em
\numberwithin{equation}{section}
\newtheorem{theorem}{Theorem}[section]
\newtheorem{lemma}[theorem]{Lemma}
\newtheorem{proposition}[theorem]{Proposition}
\newtheorem{corollary}[theorem]{Corollary}
\theoremstyle{definition}\newtheorem{definition}[theorem]{Definition}
\theoremstyle{remark}\newtheorem{remark}[theorem]{Remark}
\newcommand{\T}{\mathbb T}\newcommand{\Z}{\mathbb Z}
\newcommand{\R}{\mathbb R}
\newcommand{\Id}{\mathrm{Id}}
\newcommand{\diag}{\operatorname{diag}}
\newcommand{\dd}{\mathrm d}

\newcommand{\LL}{\mathcal L}\newcommand{\CC}{\mathfrak C}

\renewcommand{\AA}{\mathfrak A}

\usepackage{fancyhdr}
\hypersetup{pdftitle={Quasiperiodic tori for the periodic Zakharov system},
 pdfsubject={Internal parameters, acoustic resonances and nonlinear KAM iteration}}
\title{Quasiperiodic tori for the periodic Zakharov system}
\author{Huining Xue, Xiaoping Yuan, Jing Zhang}
\date{}
\begin{document}
\maketitle
\begin{abstract}
We construct arbitrarily small analytic quasiperiodic solutions of the
full one-dimensional periodic Zakharov system at every fixed positive
rational sound speed. For each fixed finite integer $d\ge2$, a suitable
invariant spatial sublattice supports a Cantor family with $d$ rationally
independent temporal frequencies. The parameters are internal
Schr\"odinger actions. The density is nonstationary and has frequency
rank $d-1$. The proof combines a finite weak normal form, spatial
regularization of the mixed Schr\"odinger--acoustic operator, an explicit
geometric approximate inverse, and a coupled Newton--reducibility
iteration. Finite resonant acoustic pairs are retained, while two
small-divisor thresholds control the acoustic accumulation. The
two-frequency family consists of relative travelling waves; for
$d\ge3$ the solutions are not travelling profiles with a single gauge
phase.
\end{abstract}
\tableofcontents
\clearpage

\section{Introduction}
\label{paper:introduction}
\subsection{Background and relation to earlier work}
The Zakharov system couples a dispersive complex field to a real acoustic
field. It was introduced as a model for the interaction of Langmuir
oscillations with ion-density fluctuations in a plasma
\cite{Zakharov1972}. Its two linear dispersions already suggest a
difficulty for recurrent dynamics: the Schr\"odinger frequencies grow
quadratically with the spatial Fourier index, whereas the acoustic
frequencies grow linearly. The nonlinear interaction must accommodate
both families at the same time.

The Cauchy theory and the construction of recurrent solutions address
different aspects of this interaction. Bourgain studied the periodic
Cauchy problem together with invariant measures \cite{Bourgain1994};
Takaoka established a local well-posedness theory for the
one-dimensional periodic problem \cite{Takaoka1999}. For the system on
Euclidean space, Ginibre, Tsutsumi and Velo developed a low-regularity
local theory based on space-time Fourier estimates \cite{GTV1997}.
These works provide analytical context for the coupled evolution. The
problem considered here is to select initial conditions whose entire
orbit lies on a finite-dimensional quasiperiodic torus.

Periodic travelling waves form an important class of such coherent
motions. Angulo Pava and Banquet Brango constructed periodic waves of
dnoidal type and studied their orbital stability
\cite{AnguloBanquet2011}. Hakkaev, Stanislavova and Stefanov subsequently
studied the spectral stability of these waves, removing a restriction
on perturbations that appeared in the earlier stability argument
\cite{HSS2023}. A travelling density and a rotating complex phase can
produce two temporal frequencies. Consequently, the assertion that a
solution is quasiperiodic must be distinguished from the assertion that
it is not a relative travelling wave. Theorem~\ref{nl:existence} makes
this distinction through the rank of the frequency module: the
two-frequency members of our equivariant family have the relative
travelling form, whereas the members with at least three independent
frequencies do not.

Normal-form transformations are also useful in the evolution theory
of the periodic Zakharov system. Erdo\u gan and Tzirakis proved that the
nonlinear evolution has a smoothing component relative to the linear
evolution, with a distinction between resonant and nonresonant
dispersion parameters \cite{ET2013}. Their analysis of global attractors
concerns the forced and damped equation. The relevance of that work to
the present conservative problem is its treatment of nonlinear
smoothing and resonant interactions; the existence of an attractor
does not supply the invariant tori constructed here.

Our proof uses the geometric approach to autonomous Hamiltonian PDEs
developed by Berti and Bolle \cite{BertiBolle2015}. An approximately
invariant torus is first replaced by a nearby isotropic embedding.
Symplectic coordinates adapted to that embedding separate the
tangential equations from a forced equation in the normal directions.
The task is then to invert the actual normal operator with quantitative
control. Baldi, Berti and Montalto combined this geometry with a weak
Birkhoff normal form, spatial regularization and linear reducibility
for autonomous quasilinear perturbations of KdV \cite{BBM}. Their
construction is a methodological starting point. The Zakharov system
requires separate estimates for its mixed dispersion, derivative
coupling and acoustic small divisors; the KdV theorem is not applied to
the present operator.

\subsection{The equation and the main theorem}
\label{nl:main-section}
Consider the full conservative system
\begin{equation}\label{cont:model}
 iu_t=D_x^2u+\eta u,\qquad
 \eta_{tt}+c_{\rm phys}^2D_x^2\eta
       =-c_{\rm phys}^2D_x^2|u|^2,
 \quad x\in\T=\R/(2\pi\Z),\quad D_x=|\partial_x|.
\end{equation}
The field $u$ is complex, $\eta$ is real, and both spatial wave means
vanish. There is no external forcing, damping, or adjustable multiplier.
The physical speed is fixed throughout the construction. The zero-mean
conditions are $\langle\eta\rangle_x=\langle\eta_t\rangle_x=0$.

The proof works on a closed invariant subspace; this is a restriction
on the solutions, not a change in the equation. If $M$ is a positive
integer, the substitution
\begin{equation}\label{nl:rescale-physical}
 u(t,x)=M U(M^2t,Mx),\qquad
 \eta(t,x)=M^2 N(M^2t,Mx)
\end{equation}
maps the normalized system with speed $c=c_{\rm phys}/M$ into
\eqref{cont:model}. Products, conjugation, and spatial differentiation
preserve the sublattice $M\Z$. The symbol $c$ below denotes the
normalized speed.

\begin{theorem}[Nonlinear construction at fixed rational sound speed]
\label{nl:existence}
Let $d\ge2$ be fixed and finite, and let $c_{\rm phys}=a/b>0$ be
rational in lowest terms. There are a fixed integer $M$, distinct
positive integers $k_1,\ldots,k_d$, positive analytic widths, and
$\varepsilon_0,C>0$ with the following properties.
For every $0<\varepsilon<\varepsilon_0$, put $\rho=\varepsilon^2$.
There is a compact set $\mathcal C_\varepsilon\subset[1,2]^d$ such that
\begin{equation}\label{nl:measure}
 |[1,2]^d\setminus\mathcal C_\varepsilon|\le C\rho^{1/16}.
\end{equation}
For each $\xi\in\mathcal C_\varepsilon$ the normalized equation has
real analytic profiles $\mathcal U_\varepsilon(\varphi,y;\xi)$ and
$\mathcal N_\varepsilon(\varphi,y;\xi)$, periodic in every variable,
with $\mathcal N_\varepsilon$ real and of zero spatial mean. For
every initial phase $\varphi^0\in\T^d$,
\begin{align*}
 U(t,y)&=\mathcal U_\varepsilon(\omega t+\varphi^0,y;\xi),\\
 N(t,y)&=\mathcal N_\varepsilon(\omega t+\varphi^0,y;\xi)
\end{align*}
is an exact global solution. Let $h_{12}$ denote the integrable tangential part of the degree-twelve
weak normal form constructed below. Its frequency is
\begin{equation}\label{nl:frequency}
 \omega=\nabla h_{12}(\rho\xi)
        =k^2+\rho A\xi+O(\rho^2),\qquad
 A_{ii}=0,\quad A_{ij}=\frac{c^2}{(k_i+k_j)^2-c^2}\quad(i\ne j).
\end{equation}
It is rationally independent and $A$ is invertible. On fixed positive
smaller strips, uniformly on the Cantor set,
\begin{align}
 \mathcal U_\varepsilon
 &=\varepsilon\sum_{i=1}^d\sqrt{\xi_i}
                  e^{ik_i y-i\varphi_i}+O(\varepsilon^2),
                  \label{nl:u-expansion}\\
 \mathcal N_\varepsilon
 &=\rho\sum_{i\ne j}
 \frac{c^2\sqrt{\xi_i\xi_j}}{(k_i+k_j)^2-c^2}
      e^{i(k_i-k_j)y-i(\varphi_i-\varphi_j)}
             +O(\varepsilon^3).\label{nl:n-expansion}
\end{align}
The family is Lipschitz in normalized actions, with the weighted
parameter estimates specified below. The joint temporal frequency
module has rank $d$, the density module has rank $d-1$, and
$N_t\not\equiv0$.

Scaling by \eqref{nl:rescale-physical} gives exact solutions of the
original equation, with physical frequencies $M^2\omega$ and Fourier
support in $M\Z$. Their amplitudes tend to zero in every fixed Sobolev
norm as $\varepsilon\to0$. No transverse stability assertion outside
that invariant subspace is part of this theorem.
\end{theorem}

\paragraph{Fixed choices before taking the amplitude small.}
Take $L=12$. Choose an odd prime $P>d$, $P\nmid b$, such that
$\bigl(\frac{d(d-1)}P\bigr)=-1$, and set $M=aP$, $Q=bP$,
$c=1/Q$. Such primes exist because $d(d-1)$ is not a square;
quadratic reciprocity and Dirichlet's theorem give infinitely many
allowed primes \cite{IrelandRosen}. Choose $T\ge2(L+1)^2$, take
\[
 m_i=R T^{3^{i-1}},\qquad
 R=P\ \text{if }Q\text{ is odd},\quad
 R=2P\ \text{if }Q\text{ is even},\qquad k_i=K+m_i.
\]
Choose $K\not\equiv0\pmod P$ sufficiently large for the explicit
twist, disjointness, and ellipticity inequalities in the supporting
proofs. All these conditions hold for all sufficiently large allowed
$K$. The modes, prime, and sublattice are then held fixed. Constants
may depend on these choices and on $d$; no uniform-in-$d$ claim is made.

\paragraph{Interpretation.}
The parameters are the $d$ internal Schr\"odinger actions. The acoustic
field is produced by their nonconstant density beats; an independently
excited acoustic action is not needed. The statement includes the
standard speed-one system by setting $a=b=1$ and $M=P$. It does not
assert a theorem for every irrational physical speed.

\begin{remark}[Travelling waves and frequency rank]
For $d=2$, gauge and spatial equivariance imply
$U(t,y)=e^{-i\alpha t}V(y-vt)$ and $N(t,y)=W(y-vt)$ for suitable
$\alpha,v$ and periodic profiles. Thus the density is periodic even
though the pair has two independent frequencies. For $d\ge3$, the
rank-$d$ conclusion excludes this relative travelling form. The
theorem does not address stability under perturbations outside the
chosen spatial sublattice.
\end{remark}

\subsection{The structure of the argument}
The construction has two different perturbative scales. The internal
frequencies vary by $O(\varepsilon^2)$, whereas the weighted normal
remainder, after the leading preparation, is $O(\varepsilon^3)$.
Increasing the weak normal-form order improves the invariance defect
of the approximate torus; it does not improve this entire normal
remainder to the same order. The iteration must respect this distinction.

We first choose the spatial sublattice and the tangential modes, and
then let the amplitude tend to zero. The quartic tangential Hamiltonian
provides an invertible frequency--action map. A weak normal form of
degree twelve makes the scaled initial defect $O(\varepsilon^{11})$.
The acoustic part of the quartic normal form contains finitely many
resonant pairs. We retain and diagonalize these pairs, rather than
divide by their vanishing linear divisors. Their eigenvalues enter
the subsequent arithmetic estimates.

There are two infinite-dimensional steps. Spatial regularization uses
the gap between the Schr\"odinger order two and the acoustic order one
to lower the order of the coupling. Reducibility then treats the
remaining angle-dependent operator. The latter step requires two
small-divisor constants: $\Gamma$ controls the limiting acoustic
divisors, while $\gamma$ controls the individual normal divisors.
The finite resonant core is excluded once, with a margin that also
covers all later frequency corrections.

Finally, we construct the normal inverse at each isotropized
approximate torus and use it in the geometric Newton step. The normal
diagonalization from the preceding step is retained. Consequently,
each later reducibility problem is driven by the change of the
approximate torus, which decays quadratically. This gives compatible
Cantor sets and a summable loss of both angle and spatial analyticity.

The following scales explain the choice of normal-form order:
\begin{center}
\begin{tabular}{@{}ll@{}}
\toprule
Quantity & Size or choice \\
\midrule
Internal actions & $I=\rho\xi$, $\rho=\varepsilon^2$ \\
Normal and limiting thresholds & $\gamma=\rho^{5/4}$, $\Gamma=\rho^{9/8}$ \\
Weighted normal remainder at the seed & $r_0=O(\varepsilon^3)$ \\
Scaled invariance defect at the seed & $e_0=O(\varepsilon^{11})$ \\
Geometric right inverse & $O(\varepsilon^{-3})$, with strip losses \\
Total scaled embedding correction & $O(\varepsilon^8)$ \\
Relative measure excluded & $O(\rho^{1/16})$ \\
\bottomrule
\end{tabular}
\end{center}
All constants may depend on the fixed number of frequencies, sound
speed and tangential modes. In particular, the theorem makes no
uniform assertion as the number of frequencies tends to infinity.

Sections~\ref{paper:normalforms} and~\ref{paper:regularization}
develop the finite normal form and the spatial matrix calculus.
Section~\ref{paper:arithmetic} treats the acoustic blocks and the
rational-speed arithmetic. The uniform preparation and geometric
inverse are established in Sections~\ref{paper:preparation}
and~\ref{ngi:section}; the normal reducibility theorem and its
incremental version are proved in Section~\ref{paper:reducibility}.
Sections~\ref{ni:section} and~\ref{nl:reconstruction} complete the
nonlinear iteration and reconstruct the physical fields. Exact
symplectic identities used by the geometric reduction are collected
in the appendix.

\section{Hamiltonian formulation and analytic conventions}
\label{paper:framework}

For mean-zero wave functions put
\[
 B=\sqrt{c/2}D^{1/2},\qquad
 z=(2cD)^{-1/2}\bigl(N+i(cD)^{-1}N_t\bigr).
\]
Then the exact canonical equations and Hamiltonian are
\begin{align*}
 iU_t&=D^2U+B(z+\bar z)U,& iz_t&=cDz+B|U|^2,\\
 H&=H_2+H_3,&
 H_2&=\sum_n n^2|U_n|^2+\sum_{r\ne0}c|r||z_r|^2,\\
 H_3&=\sum_{r\ne0,k}\sqrt{c|r|/2}
        (z_rU_k\bar U_{k+r}+\text{complex conjugate}).
\end{align*}
We use the complex Poisson bracket with factor $-i$. In real notation
the normal complex structure is $J=-i$ and the real inner product is
$2\operatorname{Re}\int v\bar w$. The canonical space has $U,z\in H^s$;
the corresponding physical wave spaces are $N\in H^{s-1/2}$ and
$N_t\in H^{s-3/2}$. The actual constructed profiles are analytic in
both angles and space. Conjugate variables are independent during
complexification, and the real Hamiltonian involution is preserved.

\subsection{Notation and analytic conventions}
The physical spatial variable is $x$; after the invariant-sublattice
scaling it is $y$. We use $\varphi\in\mathbb T^d$ for the torus
parameter and $\theta$ for the tangential angle coordinate in phase
space. The physical density is denoted by $\eta$, and by $N$ after
scaling. The canonical acoustic coordinate is initially denoted by
$z$. After the tangential--normal splitting, the same letter denotes
the complete normal vector, including both normal Schr\"odinger
coordinates and acoustic coordinates; block superscripts specify
the species whenever necessary.

For a periodic profile with Fourier coefficients $f_{\ell,n}$, put
\[
 \|f\|_{a,b,N_0}
 =\sum_{\ell\in\mathbb Z^d,\,n\in\mathbb Z}
 e^{a|\ell|_1+b|n|}\langle\ell,n\rangle^{N_0}|f_{\ell,n}|,
 \qquad
 \langle\ell,n\rangle=(1+|\ell|_1^2+n^2)^{1/2}.
\]
For components without a spatial variable the sum over $n$ is omitted.
We fix $N_0=64$ for the nonlinear iteration. This finite coefficient
weight is used for tame estimates; the solutions themselves are
analytic. A norm without an indicated coefficient weight has weight
zero, unless a different convention is stated locally.

For a family on a parameter set $\mathcal C\subset[1,2]^d$, the
weighted Lipschitz norm is
\[
 \|f\|^{\operatorname{Lip}(\lambda)}
 =\sup_{\xi\in\mathcal C}\|f(\xi)\|
 +\lambda\sup_{\xi\ne\xi'\in\mathcal C}
       \frac{\|f(\xi)-f(\xi')\|}{|\xi-\xi'|},
 \qquad \lambda=\gamma/\rho.
\]
We occasionally write $\|f\|^\lambda$ for this norm. The weight
$\lambda$ is unrelated to the physical density. Angle averages are
written $\langle f\rangle$; spatial integration is normalized by
$(2\pi)^{-1}$. The notation $O(\varepsilon^p)$ in profile expansions
means a bound in a fixed smaller analytic strip, uniform on the stated
parameter set. During complexification, barred coordinates are
independent; the real involution is imposed on the resulting solutions.

For clarity, the two uses of a normal transformation are kept distinct.
The finite canonical maps change the nonlinear Hamiltonian and must
be undone when reconstructing a solution. The linear conjugacies used
to invert a normal operator act on variations. They are not additional
changes of the nonlinear solution.

We shall write $\widehat H$ for the Hamiltonian after the finite
preparation and the tangential action--angle substitution. The scaled
variables and invariance equation used later are
\[
 y_{\rm act}=\rho Y,\qquad z_{\rm nor}=\varepsilon Z,\qquad
 \mathcal H_\varepsilon(\theta,Y,Z)
   =\rho^{-1}\widehat H(\theta,\rho Y,\varepsilon Z),
\]
\[
 \mathcal F(i,\kappa)=\partial_\omega i
   -X_{\mathcal H_\varepsilon}(i)+(0,\kappa,0),\qquad
 i=(\varphi+\vartheta,Y,Z).
\]
Here $\kappa\in\mathbb R^d$ is an auxiliary constant drift. Its limit
will vanish. The symbols $y_{\rm act},z_{\rm nor}$ in this preliminary
display distinguish phase-space variables from the physical spatial
coordinate; in the action--angle calculations they are abbreviated
to $y,z$.

\section{Finite normal forms and internal parameters}
\label{paper:normalforms}

\subsection{The quartic tangential Hamiltonian and its twist}
\label{sec:verified-finite-normal-form}

This finite partial normal form is valid for every positive sound speed,
including integer sound speeds. The nonlinear construction uses its
noninteger-speed refinement after the invariant-sublattice reduction.

Let $D=|\partial_x|$ on mean-zero functions on $\mathbb R/(2\pi\mathbb Z)$.
With normalized spatial integration, introduce
\[
 \pi=c^{-2}D^{-2}\eta_t,\qquad
 z_n=\frac{\eta_n}{\sqrt{2c|n|}}
       +i\sqrt{\frac{c|n|}{2}}\pi_n\quad(n\ne0).
\]
The variables $z_n,z_{-n}$ are independent complex variables, and
\[
 \eta_n=\sqrt{\frac{c|n|}{2}}(z_n+\overline{z_{-n}}).
\]
The real Hamiltonian
\[
 \left\langle |u_x|^2+\frac12\eta^2
       +\frac{c^2}{2}|D\pi|^2+\eta|u|^2\right\rangle_x
\]
becomes $H=H_2+H_3$, where
\begin{align}
 H_2&=\sum_{n\in\mathbb Z}n^2|u_n|^2
       +\sum_{n\ne0}c|n||z_n|^2,\label{verified:H2}\\
 H_3&=\sum_{r\ne0}\sum_{k\in\mathbb Z}
       \sqrt{\frac{c|r|}{2}}
       (z_r+\overline{z_{-r}})u_k\overline{u_{k+r}}.
       \label{verified:H3}
\end{align}
The bracket convention is
\[
 \{F,G\}=-i\sum_n(F_{u_n}G_{\bar u_n}-F_{\bar u_n}G_{u_n})
          -i\sum_{n\ne0}(F_{z_n}G_{\bar z_n}-F_{\bar z_n}G_{z_n}).
\]
Indeed $\eta_t=c^2D^2\pi$ and
$\pi_t=-\eta-|u|^2+\langle|u|^2\rangle_x$, so these coordinates recover
the mean-zero Zakharov system.

For $s\ge1$, write
\[
 E_s=h^s(\mathbb Z;\mathbb C)\times
          h^s(\mathbb Z\setminus\{0\};\mathbb C),\qquad
 \|q\|_{h^s}^2=\sum_n(1+n^2)^s|q_n|^2.
\]
Both Hamiltonians are continuous real analytic scalar functions on $E_s$.
For example, $\|\eta\|_2\le C_c\|z\|_{h^s}$ and
$\|u\|_\infty\le C_s\|u\|_{h^s}$ give
$|H_3|\le C_{c,s}\|z\|_{h^s}\|u\|_{h^s}^2$.

\begin{theorem}[Finite tangential normal form]
\label{thm:verified-finite-NF}
Fix $c>0$ and distinct integers $S=\{k_1,\ldots,k_d\}$, where $d\ge2$,
such that $(k_i+k_j)^2\ne c^2$ for $i\ne j$.
Let $V_3$ be the finite subsum of \eqref{verified:H3} with
$k,k+r\in S$, and set $R_3=H_3-V_3$. Let $\Pi_S$ mean restriction to
$z=0$ and $u_n=0$ for $n\notin S$, and put $I_i=|u_{k_i}|^2$.

For every $s\ge1$ there is a real analytic canonical map $\Phi$ near zero
in $E_s$, obtained as a composition of flows of finite real polynomials of
degrees three and four, such that
\begin{equation}\label{verified:finite-NF}
 H\circ\Phi=H_2+R_3+P_4+R_{\ge5},\qquad
 \Pi_SP_4=\sum_{i<j}\frac{c^2I_iI_j}{(k_i+k_j)^2-c^2}.
\end{equation}
Here $P_4$ is a continuous homogeneous quartic scalar Hamiltonian,
$|R_{\ge5}(v)|\le C\|v\|_{E_s}^5$ near zero, and
$\Phi(v)=v+O(\|v\|_{E_s}^2)$. The map changes only the $u$-coordinates
in $S$ and the $z$-coordinates in $(S-S)\setminus\{0\}$.
In particular, there is no diagonal $I_i^2$ term.
\end{theorem}

\begin{proof}
For a monomial $M$, let $\Delta(M)$ be the sum of its unbarred linear
frequencies minus the sum of its barred frequencies. Direct differentiation
gives $\{H_2,M\}=i\Delta(M)M$.
For each unordered pair $a>b$ in $S$, write
\[
 r=a-b,\quad \nu=cr,\quad \delta=a^2-b^2,\quad h=\sqrt{\nu/2},
 \quad M_+=z_ru_b\overline{u_a},\quad
 M_-=z_{-r}u_a\overline{u_b}.
\]
The pair contributes $h(M_++\bar M_++M_-+\bar M_-)$ to $V_3$.
Its divisors are $\Delta_+=\nu-\delta$ and $\Delta_-=\nu+\delta$.
Since $\delta=r(a+b)$, both are nonzero. The real finite polynomial
\[
 F_3=\sum_{a>b\,\in S}
 \left[\frac{ih}{\nu-\delta}(M_+-\bar M_+)
       +\frac{ih}{\nu+\delta}(M_--\bar M_-)\right]
\]
satisfies $\{H_2,F_3\}=-V_3$.
Its vector field is a finite-dimensional quadratic polynomial, extended
by zero on all remaining coordinates. Its time-one flow exists and is
analytic on a sufficiently small neighborhood, is canonical, and differs
from the identity by $O(\|v\|^2)$.

The Lie expansion, justified by this finite analytic flow, gives
\[
 H\circ\Phi_{F_3}^1=H_2+R_3+P_4^*+O_5,\qquad
 P_4^*=\{R_3,F_3\}+\tfrac12\{V_3,F_3\}.
\]
A wave contraction in $\{R_3,F_3\}$ leaves a Schr\"odinger factor
outside $S$. A Schr\"odinger contraction leaves two wave factors.
Therefore $\Pi_S\{R_3,F_3\}=0$.

Every pure Schr\"odinger quartic produced by the remaining bracket has
zero gauge and spatial momentum weights. It has the form
$u_au_b\bar u_p\bar u_q$ with $a+b=p+q$.
If it also commutes with $H_2$, then
$a^2+b^2=p^2+q^2$. These equalities imply $ab=pq$ and hence
$\{a,b\}=\{p,q\}$ as multisets. Thus only products of actions survive
the quartic resonance projection.

For one vertex $M$ in the displayed pair,
$\{M,\bar M\}_{\rm wave}=-i|u_a|^2|u_b|^2$. Consequently
\[
 \frac12\{h(M+\bar M),ih(M-\bar M)/\Delta\}_{\rm wave}
       =-\frac{h^2}{\Delta}|u_a|^2|u_b|^2.
\]
The two wave signs contribute the coefficient
\begin{equation}\label{verified:G}
 -h^2\left(\frac1{\nu-\delta}+\frac1{\nu+\delta}\right)
 =\frac{\nu^2}{\delta^2-\nu^2}
 =\frac{c^2}{(a+b)^2-c^2}.
\end{equation}
There is no additional multiplicity: an action-producing contraction
between two vertices with wave index $r$ forces their two Schr\"odinger
indices to agree, in the conjugate order. A diagonal action square would
require $r=0$, which is excluded.

Let $Q_4=\Pi_SP_4^*$ and let $Z_4$ be its action part just computed.
For each nonresonant monomial $q_MM$ of $Q_4-Z_4$, assign coefficient
$iq_M/\Delta(M)$ to $F_4$. This defines a real finite quartic polynomial
depending only on $u_S$, with
$\{H_2,F_4\}=-(Q_4-Z_4)$. Compose the first flow with
$\Phi_{F_4}^1$. The cubic term is unaffected in degree three, and the
quartic term becomes $P_4^*-(Q_4-Z_4)$, whose restriction is $Z_4$.
Analytic Taylor expansion yields the stated scalar remainder estimate.
\end{proof}

\begin{theorem}[Quantitative twist in every finite dimension]
\label{thm:verified-twist}
Fix $c>0$ and an integer $d\ge2$. Choose an integer
\[
 K\ge\max\{16d^2,2c\sqrt d\},\qquad k_i=K+i.
\]
Let $A_{ii}=0$ and $A_{ij}=c^2/((k_i+k_j)^2-c^2)$ for $i\ne j$, and set
\[
 \alpha=\frac{c^2}{4K^2},\qquad
 \delta_d=\frac{d-1}{4d-1}<\frac14.
\]
In decreasing order, the eigenvalues satisfy
\begin{align*}
 \alpha(d-1-\delta_d)&\le\lambda_1(A)
                        \le\alpha(d-1+\delta_d),\\
 -\alpha(1+\delta_d)&\le\lambda_j(A)
                        \le-\alpha(1-\delta_d),\qquad 2\le j\le d.
\end{align*}
In particular,
\begin{align*}
 \sigma_{\min}(A)&\ge\alpha(1-\delta_d)>3\alpha/4,\\
 \|A^{-1}\|_{2\to2}&\le[\alpha(1-\delta_d)]^{-1}
                       <16K^2/(3c^2),\\
 \operatorname{sgn}\det A&=(-1)^{d-1},\\
 |\det A|&\ge\alpha^d(d-1-\delta_d)(1-\delta_d)^{d-1}.
\end{align*}
The same conclusions hold for any distinct integer offsets
$m_i\in[0,M]$, $M\ge1$, with $k_i=K+m_i$ and
$K\ge\max\{16d\max(M,1),2c\sqrt d\}$.
\end{theorem}

\begin{proof}
For the consecutive choice, put
\[
 q_{ij}=\frac{i+j}{K}+\frac{(i+j)^2-c^2}{4K^2},\qquad i\ne j.
\]
Then $A_{ij}/\alpha=(1+q_{ij})^{-1}$ and
\[
 |q_{ij}|\le\epsilon_K:=\frac{2d}{K}
                 +\frac{d^2+c^2/4}{K^2}
 \le\frac1{8d}+\frac1{256d^2}+\frac1{16d}<\frac1{4d}.
\]
All denominators are consequently positive. With $B=A/\alpha$ and
$B_0=\boldsymbol1\boldsymbol1^T-\mathrm{Id}$, the diagonal of $B-B_0$
vanishes, and each off-diagonal entry has modulus
at most $\epsilon_K/(1-\epsilon_K)<1/(4d-1)$. Symmetry and the row-sum
bound imply $\|B-B_0\|_{2\to2}<\delta_d$.
The spectrum of $B_0$ is $d-1,-1,\ldots,-1$. Applying the min--max
principle to Rayleigh quotients perturbed by at most $\delta_d$ gives
the asserted intervals. Their product gives the determinant bound;
their distance from zero gives the inverse bound.
For general offsets, replace $i+j$ by $m_i+m_j$ and use
\[
 \epsilon_K\le\frac{2M}{K}+\frac{M^2+c^2/4}{K^2}
       \le\frac1{8d}+\frac1{256d^2}+\frac1{16d}.
\]
\end{proof}

\begin{theorem}[Diophantine selection for the integrable truncation]
\label{thm:verified-tangential-measure}
For either choice in Theorem~\ref{thm:verified-twist}, put
$\omega^{(4)}(I)=(k_i^2)_{i=1}^d+AI$.
For $\rho,\gamma>0$, $\tau>d-1$, and $Q_\rho=[\rho,2\rho]^d$, the
actions violating at least one of the inequalities
\[
 |\ell\cdot\omega^{(4)}(I)|\ge\gamma\langle\ell\rangle^{-\tau},
 \qquad 0\ne\ell\in\mathbb Z^d,
 \quad\langle\ell\rangle=(1+|\ell|_2^2)^{1/2},
\]
have measure at most
\[
 \frac{C_{d,\tau}\gamma\rho^{d-1}}{\alpha(1-\delta_d)},\qquad
 C_{d,\tau}=2\sqrt{2d}\sum_{\ell\ne0}
                         \langle\ell\rangle^{-(\tau+1)}<\infty.
\]
For fixed $\varepsilon>0$, taking $\gamma=\alpha\rho^{1+\varepsilon}$ gives relative excluded
measure at most $C_{d,\tau}\rho^\varepsilon/(1-\delta_d)$.
\end{theorem}

\begin{proof}
Write $a_0=\alpha(1-\delta_d)$. Since
$|A^T\ell|_2\ge a_0|\ell|_2$, one coordinate has magnitude at least
$a_0|\ell|_2/\sqrt d$. On every line parallel to that coordinate axis,
the bad set for this $\ell$ is an interval of length at most
$2\sqrt d\gamma\langle\ell\rangle^{-\tau}/(a_0|\ell|_2)$.
Integration in the other coordinates multiplies the bound by
$\rho^{d-1}$. Use $\langle\ell\rangle/|\ell|_2\le\sqrt2$ and sum over
$\ell\ne0$. On the dyadic shell $2^m\le|\ell|_2<2^{m+1}$ the series
is bounded by $5^d2^{m(d-\tau-1)}$, which is summable.
\end{proof}

The finite construction must be distinguished from global cubic
elimination. A cubic divisor is, up to sign,
$r(2k+r\pm c\operatorname{sgn}r)$. If $c\notin\mathbb Z$, its
absolute value is at least $\operatorname{dist}(c,\mathbb Z)|r|$, so the
global homological equation is solvable coefficientwise. If $c=N$ is a
positive integer, the pair $a=N+1$, $b=-1$ gives $a+b=N$ and a vanishing
divisor with nonzero cubic coefficient. The global equation cannot then
be solved. The selected high modes in Theorem~\ref{thm:verified-twist}
avoid this obstruction without removing resonant interactions involving
other indices.

The finite calculation identifies the internal parameters. Control of
the infinite normal operator is supplied by the global cubic step below
and the spatial regularization in Section~\ref{paper:regularization}.

\subsection{A weak normal form to any prescribed finite order}
\label{sec:verified-weak-NF}

We next extend the normalization to a prescribed finite degree.
The choice of tangential indices is allowed to
depend on the prescribed normalization order. The quadratic normal
Hamiltonian is retained throughout.

\begin{theorem}[Finite-order weak normal form]
\label{thm:verified-weak-NF}
Fix $c>0$, an integer $d\ge2$, and a finite integer $L\ge4$. Choose integers
\[
 T\ge2(L+1)^2,\qquad m_i=T^{3^{i-1}},\quad M=m_d,\qquad
 K\ge\max\{16dM,2c\sqrt d,LM^2+c+1\},
\]
and put $k_i=K+m_i$, $S=\{k_1,\ldots,k_d\}$.
Split the canonical coordinates into $t=(u_{k_i})_{i=1}^d$ and
$w=((u_n)_{n\notin S},(z_r)_{r\ne0})$, and set $I_i=|t_i|^2$.
There is a real analytic canonical map $\Psi_L$, near zero in $E_s$ for
each $s\ge1$, obtained from finite polynomial generators of degrees
$3,\ldots,L$, such that
\begin{equation}\label{verified:weak-NF}
 H\circ\Psi_L=h_L(I)+H_{2,N}(w)
                  +\sum_{j=3}^LP_{j,\ge2}(t,w)+R_{L+1}(t,w),
\end{equation}
where
\begin{align*}
 H_{2,N}(w)&=\sum_{n\notin S}n^2|u_n|^2
                         +\sum_{r\ne0}c|r||z_r|^2,\\
 h_L(I)&=\sum_i k_i^2I_i+\sum_{i<j}G_{ij}I_iI_j
                +\sum_{q=3}^{\lfloor L/2\rfloor}h_{L,q}(I),\qquad
 G_{ij}=\frac{c^2}{(k_i+k_j)^2-c^2}.
\end{align*}
Each $h_{L,q}$ is homogeneous of degree $q$ in the actions. Each
$P_{j,\ge2}$ is a continuous homogeneous scalar polynomial of degree $j$
and satisfies
\[
 P_{j,\ge2}(t,0)=0,\qquad D_wP_{j,\ge2}(t,0)=0.
\]
The scalar remainder obeys $|R_{L+1}(v)|\le C\|v\|_{E_s}^{L+1}$.
The map is tangent to the identity, changes only finitely many coordinates,
and commutes with gauge rotations and spatial translations.

Let $\omega_L=\nabla h_L$, $\alpha=c^2/(4K^2)$,
$\delta_d=(d-1)/(4d-1)$, and $a_0=\alpha(1-\delta_d)$.
For all sufficiently small $\rho>0$, $I,J\in Q_\rho=[\rho,2\rho]^d$,
\[
 |\omega_L(I)-\omega_L(J)|_2\ge\frac{a_0}{2}|I-J|_2,
 \qquad \sigma_{\min}(D\omega_L(I))\ge\frac{a_0}{2}.
\]
For $\tau>d-1$, the actions in $Q_\rho$ violating at least one inequality
\[
 |\ell\cdot\omega_L(I)|\ge\gamma\langle\ell\rangle^{-\tau},
 \qquad 0\ne\ell\in\mathbb Z^d,
\]
with constant $\gamma>0$ have measure at most
$2C_{d,\tau}\gamma\rho^{d-1}/a_0$, with $C_{d,\tau}$ defined in
Theorem~\ref{thm:verified-tangential-measure}.
\end{theorem}

\begin{proof}
For an integer vector $\ell$ with $|\ell|_1\le L$, write
\[
 q(\ell)=\sum_i\ell_i m_i,\qquad p(\ell)=\sum_i\ell_i m_i^2.
\]
If $\ell\ne0$, the polynomial
$\sum_i\ell_iX^{3^{i-1}}$ is nonzero and its coefficient absolute sum is
at most $L$. Its highest term at $X=T>L$ dominates all lower terms, so
$q(\ell)\ne0$.

If also $\sum_i\ell_i=1$ and $\ell$ is not a coordinate unit vector,
the polynomial
\[
 Q_\ell(x)=\sum_i\ell_i x_i^2-\left(\sum_i\ell_i x_i\right)^2
\]
is nonzero. Otherwise its diagonal coefficients
$\ell_i-\ell_i^2$ would force every $\ell_i\in\{0,1\}$, contradicting
the two stated conditions. Its coefficient absolute sum is at most
$L+L^2$. Substitution $x_i=X^{3^{i-1}}$ preserves distinct quadratic
monomials: the exponents $2\cdot3^{i-1}$ and
$3^{i-1}+3^{j-1}$ have distinct base-three expansions. The resulting
nonzero polynomial cannot vanish at $T>L+L^2$, by dominance of its
highest term. Therefore
\begin{equation}\label{verified:sparse-energy}
 |p(\ell)-q(\ell)^2|\ge1.
\end{equation}

Gauge and translation invariance now give a complete resonance audit for
monomials of degree at most $L$ with at most one normal factor. Let
$\ell_i$ count unbarred minus barred tangential factors.
For a pure tangential monomial these symmetries give
$\sum_i\ell_i=0$ and $\sum_i\ell_i k_i=0$, hence $q(\ell)=0$ and
$\ell=0$. Every such monomial is a product of actions.
For a monomial with exactly one normal Schr\"odinger factor, conjugate
if necessary to take that factor to be $\bar u_n$, $n\notin S$.
Then
\[
 \sum_i\ell_i=1,\qquad n=K+q(\ell),\qquad
 \Delta=\sum_i\ell_i k_i^2-n^2=p(\ell)-q(\ell)^2.
\]
The vector $\ell$ cannot be a coordinate unit vector, because that would
give $n\in S$. Thus \eqref{verified:sparse-energy} applies.
For one normal wave factor, write $\sigma=1$ for $z_r$ and $\sigma=-1$
for $\bar z_r$. Here $r\ne0$, $\sum_i\ell_i=0$, and
$q(\ell)+\sigma r=0$. Its divisor satisfies
\begin{align*}
 \Delta&=2Kq(\ell)+p(\ell)+\sigma c|r|,\\
 |\Delta|&\ge(2K-c)|q(\ell)|-LM^2
             \ge(2K-c-LM^2)|r|\ge K|r|>0.
\end{align*}

At any fixed degree, the part of a symmetry-preserving Hamiltonian with
normal degree at most one is finite. The tangential exponents have
finitely many possibilities, and momentum fixes the sole normal index.
More formally, for a continuous homogeneous polynomial $P_j$, this part
is $P_j(t,0)+D_wP_j(t,0)[w]$; testing the latter continuous linear
functional on normal coordinate vectors gives only those finitely many
indices, and density of finite-support sequences completes the argument.

We can therefore normalize inductively. At degree $j$, decompose the
current term as $Z_j+B_j+C_j$, where $Z_j=P_j(t,0)$ is action-only,
$B_j=D_wP_j(t,0)[w]$ has normal degree one, and $C_j$ has normal degree
at least two. Every divisor of $B_j$ is nonzero. Assign coefficient
$ib_M/\Delta(M)$ to the generator $F_j$ for every monomial $b_MM$ of
$B_j$. It is real, finite, symmetry-preserving, and solves
$\{H_2,F_j\}=-B_j$. Its finite-dimensional time-one flow changes the
degree-$j$ term to $Z_j+C_j$ and leaves lower degrees unchanged:
a bracket of degrees $a,j$ has degree $a+j-2$, which is at least $j+1$
when $a\ge3$. Repeating for $j=3,\ldots,L$ proves
\eqref{verified:weak-NF}, with the analytic Taylor remainder as stated.

The degree-three generator is exactly the two-tangential generator in
Theorem~\ref{thm:verified-finite-NF}, so the quartic action coefficient
is \eqref{verified:G}. The degree-four normal-linear generator changes
no pure tangential quartic, and higher-degree generators change no
quartic term. The offset version of Theorem~\ref{thm:verified-twist}
therefore gives the bound $\sigma_{\min}(A)\ge a_0$.

The higher action terms imply $D^2h_L(I)=A+B(I)$ with
$\|B(I)\|_2\le C_*\rho$ on $Q_\rho$. Choose $\rho$ small enough that
$C_*\rho\le a_0/(2\sqrt d)$. This gives the smallest singular-value
bound. Integrating $B$ on the segment from $I$ to $J$ and using the
lower singular bound for $A$ gives the claimed lower Lipschitz estimate.
For a nonzero $\ell$, fix a coordinate with
$|(A^T\ell)_j|\ge a_0|\ell|_2/\sqrt d$.
On the entire box, $\partial_{I_j}(\ell\cdot\omega_L)$ has that fixed
sign and magnitude at least $a_0|\ell|_2/(2\sqrt d)$. The slice argument
from Theorem~\ref{thm:verified-tangential-measure} thus applies with twice
its interval length, proving the stated measure bound.
\end{proof}

The order $L$ is fixed before the tangential set is chosen. This theorem
does not produce an infinite-order change of variables for a fixed set.
It also leaves the complete quadratic normal operator to be analyzed;
in particular integer-$c$ resonant cubic normal blocks have not been
removed.

This is a scalar finite-order theorem. It asserts neither normal
reducibility nor a tame vector-field estimate for its remainder, and
does not construct an invariant torus of the PDE.

\subsection{Global cubic normalization and the quadratic normal jet}
\label{sec:normal-bridge}

This section concerns the full Fourier phase space. Its analytic
canonical maps are the global inputs to the common preparation.

Let
\[
 E^s=h^s(\mathbb Z;\mathbb C)\times
 h^s(\mathbb Z\setminus\{0\};\mathbb C),\qquad
 \|a\|_{h^s}^2=\sum_n(1+n^2)^s|a_n|^2.
\]
Write \(x=(u,z)\), with independent complex wave coordinates \(z_n,z_{-n}\),
and use
\[
 \{A,B\}=-i\sum_\alpha
   (A_\alpha B_{\bar\alpha}-A_{\bar\alpha}B_\alpha),
 \qquad X_A=(-iA_{\bar u},-iA_{\bar z}).
\]
The sums extend over all the canonical coordinates.  The Hamiltonian is
\begin{align*}
 H_2&=\sum_n n^2|u_n|^2+\sum_{r\ne0}c|r||z_r|^2,\\
 H_3&=\sum_{\substack{r\ne0\\k\in\mathbb Z}}
 h_r\bigl(z_ru_k\bar u_{k+r}+\bar z_r\bar u_ku_{k+r}\bigr),
 \qquad h_r=\sqrt{c|r|/2}.
\end{align*}
Assume throughout this section that \(c>0\) is not an integer, and put
\[
 d_c=\operatorname{dist}(c,\mathbb Z),\quad
 \Delta_{r,k}=c|r|+k^2-(k+r)^2,\quad
 F_3=i\sum_{r\ne0,k}\frac{h_r}{\Delta_{r,k}}
       \bigl(z_ru_k\bar u_{k+r}-\bar z_r\bar u_ku_{k+r}\bigr).
\]

\begin{proposition}[Analytic cubic elimination with a controlled remainder]
\label{prop:global-cubic}
For every \(s>1\), the Hamiltonian vector field \(X_{F_3}\) has a real
analytic local time-one canonical flow \(\Phi\) on \(E^s\).
For sufficiently small \(\|x\|_s\), it preserves every higher Sobolev
regularity and, for \(\sigma\ge s\),
\[
 \|\Phi(x)\|_\sigma\le C_\sigma\|x\|_\sigma,\qquad
 \|\Phi(x)-x\|_\sigma\le
 C_\sigma\|x\|_s\|x\|_\sigma.
\]
There is an exact identity
\[
 (H_2+H_3)\circ\Phi=H_2+H_4+R_5,\qquad
 H_4=\tfrac12\{H_3,F_3\},
\]
where, denoting the time-\(t\) flow by \(\Phi^t\),
\[
 R_5=\frac12\int_0^1(1-t^2)
       \{\{H_3,F_3\},F_3\}\circ\Phi^t\,dt.
\]
The scalar analytic function \(R_5\) vanishes to order at least five.
The vector fields satisfy
\[
 \|X_{H_4}(x)\|_{\sigma-1/2}
 \le C_\sigma\|x\|_s^2\|x\|_\sigma,\qquad
 \|X_{R_5}(x)\|_{\sigma-1/2}
 \le C_\sigma\|x\|_s^3\|x\|_\sigma.
\]
For \(0\le m\le3\) and \(0\le j\le4\), respectively,
\begin{align*}
 \|D^mX_{H_4}(x)[h_1,\ldots,h_m]\|_{s-1/2}
 &\le C_m\|x\|_s^{3-m}\prod_\nu\|h_\nu\|_s,\\
 \|D^jX_{R_5}(x)[h_1,\ldots,h_j]\|_{s-1/2}
 &\le C_j\|x\|_s^{4-j}\prod_\nu\|h_\nu\|_s.
\end{align*}
All constants are independent of a Fourier truncation.
\end{proposition}

\begin{proof}
The divisor factors as
\[
 \Delta_{r,k}=|r|\bigl(c-\operatorname{sgn}(r)(2k+r)\bigr),
 \qquad
 |\Delta_{r,k}|\ge d_c|r|,
 \qquad
 \left|\frac{h_r}{\Delta_{r,k}}\right|
 \le\frac{\sqrt{c/2}}{d_c\sqrt{|r|}}.
\]
For \(t\ge t_0>1/2\), weighted Young and Cauchy--Schwarz inequalities give
\[
 \|a*b\|_t\le C_{t,t_0}
 \bigl(\|a\|_t\|b\|_{t_0}+\|a\|_{t_0}\|b\|_t\bigr).
\]
Indeed, use
\(\langle j+k\rangle^t\le C_t(\langle j\rangle^t+
\langle k\rangle^t)\) and
\(\|a\|_{\ell^1}\le(\sum_j\langle j\rangle^{-2t_0})^{1/2}
\|a\|_{t_0}\).
The same argument applies to a bilinear multiplier with uniformly
bounded coefficients, by taking absolute values first.

Consequently \(Q=X_{F_3}\) is a bounded quadratic vector field on every
\(E^t\), \(t>1/2\), with
\(\|Q(x)\|_t\le C\|x\|_{t_0}\|x\|_t\).
Picard iteration on a small ball gives its analytic flow for
\(|t|\le1\).  The integral equation and Gronwall's inequality give the
two asserted higher-regularity estimates.  The scalar generator is
real, and its Hessian gives
\[
 \Omega(DQ(x)h,k)+\Omega(h,DQ(x)k)=0,\qquad
 \Omega=i\sum_\alpha d\alpha\wedge d\bar\alpha.
\]
Differentiating
\(\Omega(D\Phi^t h,D\Phi^t k)\) proves canonicality.  These arguments
hold both on \(E^s\) and on \(E^{s-1/2}\).

Direct differentiation of \(H_3\) gives products of \(u\) with
\(|D|^{1/2}z\) in the Schr\"odinger component, and
\(|D|^{1/2}(u\bar u)\) in the wave component.  Since
\(s-1/2>1/2\), the convolution estimate yields
\[
 \|X_{H_3}(x)\|_{\sigma-1/2}
 \le C\|x\|_s\|x\|_\sigma.
\]
Put \(K=\{H_3,F_3\}\), \(L=\{K,F_3\}\).  The identities
\[
 X_K=DX_{H_3}Q-DQX_{H_3},\qquad
 X_L=DX_KQ-DQX_K
\]
have precisely one half derivative of loss: \(DQ\) is also bounded on
the lower space.  More explicitly,
\[
 \|DQ(x)h\|_{\sigma-1/2}
 \le C\bigl(\|x\|_s\|h\|_{\sigma-1/2}
          +\|x\|_\sigma\|h\|_{s-1/2}\bigr).
\]
Polarization and substitution therefore prove
\[
 \|X_K(x)\|_{\sigma-1/2}\le C\|x\|_s^2\|x\|_\sigma,\qquad
 \|X_L(x)\|_{\sigma-1/2}\le C\|x\|_s^3\|x\|_\sigma.
\]
The scalar brackets are continuous polynomials on \(E^s\); the
Hamiltonian pairing in \(\ell^2\) justifies their differentials.

For \(A_{r,k}=z_ru_k\bar u_{k+r}\), one has
\(\{H_2,A_{r,k}\}=i\Delta_{r,k}A_{r,k}\).  Thus
\(\{H_2,F_3\}=-H_3\), first coefficientwise and then as a continuous
scalar identity on \(E^s\).  Integrating along the flow gives
\[
 (H_2+H_3)\circ\Phi^1
 =H_2+\int_0^1 tK\circ\Phi^t\,dt
 =H_2+\frac12K+
   \frac12\int_0^1(1-t^2)L\circ\Phi^t\,dt.
\]
This is an exact identity, with no convergence assertion for an
infinite formal Lie series.

Finally,
\[
 X_{L\circ\Phi^t}(x)
   =(D\Phi^t(x))^{-1}X_L(\Phi^t(x)).
\]
The variational equation on \(E^{s-1/2}\) bounds the inverse
derivative uniformly.  At high regularity it gives
\[
 \|(D\Phi^t(x))^{-1}h\|_{\sigma-1/2}
 \le C_\sigma\bigl(\|h\|_{\sigma-1/2}
            +\|x\|_\sigma\|h\|_{s-1/2}\bigr).
\]
This proves the remainder estimate.  Its analyticity and order-four
vanishing as a vector field give the stated derivatives on a smaller
ball by differentiating the convergent analytic series.
\end{proof}

\subsubsection{The complete quartic quadratic normal operator}
\label{sec:quadratic-normal}

Fix a nonempty finite set \(S\subset\mathbb N\) of distinct indices with
\(2\min S>c\), and put \(d=|S|\).
Write \(u=v+w\), where \(v\) is supported in \(S\) and \(w\) is
supported outside \(S\).  All wave coordinates are normal.
Let \(P_2\) be the part of \(H_4\) containing exactly two normal
factors, and let \(Z_2\) be its resonant part with respect to \(H_2\).

\begin{proposition}[Bounded reduction and finite resonant blocks]
\label{prop:normal-quartic}
One has
\begin{align*}
 Z_2={}&\sum_{\substack{a\in S\\n\notin S}}
       \frac{c^2|v_a|^2|w_n|^2}{(a+n)^2-c^2}\\
 &+\sum_{\substack{a\in S\\j\ne0}}
       \frac{c|j||v_a|^2|z_j|^2}
       {(c\operatorname{sgn}j-2a)^2-j^2}\\
 &+\sum_{(a,b)\in\mathcal R}\kappa_{ab}
       \bigl(v_a\bar v_b z_{p_{ab}}z_{q_{ab}}
                    +\bar v_av_b\bar z_{p_{ab}}\bar z_{q_{ab}}\bigr).
\end{align*}
Here \(\mathcal R\) consists exactly of pairs \(a<b\) in \(S\) for
which
\[
 p_{ab}=\frac{b-a+(b^2-a^2)/c}{2},\qquad
 q_{ab}=\frac{b-a-(b^2-a^2)/c}{2}
\]
are integers.  For such a pair \(p_{ab}>0>q_{ab}\), and
\[
 \kappa_{ab}
 =h_{p_{ab}}h_{q_{ab}}
    \left(\frac1{\Delta_{p_{ab},a}}+
          \frac1{\Delta_{q_{ab},a}}\right)
 =\frac{2h_{p_{ab}}h_{q_{ab}}p_{ab}q_{ab}}
        {\Delta_{p_{ab},a}\Delta_{q_{ab},a}}\ne0.
\]
All additional resonant terms together are supported on at most
\(d(d-1)\) signed wave indices, which may be retained in one finite
block. No ellipticity assertion is made for this finite resonant block.
If \(c\) is irrational, this additional block is absent.

Every nonzero divisor occurring in \(P_2\) has modulus at least
\(\eta(c,S)>0\), uniformly in the normal indices.
There is a real quartic generator \(F_{4,2}\) satisfying
\[
 \{H_2,F_{4,2}\}=-(P_2-Z_2),\qquad
 \|X_{F_{4,2}}(x)\|_t\le C_{c,S,t}\|x\|_t^3
 \quad(t\ge0).
\]
For fixed \(v\), the normal wave components of both \(X_{P_2}\) and
\(X_{F_{4,2}}\) map \(h^t\) into \(h^{t+1}\), with norm at most
\(C_{c,S,t}|v|^2\), for every real \(t\).
Its canonical time-one flow \(\Psi\), composed after \(\Phi\), gives
\[
 (H_2+H_3)\circ\Phi\circ\Psi
 =H_2+H_4-P_2+Z_2+\widetilde R_5,\qquad
 \|X_{\widetilde R_5}(x)\|_{s-1/2}\le C\|x\|_s^4
 \quad(s>1),
\]
where the scalar analytic remainder has order at least five.
\end{proposition}

\begin{proof}
Put \(V_r^+=z_r\), \(V_r^-=\bar z_{-r}\), and
\(D_{r,k}^{\epsilon}=\epsilon c|r|+k^2-(k+r)^2\).
Both \(V_r^\epsilon\) have spatial momentum \(r\).
A wave contraction in the cubic bracket leaves four Schr\"odinger
factors; a Schr\"odinger contraction leaves two Schr\"odinger and two
wave factors.  Direct differentiation gives the latter portion of
\(H_4\) as the ordered sum
\[
 \frac12\sum_{\substack{a\in\mathbb Z,\ r,q\ne0\\
                        \epsilon,\delta=\pm1}}
 h_rh_q\left(\frac1{D_{q,a}^{\delta}}-
             \frac1{D_{q,a+r}^{\delta}}\right)
 V_r^\epsilon V_q^\delta u_a\bar u_{a+r+q}.
 \tag{*}
\]
All these monomials have zero spatial momentum and gauge weight.
The two orders of \(z_j,\bar z_j\) in (*) give the displayed
coefficient of \(|u_a|^2|z_j|^2\).
The displayed pure action coefficient is the coefficient of the
two-mode restriction in the preceding finite normal-form calculation: only
vertices with Schr\"odinger indices \(a,n\) can contribute to that
action pair.

For four Schr\"odinger factors, the equations
\(i+j=k+l\), \(i^2+j^2=k^2+l^2\) imply
\(ij=kl\) and hence equality of the two unordered pairs.
Their resonant quadratic normal terms are precisely
\(|v_a|^2|w_n|^2\).
For \(v_a\bar v_bz_p\bar z_q\), momentum gives \(p-q=b-a\).
When \(a\ne b\), its divisor satisfies
\[
 |a^2-b^2+c(|p|-|q|)|
 \ge |a-b|(a+b-c)>0.
\]
When \(a=b\), momentum forces \(p=q\).
For \(v_a\bar v_bz_pz_q\), resonance instead gives
\[
 p+q=b-a,\qquad c(|p|+|q|)=b^2-a^2.
\]
It forces \(b>a\), opposite signs for \(p,q\), and precisely the
two indices in the proposition.  On this resonance the two orders
in (*) have coefficient
\(h_ph_q(\Delta_{p,a}^{-1}+\Delta_{q,a}^{-1})\).
The equality \(\Delta_{p,a}+\Delta_{q,a}=2pq\) proves its displayed
nonzero value.  Irrational \(c\) precludes the required integral
value of \((b^2-a^2)/c\).

For uniform division, put
\[
 A_*=\max_{a,b\in S}|a^2-b^2|,\quad
 D_*=\max_{a,b\in S}|a-b|,\quad
 M_*=\max\{D_*,\lceil(A_*+1)/c\rceil\}.
\]
Every mixed divisor is \(a^2-b^2+cj\) with integer \(j\).
For opposite wave signs, \(|j|\le D_*\).
For equal wave signs, \(|j|>M_*\) makes the divisor's modulus
greater than one.  The minimum of one and the nonzero values in
the finite remaining list is positive.  Nonzero pure
Schr\"odinger divisors are nonzero integers.  Dividing each
nonresonant coefficient \(b_M\) by its divisor assigns
\(i b_M/\Delta(M)\) to \(F_{4,2}\).
Conjugate monomials have opposite divisors, so this generator is real.

Wave contractions have uniformly bounded coefficients, since
\(h_r^2/|D_{r,k}^\epsilon|\le c/(2d_c)\).
For the mixed quadratic normal part, \(a,b=a+r+q\) both belong
to \(S\), so \(r+q=b-a\) is bounded.  The denominators
\(D_{q,a}^{\delta}\) and
\(D_{q,a+r}^{\delta}
 =\delta c|q|+(b-q)^2-b^2\)
have modulus at least \(|q|^2/2\) for large \(|q|\).
Consequently (*) has coefficients \(O(\langle q\rangle^{-1})\);
the other finitely many coefficients are bounded as well.
The same estimate holds after division by a nonzero quartic
divisor.

Normal derivatives of these polynomials are finite sums of
shifts or reflected shifts of the normal sequence, with shift
size determined by two members of \(S\).  Such shifts preserve
every Sobolev weight up to a constant.  The additional
\(\langle q\rangle^{-1}\) factor proves the wave smoothing
estimate.  Tangential derivatives are bounded by
\(C|v|(\|w\|_0^2+\|z\|_0^2)\) by Cauchy--Schwarz.
These observations prove the bounded vector field on \(E^t\),
\(t\ge0\), including its tangential components.

Its analytic canonical flow exists by the same ODE and Hessian
arguments as in Proposition~\ref{prop:global-cubic}.
The new quartic part is \(H_4-P_2+Z_2\).
The exact integral remainders from composing \(H_2\) and \(H_4\)
with this quartic flow have scalar order at least six.
Their vector fields lose at most half a derivative, since the
quartic flow and its derivative act boundedly on both \(E^s\)
and \(E^{s-1/2}\).
The pullback of \(R_5\) has scalar order at least five and the
bound in Proposition~\ref{prop:global-cubic}.  Adding these
remainders proves the last assertion.
\end{proof}

The full quartic Hamiltonian is not action-only even for irrational
\(c\).  For every integer \(n>0\), (*) also gives the resonant term
\[
 \frac{cn}{n^2-c^2}
   \bigl(u_n\bar u_{-n}z_{-n}\bar z_n+
         \bar u_nu_{-n}\bar z_{-n}z_n\bigr).
\]
It has zero momentum and zero linear divisor for every \(c\).
At most one of \(n,-n\) belongs to the positive set \(S\), so this
exchange term has at least three normal factors.  It therefore
does not contradict the diagonal quadratic normal operator for
irrational \(c\).

\section{Spatial regularization of the mixed normal operator}
\label{paper:regularization}

\subsection{The operator to be regularized}
At the normalized sound speed $c$, the system is
\begin{equation}\label{model}
 iu_t=D^2u+\eta u,\qquad
 \eta_{tt}+c^2D^2\eta=-c^2D^2|u|^2,
 \qquad D=|\partial_x|,\quad x\in\T,
\end{equation}
where $c>0$ is fixed, $u$ is complex, $\eta$ is real, and both wave
means are zero. All angle variables belong to $\T^d$, with $d$ fixed
and finite. Set
\[
 B=\sqrt{c/2}\,D^{1/2},\qquad
 z=(2cD)^{-1/2}\bigl(\eta+i(cD)^{-1}\eta_t\bigr).
\]
Negative powers of $D$ act only on mean-zero wave functions. Direct
differentiation gives the exact equations
\begin{equation}\label{canonical}
 iu_t=D^2u+B(z+\bar z)u,\qquad
 iz_t=cDz+B|u|^2,
 \qquad \eta=B(z+\bar z).
\end{equation}
The operator $B$ annihilates the zero Fourier coefficient.

Let $(U,Z)(\theta,x)$ be a smooth background, not necessarily an invariant
torus, and write $N=B(Z+\bar Z)$. Thus $N$ is real and has zero spatial
mean for every angle. The exact linearization is
\begin{align}
 i\partial_\omega v&=(D^2+N)v+M_U B(w+\bar w),\label{lin-v}\\
 i\partial_\omega w&=cDw+B(M_{\bar U}v+M_U\bar v),\qquad
 \partial_\omega=\omega\cdot\partial_\theta.\label{lin-w}
\end{align}
Here $M_f$ means multiplication by $f$. It is useful to allow $U,N$ as
independent coefficient functions satisfying the indicated reality and
mean constraints. No invariance equation for them is used below.

For doubled physical fields $Y=(v,\bar v,w,\bar w)$, write
$\LL=\partial_\omega+iA$. Before a normal compression,
\begin{equation}\label{matrix}
 A=A_0+V+R=
 \begin{pmatrix}
 D^2+N&0&M_UB&M_UB\\
 0&-D^2-N&-M_{\bar U}B&-M_{\bar U}B\\
 BM_{\bar U}&BM_U&cD&0\\
 -BM_{\bar U}&-BM_U&0&-cD
 \end{pmatrix},
\end{equation}
where
\[
 A_0=\diag(D^2,-D^2,cD,-cD),\qquad
 V=\diag(N,-N,0,0).
\]
We call a matrix \emph{block diagonal} or \emph{cross} with respect to
the splitting $(v,\bar v)\oplus(w,\bar w)$, not with respect to its four
individual components. Thus $R$ is cross and has order $1/2$.

\subsubsection{Reality, Hamiltonian structure and the fixed normal space}
Set $\Sigma=\diag(1,-1,1,-1)$ and let $\CC$ exchange the conjugate
components and conjugate their physical functions. The physical
subspace is $\CC Y=Y$. Spatial adjoints at each angle satisfy
\begin{equation}\label{structure}
 A^*\Sigma=\Sigma A,\qquad \CC A\CC=-A.
\end{equation}
For example, $(M_U B)^*=BM_{\bar U}$, which checks the off-diagonal
identities. A generator satisfying
\begin{equation}\label{generator-structure}
 S^*\Sigma+\Sigma S=0,\qquad \CC S\CC=S
\end{equation}
has a real symplectic exponential: $(e^S)^*\Sigma e^S=\Sigma$.
On the physical subspace this is the usual canonical symplectic
structure in the complex Schr\"odinger and wave variables, up to an
irrelevant fixed normalization.

Fix a finite Schr\"odinger tangential set $\mathcal S\subset\Z$.
For doubled physical fields the correct normal projection is
\begin{equation}\label{projection}
 \Pi=\diag\bigl(P_{\mathcal S^c},P_{(-\mathcal S)^c},P_0,P_0\bigr),
\end{equation}
where $P_0$ removes the spatial wave mean. The reflection in the second
component is essential: $(\bar v)_n=\overline{v_{-n}}$.
The projection commutes with $A_0,\Sigma,\CC,\partial_\omega$.
Henceforth every matrix acts on $\operatorname{Ran}\Pi$, and $A,V,R$
mean their compressions. Zero extension to missing indices will be
understood in all matrix norms. Compression preserves
\eqref{structure} and the Schr\"odinger--wave block splitting.

This fixed Fourier normal space is not yet the symplectic normal bundle
of a moving approximate torus. Section~\ref{ngi:section} specifies that
remaining distinction.

\subsection{A Fourier-matrix calculus with finite losses}
For a coefficient function $f(\theta,x)$ define its weighted Wiener norm
\[
 \|f\|_{\mathcal W^s}
 =\sum_{\ell\in\Z^d,\,j\in\Z}
    \langle\ell,j\rangle^s|f_{\ell,j}|,
 \qquad \langle\ell,j\rangle=(1+|\ell|^2+j^2)^{1/2}.
\]
For matrices write $A^{ab}_\ell(n,m)$ for angle Fourier coefficients
and put $w(n,m)=(1+n^2+m^2)^{1/2}$. Define
\begin{equation}\label{matrix-norm}
 |A|_{r,s}=\sum_{\ell,j}\langle\ell,j\rangle^s
 \sup_{n-m=j}\max_{a,b}
       w(n,m)^{-r}|A^{ab}_\ell(n,m)|,
 \qquad s\ge0.
\end{equation}
An empty supremum is zero. We denote the associated spatial order class
by $\AA_r^s$. Constants absorb the four component sums. The exponent
$r$ concerns spatial order only, whereas $s$ controls angle and spatial
coefficient decay. Adjoint, reality reflection, compression, and taking
block parts preserve these norms, up to fixed component constants.
In particular,
\begin{equation}\label{initial-estimates}
 |V|_{0,s}\le C\|N\|_{\mathcal W^s},\qquad
 |R|_{1/2,s}\le C_c\|U\|_{\mathcal W^s}.
\end{equation}
The second estimate follows from the factors $|m|^{1/2}$ in $M_U B$
and $|n|^{1/2}$ in $BM_U$.

\begin{lemma}[Products, differentiation, and action on functions]
\label{calculus}
For real orders $r,t$ and $s\ge0$,
\begin{equation}\label{product}
 |AB|_{r+t,s}\le C_{r,t,s}\bigl(
 |A|_{r,s+|t|}|B|_{t,|r|}
 +|A|_{r,|t|}|B|_{t,s+|r|}\bigr).
\end{equation}
Also $|\partial_\omega A|_{r,s}\le |\omega||A|_{r,s+1}$.
If $a\ge0$ and $A\in\AA_{-a}^s$, then
\begin{equation}\label{action}
 \|\langle D_x\rangle^a Af\|_{H^s(\T^{d+1})}
 \le C_s\bigl(
 |A|_{-a,0}\|f\|_{H^s}
 +|A|_{-a,s}\|f\|_{L^2}\bigr).
\end{equation}
All bounds are uniform under Fourier truncation.
\end{lemma}
\begin{proof}
For an intermediate spatial index $k$, comparison of the weights gives
\[
 w(n,k)^r w(k,m)^t
 \le C_{r,t}w(n,m)^{r+t}
       \langle k-m\rangle^{|r|}
       \langle n-k\rangle^{|t|}.
\]
Apply this to the matrix product, take envelopes along diagonals, and
split the coefficient weight using
$\langle a+b\rangle^s\le C_s(\langle a\rangle^s+\langle b\rangle^s)$.
Convolution of the resulting nonnegative sequences in $(\ell,j)$ proves
\eqref{product}. Differentiation multiplies a coefficient by
$i\omega\cdot\ell$.

For \eqref{action},
$\langle n\rangle^a w(n,m)^{-a}\le1$.
The Fourier matrix of $\langle D_x\rangle^a A$ is consequently dominated
by the order-$-a$ envelope. Split the joint angle--space output weight
between the coefficient shift and the input index, and use Young's
$\ell^1*\ell^2\to\ell^2$ inequality. Restricting summation indices
does not increase any of these bounds.
\end{proof}

Thus order $-a$ means a gain of $a$ spatial derivatives with a two-tier
tame estimate. It asserts no gain in angle derivatives. If ordinary
Sobolev assumptions are preferred, Cauchy--Schwarz gives
\begin{equation}\label{sobolev-wiener}
 \|f\|_{\mathcal W^s}\le C_{d,b}\|f\|_{H^{s+b}},
 \qquad b>(d+1)/2.
\end{equation}
This fixed embedding margin is separate from the finite losses below.

\begin{lemma}[Exponentials at a fixed negative order]\label{exponential}
Let $\kappa>0$ and $S\in\AA_{-\kappa}^{s+\kappa}$. On a bounded
ball in its low norms, $E_t=e^{tS}$, $|t|\le1$, is well defined in the
order-zero matrix algebra. It obeys tame bounds
\begin{align}
 |E_t|_{0,s}&\le C_s(1+|S|_{0,s}),\label{exp0}\\
 |E_t-\Id|_{-\kappa,s}&\le C_{\kappa,s}|S|_{-\kappa,s+\kappa}.
 \label{expneg}
\end{align}
For fixed $\rho\le0$, conjugating $B\in\AA_\rho^s$ by $E_t$ uses
only $|B|_{\rho,s}$ and order-zero norms of $E_{\pm t}$ through level
$s+|\rho|$, with the low--high products prescribed by \eqref{product}.
\end{lemma}
\begin{proof}
At order zero, iterated convolution gives
$|S^k|_{0,s}\le C_s k^{s+1}C^k|S|_{0,s}|S|_{0,0}^{k-1}$
after harmless enlargement of $C_s$. The exponential series therefore
converges and is tame with only one high norm. Recover the negative
order from the exact identity
\[
 E_t-\Id=\int_0^t e^{\tau S}S\,\dd\tau
\]
and \eqref{product}. Two applications of that product bound prove the
conjugation assertion. In particular, we do not sum an infinite series
in successively more negative order classes, which would introduce
an unjustified infinite coefficient-regularity requirement.
\end{proof}

\subsection{An exact spatial homological equation}
Let $N_*:=\lceil16(c+1)\rceil$, $H(n,m)=\max(|n|,|m|)$, and set
\begin{equation}\label{cutoff}
 \chi(n,m)=\boldsymbol1_{\{H(n,m)\ge N_*,\,
                       |n-m|\le H(n,m)/4\}}.
\end{equation}
This sharp matrix cutoff is symmetric under exchange and simultaneous
reflection of $n,m$. Smooth symbol estimates for the cutoff are not
needed in the envelope calculus.

\begin{lemma}[Gap and retained remainder]\label{gap}
For every Schr\"odinger--wave cross entry on the support of $\chi$,
\begin{equation}\label{gap-bound}
 |\lambda_a(n)-\lambda_b(m)|\ge\tfrac16w(n,m)^2,
\end{equation}
where the four eigenvalues are $n^2,-n^2,c|n|,-c|n|$.
For any matrix $R$ of order $r$ and any $p\ge0$,
\begin{equation}\label{bad-estimate}
 |(1-\chi)R|_{r-p,s}\le C_{c,p}|R|_{r,s+p}.
\end{equation}
\end{lemma}
\begin{proof}
On the support of $\chi$, both absolute indices lie between $3H/4$
and $H$. If $n_S,n_W$ denote the Schr\"odinger and wave indices,
\[
 |\pm n_S^2\pm c|n_W||
 \ge n_S^2-c|n_W|
 \ge\tfrac9{16}H^2-cH\ge\tfrac12H^2.
\]
Since $w(n,m)^2\le3H^2$ there, \eqref{gap-bound} follows.
On the complementary set, either $H<N_*$ or $H<4|n-m|$.
Thus $w(n,m)\le C_c\langle n-m\rangle$. Multiplying the envelope
by $w^p$ proves \eqref{bad-estimate}.
\end{proof}

The retained part includes finite low-frequency blocks \emph{and}
infinitely many distant-index interactions. Exact mixed resonances
may occur in the latter. They are not divided out; their smoothing
estimate uses coefficient regularity.

For a cross Hamiltonian matrix $R$, write $R_g=\chi R$,
$R_b=(1-\chi)R$ and define the cross generator
\begin{equation}\label{Sformula}
 S^{ab}_\ell(n,m)=
 -\frac{\chi(n,m)R^{ab}_\ell(n,m)}
        {\lambda_a(n)-\lambda_b(m)}.
\end{equation}
All its block-diagonal entries are zero. Then
\begin{equation}\label{Sbounds}
 [A_0,S]=-R_g,\qquad
 |S|_{r-2,s}\le6|R|_{r,s}.
\end{equation}
The Hamiltonian identity for $R$, the symmetric cutoff and the
antisymmetric denominator give
$S^*\Sigma+\Sigma S=0$. Reality reflection changes the sign of both
$R$ and the denominator, giving $\CC S\CC=S$. Thus \eqref{Sformula}
is an exact real Hamiltonian construction, not just a principal-symbol
ansatz. It uses no divisor involving $\omega\cdot\ell$.

\subsection{The finite regularization theorem}
Let $\Lambda$ be a compact parameter set in a Euclidean space; a single
point is allowed. For a family $F$, attach a superscript $\mathrm{Lip}$
to a norm to mean its supremum plus its Lipschitz seminorm on $\Lambda$.
The same convention applies to vector frequencies, assumed to satisfy
$\|\omega\|^{\mathrm{Lip}}\le\Omega$. Fix $c$, so the cutoff and
spatial denominators do not depend on the parameter. Define
\[
 \mathcal E_s=\|U\|_{\mathcal W^s}^{\mathrm{Lip}}
                    +\|N\|_{\mathcal W^s}^{\mathrm{Lip}},\qquad
 q_J=2J^2+3J+6,\quad a_J=2J-\tfrac12.
\]
For the intended action-parameter application, use normalized variables
$I=\rho\xi$, $\xi\in[1,2]^d$. Then a seed of size
$\sqrt{\rho\xi_i}$ is also $O(\sqrt\rho)$ in the unweighted
Lipschitz norm in $\xi$. The same assertion is false for its unweighted
Lipschitz norm in the raw action $I$; a weighted norm would be needed
there. The theorem's parameter convention is part of its hypotheses.

\begin{theorem}[Finite symplectic Schr\"odinger--wave block regularization]
\label{main-theorem}
Fix $c>0$, a finite $d$, a finite tangential set $\mathcal S$, and an
integer $J\ge1$. There is $\varepsilon_0>0$, depending on these data
and $\Omega$, such that the following holds.
Suppose $N$ is real with zero spatial mean and
$\mathcal E_{q_J}\le\varepsilon\le\varepsilon_0$.
For every $s\ge0$ for which $\mathcal E_{s+q_J}<\infty$, the compressed
operator from \eqref{matrix} has an invertible real symplectic
transformation $T_J$, a product of $J$ exponentials, such that
\begin{equation}\label{normal-result}
 T_J^{-1}\LL T_J
 =\partial_\omega+i\bigl(A_0+V+K_J+Q_J\bigr).
\end{equation}
Here $K_J$ is Schr\"odinger--wave block diagonal and $Q_J$ is cross.
They satisfy
\begin{align}
 |T_J-\Id|_{-3/2,s}^{\mathrm{Lip}}
 +|T_J^{-1}-\Id|_{-3/2,s}^{\mathrm{Lip}}
 &\le C_s\mathcal E_{s+q_J},\label{Tbound}\\
 |K_J|_{-1,s}^{\mathrm{Lip}}
 &\le C_s\varepsilon\mathcal E_{s+q_J},\label{Kbound}\\
 |Q_J|_{-a_J,s}^{\mathrm{Lip}}
 &\le C_s\mathcal E_{s+q_J}.\label{Qbound}
\end{align}
The transformed spatial matrix preserves \eqref{structure}; $T_J$
preserves the physical subspace, the compressed phase space, and its
symplectic form. Constants are uniform under Fourier truncation.
No arithmetic hypothesis on $c$ or $\omega$ is used.
\end{theorem}

In particular, the acoustic block is
$\diag(cD,-cD)$ plus an order-$-1$ operator. The Schr\"odinger block
is $\diag(D^2,-D^2)+\diag(N,-N)$, compressed as above, plus an
order-$-1$ operator. Neither block is asserted to be diagonal within
its two signed components, constant in the angles, or spectrally
elliptic after including retained low-frequency couplings.

For a requested spatial gain $M\ge0$, taking
$J\ge\lceil(M+1/2)/2\rceil$, with $J\ge1$, makes $Q_J$ of order
at most $-M$. For fixed $J$, only finitely many derivatives are needed.
An ordinary Sobolev sufficient assumption is
$U,N\in H^{s+q_J+b}$, $b>(d+1)/2$, with small low norm as in
\eqref{sobolev-wiener} and corresponding parameter-Lipschitz bounds.

\subsubsection{Exact one-step identity}
Suppose the current operator is
\[
 \LL_j=\partial_\omega+i(A_0+D_j+R_j),\qquad
 D_j=V+K_j,
\]
where $D_j$ is block diagonal, $K_j$ has order $-1$, and $R_j$ is
cross of order $r\le1/2$. Initially $K_0=0$, $R_0=R$,
$r=1/2$. Apply \eqref{Sformula} to $R_j$ and set
$\kappa=2-r$, $E_t=e^{tS}$. Direct differentiation gives
\begin{equation}\label{time-conjugation}
 A_j^+=E_1^{-1}(A_0+D_j+R_j)E_1
                 -iE_1^{-1}(\partial_\omega E_1).
\end{equation}
The exact Duhamel identity is
\begin{equation}\label{duhamel}
\begin{aligned}
 A_j^+={}&A_0+D_j+R_b\\
 &+\int_0^1E_{-t}
 \bigl([D_j,S]+[R_b,S]+t[R_g,S]
                         -i\partial_\omega S\bigr)E_t\,\dd t.
\end{aligned}
\end{equation}
Indeed, $[A_0,S]=-R_g$. In the second-order integral expansion of
$E_{-1}A_0E_1$, the next commutator contributes
$-\int_0^1(1-t)E_{-t}[R_g,S]E_t\,\dd t$. Combining it with
the first-order expansion of $R_g+R_b+D_j$ gives \eqref{duhamel}.
Finally,
$E_1^{-1}\partial_\omega E_1
=\int_0^1E_{-t}(\partial_\omega S)E_t\,\dd t$.
This also explains the sign and the indispensable time-dependent term.

All identities can first be established on smooth functions. The
generator gains at least $3/2$ spatial derivatives and is bounded on
all required Sobolev levels; its exponential preserves the mixed
spatial domain
\[
 (H_x^{s+2}\oplus H_x^{s+2})
 \oplus(H_x^{s+1}\oplus H_x^{s+1}).
\]
Together with one angle derivative, or simply by using the common
smooth core and the estimates in Lemma~\ref{calculus}, this justifies
extension of \eqref{time-conjugation} as an operator identity. No
convergence of an unbounded infinite Lie series is assumed.

The full expression \eqref{time-conjugation} is Hamiltonian. In fact,
$E_1^*\Sigma E_1=\Sigma$ implies that
$E_1^{-1}\partial_\omega E_1$ is $\Sigma$-skew-adjoint, so its product
with $-i$ is $\Sigma$-self-adjoint. Reality is also preserved, because
$\CC$ conjugates $i$ and commutes with $E_1,\partial_\omega$.

\subsubsection{Block parity and order improvement}
The basic multiplication rules are
\[
 [\text{diagonal},\text{cross}]=\text{cross},\qquad
 [\text{cross},\text{cross}]=\text{diagonal}.
\]
Use \eqref{bad-estimate} with $p=2$ to retain $R_b$ at order
$r-2=-\kappa$. Split the integrand of \eqref{duhamel} into
\[
 C=[D_j,S]-i\partial_\omega S,\qquad
 B=[R_b,S]+t[R_g,S].
\]
Here $C$ is cross of order $-\kappa$, and $B$ is block diagonal
of order $2r-2\le-1$ (one may bound both $R_b,R_g$ at order $r$).

For either matrix use the exact fixed-order formula
\begin{equation}\label{parity-integral}
 E_{-t}HE_t-H=\int_0^t E_{-\tau}[H,S]E_\tau\,\dd\tau.
\end{equation}
The diagonal part of $E_{-t}CE_t$ comes from $[C,S]$, whose order is
$-2\kappa\le-3$. It therefore contributes only order $-1$ or better.
The cross part of $E_{-t}BE_t$ comes from $[B,S]$. Regarding $B$ as
order zero is sufficient to bound this at order $-\kappa$.
Consequently,
\[
 A_j^+=A_0+D_{j+1}+R_{j+1},\qquad
 D_{j+1}-D_j\in\AA_{-1},\quad
 R_{j+1}\in\AA_{r-2}.
\]
This argument uses only one extra commutator at a fixed order and
Lemma~\ref{exponential}. It avoids an infinite regularity cascade.
Every new diagonal term contains at least two factors of the initial
small data: $[R,S]$ is quadratic, and the diagonal part of the time
term requires a further commutator with $S$.

\subsubsection{Finite derivative accounting and tame induction}
At step $j=0,\ldots,J-1$, set
\[
 r_j=\tfrac12-2j,\qquad
 \kappa_j=2-r_j=\tfrac32+2j.
\]
The following table records sufficient extra coefficient indices for
that step. It counts the products from \eqref{product}, not powers of
the spatial differential operator.
\begin{center}
\begin{tabular}{@{}p{0.68\linewidth}r@{}}
\toprule
Operation & Extra indices\\
\midrule
$R_b$ at order $-\kappa_j$ & $2$\\
$[D_j,S]$ at order $-\kappa_j$ & $\kappa_j$\\
$[R_j,S]$ embedded at order $-1$ & $\kappa_j$\\
Cross part after conjugating a diagonal commutator & $2\kappa_j$\\
Diagonal part after conjugating $[D_j,S]$ & $2\kappa_j$\\
Time derivative and its diagonal extraction & $\kappa_j+1$\\
Retained-part products, if estimated at improved order & $\kappa_j+2$\\
\bottomrule
\end{tabular}
\end{center}
For instance, $[R_j,S]$ at its natural order $2r_j-2$ costs
$\kappa_j$ indices of $R_j$, because $|r_j|\le\kappa_j$.
Its cross conjugation is estimated using
$[[R_j,S],S]$, treating the first bracket as order zero. This requires
that bracket at level $s+\kappa_j$, hence $R_j$ at level
$s+2\kappa_j$. Conjugating a fixed negative-order matrix uses extra
indices of $S$ through Lemma~\ref{exponential}, with no additional
indices of the matrix being conjugated.
For diagonal conjugates, commutators of order below $-1$ are first
embedded into the order-$-1$ class; their unnecessarily stronger
negative order is not used to increase the coefficient budget.

Thus $p_j:=\lceil2\kappa_j+2\rceil=5+4j$ is a sufficient one-step
allowance. Its sum is
\[
 \sum_{j=0}^{J-1}p_j=2J^2+3J.
\]
The additional six indices in $q_J$ safely cover the finite product
$T_J=e^{S_0}\cdots e^{S_{J-1}}$, its inverse, recovery of their
order $-3/2$, and integer rounding. This is not an optimal loss.

The product bounds place at most one factor at the high regularity
level, with the other factors at controlled low levels. The
order-zero exponential estimates have the same property. By induction,
and by choosing $\varepsilon_0$ sufficiently small for the finitely
many low-level bounds, these give \eqref{Tbound}--\eqref{Qbound}.
The extra small factor in \eqref{Kbound} follows from the quadratic
observation at the end of the previous subsection. The coefficient
norms of $\omega$ multiply the time-derivative bounds; no inverse power
of a Diophantine constant occurs.

Finally, take a parameter difference in the exact formulas. The
product and exponential estimates obey the same low--high bounds
with Lipschitz norms, and
\[
 |\partial_{\omega(\lambda)}S(\lambda)
       -\partial_{\omega(\lambda')}S(\lambda')|_{r,s}
 \le |\omega(\lambda)|\,|S(\lambda)-S(\lambda')|_{r,s+1}
 +|\omega(\lambda)-\omega(\lambda')|\,|S(\lambda')|_{r,s+1}.
\]
This proves the claimed parameter estimates. Every cutoff,
convolution estimate and exponential bound is uniform for finite
sections. For preservation of the structural identities, take
symmetry-preserving Fourier truncations. The estimates pass to the
full operator by density. This completes the proof of
Theorem~\ref{main-theorem}.

\section{Acoustic resonances and rational-speed arithmetic}
\label{paper:arithmetic}

\subsection{Retained acoustic pairs}
The invariant-sublattice reduction avoids cubic resonances in the phase
space used to construct the solution. If $(U,N)$ solves the Zakharov
system at sound speed $c'=1/M$, then
\[
 u(t,x)=M U(M^2t,Mx),\qquad
 \eta(t,x)=M^2N(M^2t,Mx)
\]
solves the original speed-one system. The fields have period $2\pi/M$
and hence also period $2\pi$ in $x$. The subspace of spatial modes in
$M\mathbb Z$ is invariant. A torus in that subspace is a solution of
the full original PDE, although its transverse stability in the full
space is a different question.

For the pair calculation take $c=1/Q$, where $Q\ge3$ is fixed.
If $Q$ is even, take all offsets even, as in the main construction.
Let $m_1<\cdots<m_d$ be any fixed distinct nonnegative integer offsets,
and let $k_i=K+m_i$. This includes the sparse offsets of the
finite-order weak normal form. The large translation $K$ is chosen
after the offsets.

For each pair $a=K+\alpha<b=K+\beta$ put
$\delta=\beta-\alpha$ and $s=\alpha+\beta$. Its quartic resonant
wave indices are
\begin{equation}\label{rc-pq}
 p_{ab}=QK\delta+\frac{\delta(1+Qs)}2,\qquad
 q_{ab}=-QK\delta+\frac{\delta(1-Qs)}2.
\end{equation}
They are integers: for odd $Q$, use $s\equiv\delta\pmod2$;
for even $Q$, the gap $\delta$ is even by the choice of offsets. For sufficiently large $K$, $p_{ab}>0>q_{ab}$.

\begin{proposition}[Disjoint quartic wave-pair blocks]
For sufficiently large $K$, all the signed indices $p_{ab},q_{ab}$
over unordered tangential pairs are distinct. For example, if
$0\le m_i\le M_0$, then $K\ge4(M_0+1)^2$ suffices for this assertion.
\end{proposition}
\begin{proof}
For unequal gaps, the leading terms $QK\delta$ differ by at least
$QK$, whereas the absolute value of either lower-order term in
\eqref{rc-pq} is at most $M_0(1+2QM_0)/2$. The stated bound separates
them. For equal gaps, equal $p$ (or equal $q$) forces equal sums,
and sum and difference determine the same unordered pair. Positive
and negative signed indices cannot collide. The same bound ensures
their asserted signs.
\end{proof}

The quartic coefficients needed for these blocks are
\[
 A_{ii}=0,\qquad
 A_{ij}=\frac{c^2}{(k_i+k_j)^2-c^2}\quad(i\ne j),
\]
\[
 C(k,n)=\frac{c|n|}{(c\operatorname{sgn}n-2k)^2-n^2},
\]
and, with $\Delta_{r,a}=c|r|+a^2-(a+r)^2$,
\[
 \kappa_{ab}
 =\frac{2h_{p_{ab}}h_{q_{ab}}p_{ab}q_{ab}}
        {\Delta_{p_{ab},a}\Delta_{q_{ab},a}}.
\]
These denominators are nonzero since $c=1/Q$ is not an integer.
The quartic tangential frequencies are
$\omega^{(4)}_i=k_i^2+(AI)_i$.

The pair term is
\[
 \kappa_{ab}\sqrt{I_aI_b}
   (e^{i(\theta_b-\theta_a)}z_pz_q+\mathrm{c.c.}).
\]
Because the pairs are disjoint, the changes
$z_p=e^{-i(\theta_b-\theta_a)}y_p$, $z_q=y_q$ can be performed
independently and are $2\pi$-periodic in every angle.
Their canonical action lift is
$I_{\rm old}=I_{\rm new}-\partial_\theta(\theta_b-\theta_a)|y_p|^2$
for each disjoint pair, with the contributions summed over pairs.
This produces the frequency correction $-(\omega_b-\omega_a)$ in
the first diagonal entry, as also follows directly from the linear
equations.
In the convention $u_k=\sqrt{I_k}e^{-i\theta_k}$, a spatial
translation sends $\theta_k$ to $\theta_k-kh$. The new momentum label
of $y_p=e^{i(\theta_b-\theta_a)}z_p$ is therefore
$p-(b-a)=-q$, exactly the label of $\bar z_q$. This makes the subsequent
Bogoliubov mixing translation-compatible. These new labels must be
used in later momentum selection rules; retaining the old label $p$
would give incorrect Melnikov conditions.

Let
\[
 a_{ab}=cp+\sum_j C(k_j,p)I_j-(\omega_b^{(4)}-\omega_a^{(4)}),
 \qquad b_{ab}=c|q|+\sum_j C(k_j,q)I_j,
\]
\[
 D_{ab}=a_{ab}+b_{ab}=\sum_j B_{ab,j}I_j,\quad
 B_{ab,j}=C(k_j,p)+C(k_j,q)-(A_{bj}-A_{aj}),\quad
 g_{ab}=\kappa_{ab}\sqrt{I_aI_b}.
\]
The resonant relation $cp+c|q|=b^2-a^2$ was used in the formula for
$D_{ab}$. On $(y_p,\bar y_q)$ the constant matrix is
\begin{equation}\label{rc-block}
 \begin{pmatrix}a_{ab}&g_{ab}\\-g_{ab}&-b_{ab}\end{pmatrix}
 =\frac{a_{ab}-b_{ab}}2\operatorname{Id}
 +\begin{pmatrix}D_{ab}/2&g_{ab}\\-g_{ab}&-D_{ab}/2\end{pmatrix}.
\end{equation}

\begin{proposition}[Strict ellipticity of the retained quartic blocks]
Fix the offsets and $d$. For sufficiently large $K$, every matrix
\eqref{rc-block} is symplectically diagonalizable with real distinct
eigenvalues for every positive action vector $I$. Uniformly on
$I=\rho\xi$, $\xi\in[1,2]^d$, its eigenvalue gap is bounded below
by a positive constant times $\rho/K$, and its diagonalizing matrix
and normalized-parameter derivatives remain bounded independently
of $\rho>0$.
\end{proposition}
\begin{proof}
The following expansions hold for any fixed $0<c<1/2$, whenever the
pair indices are integers. Put
\[
 d_\delta=\frac{2c^2\delta}{\delta^2-4c^2}>0.
\]
For the fixed offsets and $K\to\infty$,
\begin{equation}\label{rc-asymptotic}
 B_{ab,j}=-\frac{d_\delta}{K}+O(K^{-2}),\qquad
 \kappa_{ab}=-\frac{d_\delta}{2K}+O(K^{-2}),
\end{equation}
uniformly over the finitely many pairs and $j$.
Here is a direct check of the constants. Write $P=\delta/c$.
Then $p=PK+O(1)$, $|q|=PK+O(1)$, and $k_j=K+O(1)$, so
\[
 C(k_j,p)=C(k_j,q)
 =-\frac{c^2\delta}{\delta^2-4c^2}\frac1K+O(K^{-2}).
\]
The equality here means equality of the displayed leading terms,
not equality of the exact coefficients.
Also $A_{bj}-A_{aj}=O(K^{-2})$, including the diagonal positions.
For the pair coefficient,
\[
 \Delta_{p,a}=-P(P+2)K^2+O(K),\qquad
 \Delta_{q,a}=-P(P-2)K^2+O(K),
\]
\[
 h_ph_q=\delta K/2+O(1),\qquad pq=-P^2K^2+O(K).
\]
Their substitution yields
$\kappa_{ab}=-\delta/(P^2-4)K^{-1}+O(K^{-2})$, which is exactly
the second formula in \eqref{rc-asymptotic}.

There is an explicit finite check for a chosen $K$: require, for all
the pairs and indices $j$,
\begin{equation}\label{rc-finite-check}
 \left|\frac{K B_{ab,j}}{d_\delta}+1\right|\le\frac15,
 \qquad
 \left|\frac{2K\kappa_{ab}}{d_\delta}+1\right|\le\frac15.
\end{equation}
The expansions prove that these finitely many inequalities hold for
all sufficiently large $K$. They may be checked directly without
an asymptotic inference at any particular proposed $K$.
Writing $\mathcal M=\sum_jI_j$, they imply
\[
 D_{ab}<0,\qquad
 |D_{ab}|\ge\frac{4d_\delta}{5K}\mathcal M,\qquad
 |g_{ab}|\le\frac{3d_\delta}{5K}\sqrt{I_aI_b}.
\]
Since $\mathcal M\ge I_a+I_b\ge2\sqrt{I_aI_b}$,
\begin{equation}\label{rc-ratio}
 \frac{2|g_{ab}|}{|D_{ab}|}\le\frac34.
\end{equation}
Thus $\beta_{ab}=\sqrt{D_{ab}^2/4-g_{ab}^2}$ is real and
$2\beta_{ab}\ge(\sqrt7/4)|D_{ab}|$.
On the normalized action box this gives the explicit lower bound
\[
 2\beta_{ab}\ge\frac{\sqrt7\,d\,d_\delta}{5K}\rho.
\]
The eigenvalues are $(a_{ab}-b_{ab})/2\pm\beta_{ab}$.

For completeness, set
\[
 P_{ab}=\begin{pmatrix}\cosh\chi&\sinh\chi\\
                          \sinh\chi&\cosh\chi\end{pmatrix},
 \qquad \tanh(2\chi)=-\frac{2g_{ab}}{D_{ab}}.
\]
Then $P_{ab}^*\diag(1,-1)P_{ab}=\diag(1,-1)$, and its conjugation
diagonalizes the traceless part of \eqref{rc-block}. The product of
its norm and inverse norm is at most $\sqrt7$, by \eqref{rc-ratio}.
Together with the conjugate block this is a real canonical
Bogoliubov transformation. The ratio $g_{ab}/D_{ab}$ is independent
of $\rho$ after $I=\rho\xi$, and is smooth on the compact normalized
action box with denominator bounded away from zero. Its derivatives,
and those of $P_{ab}$, are consequently bounded independently of
$\rho$. This proves the proposition.
\end{proof}

The phase rotations and the constant Bogoliubov transformations are
finite-dimensional bounded operations in the normal variables.
Their dependence on $K$ and the fixed tangential set is permitted.
The construction is compatible with arbitrarily sparse fixed offsets:
choose those offsets first, then enlarge $K$ to satisfy both the
weak-normal-form bounds and \eqref{rc-finite-check}.

\subsubsection{Selection rules at zero angle index}
Momentum conservation is essential when imposing second Melnikov
conditions. In the diagonal quartic model, for $n>0$,
\[
 \Omega^W_n-\Omega^W_{-n}
 =\frac{8c^2\sum_i k_iI_i}{n^3}+O(|I|n^{-5}).
\]
Thus requiring $|\Omega^W_n-\Omega^W_{-n}|\ge\gamma>0$ at zero
angle index for every $n$ would exclude every action. At zero angle
index the corresponding off-diagonal monomial is forbidden by
momentum conservation. A viable scheme must preserve that selection
rule or use blocks; abstract symplecticity alone is insufficient.

\subsection{Arithmetic of the finite rational-speed wave blocks}

Retain the notation and sufficiently large translated tangential set
$k_i=K+m_i$ from the quartic-block construction, with $c=1/Q$
for a fixed integer $Q\ge3$ and integral pair indices,
$d\ge2$, and fixed distinct nonnegative offsets. All assertions below
refer to the explicit quartic reference. Its higher-order corrections
are controlled by the reducibility estimates in Section~\ref{paper:reducibility}.

For an unordered pair $a<b$, write
\[
 p=\frac{(b-a)(a+b+c)}{2c},\qquad
 q=-\frac{(b-a)(a+b-c)}{2c},\qquad r=-q>0,
\]
and
\[
 T_{ab}(I)=\frac{a_{ab}(I)-b_{ab}(I)}2,
 \qquad Q_{ab}(I)=\frac{(B_{ab}\cdot I)^2}4-
                         \kappa_{ab}^{\,2}I_aI_b,
 \qquad \beta_{ab}=\sqrt{Q_{ab}}.
\]
Here the symbols $a_{ab},b_{ab}$ denote the block diagonal entries,
while $a,b$ in subscripts denote tangential modes. The previously proved
ellipticity estimates give $B_{ab,j}<0$, $Q_{ab}>0$ on the positive
action cone, and $\beta_{ab}(\rho\xi)\ge c_{ab}\rho$ for
$\xi\in[1,2]^d$.

\subsubsection{Canonical eigenfrequencies and the changed momentum labels}
Because $D_{ab}=B_{ab}\cdot I<0$, the canonical diagonalizer connected
to the identity assigns the two new canonical coordinates $P_{ab},Q_{ab}$
the frequencies
\begin{equation}\label{ba-canonical}
 \Omega^P_{ab}=T_{ab}-\beta_{ab},\qquad
 \Omega^Q_{ab}=-T_{ab}-\beta_{ab}.
\end{equation}
Their spatial momentum labels are respectively $r$ and $-r$; both
have gauge charge zero. Their leading frequencies are $-cr$ and $cr$.
Indeed the block on $(P_{ab},\overline{Q}_{ab})$ has eigenvalues
$T_{ab}-\beta_{ab}$ and $T_{ab}+\beta_{ab}$.

The label $r$ is also carried by the unmodified wave coordinate $z_r$.
This multiplicity must not be ignored. For large $K$, however, $r$ is
not one of the positive removed indices $p_{a'b'}$. To see this, unequal
pair gaps have different leading terms $MK\delta$. Equal gaps would
require, in offset notation, $M(s'-s)=2$, impossible for integer sums.
The distinct pairs have distinct positive $r$ labels. Thus there are
precisely the stated finite label multiplicities, and the infinite wave
tail is unchanged.

\subsubsection{The quadratic radicals have distinct square classes}
For brevity write $B=B_{ab}$ and $\kappa=\kappa_{ab}$. The symmetric
matrix of $Q_{ab}$ has entries $B_iB_j/4$, except that its two
$(a,b)$ off-diagonal entries are decreased by $\kappa^2/2$.
The finite ellipticity checks imply
\[
 B_aB_b\ge\frac{16d_\delta^2}{25K^2},\qquad
 \kappa^2\le\frac{9d_\delta^2}{25K^2}.
\]
For $d=2$, its determinant is
\[
 \det Q_{ab}=\frac{\kappa^2(B_aB_b-\kappa^2)}4>0.
\]
Its diagonal entries are positive, so it is a positive definite binary
quadratic form. It is therefore irreducible over $\mathbb R$.
For $d\ge3$, choose $j\notin\{a,b\}$. The principal minor on
$\{a,b,j\}$ has determinant
\[
 -\frac{\kappa^4 B_j^2}{16}\ne0.
\]
Thus $Q_{ab}$ has rank at least three. A homogeneous quadratic which
is a product of two linear forms has rank at most two, so $Q_{ab}$ is
again irreducible over $\mathbb R$ (in fact also over $\mathbb C$).

The large-$K$ coefficients give
\begin{equation}\label{ba-limit-form}
 \frac{4K^2}{d_\delta^2}Q_{ab}(I)
   =\left(\sum_j I_j\right)^2-I_aI_b+O(K^{-1})|I|^2.
\end{equation}
The limiting quadratic forms associated with distinct unordered pairs
are not proportional: all their squared-variable coefficients equal
one, while the coefficient of the indicated mixed monomial differs.
Since there are finitely many pairs, their exact quadratic forms are
also pairwise nonproportional for all sufficiently large $K$.

Consequently the square classes of the $Q_{ab}$ are independent in
$\mathbb R(I_1,\ldots,I_d)^*/\mathbb R(I_1,\ldots,I_d)^{*2}$.
Indeed, in a product of any nonempty subset, each corresponding
irreducible polynomial occurs with odd multiplicity. Unique
factorization precludes that product from being a square of a rational
function. In particular, neither one radical nor a nontrivial sum of
two distinct radicals can be a rational function of the actions.
This last assertion can alternatively be proved directly by squaring
twice: a proposed identity $L+\alpha\sqrt{Q_1}+\beta\sqrt{Q_2}=0$
with nonzero constants $\alpha,\beta$ would imply a square relation
between the two distinct irreducible factors.

\subsubsection{The only radical cancellation: a same-pair trace}
The radical parts in \eqref{ba-canonical} have the same sign. Thus
the cross-coordinate cancellation is
\[
 \Omega^P_{ab}-\Omega^Q_{ab}=2T_{ab},
\]
whereas their sum is $-2\beta_{ab}$ and is bounded away from zero
by a positive constant times $\rho$ on the normalized action box.

Let $v=e_b-e_a$ in tangential coordinate notation, and let
$C_p=(C(k_j,p))_j$, $C_q=(C(k_j,q))_j$. A selected same-pair trace
divisor has action gradient
\begin{equation}\label{ba-trace-gradient}
 L=A\ell+\sigma(C_p-C_q-Av),\qquad \sigma\in\{1,-1\},
 \qquad \boldsymbol1\cdot\ell=0.
\end{equation}
The momentum condition is $k\cdot\ell+2\sigma r=0$, but the
following nonvanishing proof needs only the gauge condition.

For fixed pair gap $\delta=b-a$, put $P=\delta/c$ and
\[
 a_0=\frac{c^2}{4},\qquad
 E_\delta=\frac{c\delta(12+P^2)}{(4-P^2)^2}>0.
\]
Direct expansion gives
\begin{equation}\label{ba-trace-asymptotic}
 A=\frac{a_0}{K^2}(\boldsymbol1\boldsymbol1^T-\mathrm{Id})
                  +O(K^{-3}),\qquad
 C_p-C_q=\frac{E_\delta}{K^2}\boldsymbol1+O(K^{-3}).
\end{equation}
Here is a check of the second coefficient. Write
$p=PK+p_0$, $r=PK+r_0$, so $p_0-r_0=\delta$.
The coefficients of $K$ in the two denominators defining $C_p$ and
$C_q$ differ by $-8c-2P\delta$. Therefore the coefficient of
$K^{-2}$ in their difference is
\[
 c\left[\frac\delta{4-P^2}
        +\frac{P(8c+2P\delta)}{(4-P^2)^2}\right]
 =E_\delta.
\]

The first expansion shows that $A$ is invertible for large $K$.
Let $w=A^{-1}\boldsymbol1$. Then
\[
 w=\frac{K^2}{a_0(d-1)}\boldsymbol1+O(K),\qquad
 w\cdot(C_p-C_q)=\frac{dE_\delta}{a_0(d-1)}+O(K^{-1})>0.
\]
Since $A$ is symmetric, $w\cdot A\ell=\boldsymbol1\cdot\ell=0$
and $w\cdot Av=\boldsymbol1\cdot v=0$. Pairing
\eqref{ba-trace-gradient} with $w$ consequently proves $L\ne0$,
uniformly over all selected integer $\ell$. This rules out an
identically zero same-pair trace divisor.

\begin{proposition}[No action identities involving a retained block]
For all sufficiently large $K$, every unrestricted first divisor
involving a block eigenfrequency, and every gauge- and
momentum-selected second divisor involving at least one such
eigenfrequency, has a nonzero action-dependent part, except for a
normal coordinate paired with its own conjugate, whose divisor is
$\ell\cdot\omega$. The latter is nonconstant when $\ell\ne0$,
and is the retained diagonal action when $\ell=0$.
\end{proposition}
\begin{proof}
An occurrence of one uncanceled radical cannot be canceled by the
affine part. Two distinct block radicals cannot cancel by their
independent square classes. Two occurrences of the same radical
either reinforce, cancel by pairing one coordinate with itself, or
give the same-pair trace just treated. In the self-pair case $A$ is
invertible and hence $A\ell\ne0$ for $\ell\ne0$.
\end{proof}

At zero angle index this classification is especially concrete.
Selected block-containing second divisors are retained coordinate
actions; the same-pair sum $-2\beta_{ab}$; or interactions between
a block coordinate and $z_r$, whose leading frequencies are
$\pm2cr$ and hence are safe. Different pairs have different positive
labels $r$ and cannot interact at $\ell=0$. A mixed Schr\"odinger/wave
term is excluded there by gauge charge. First block frequencies have
nonzero leading frequencies $\pm cr$. Thus no additional
$\ell=0$ obstruction is hidden by the finite multiplicity of labels.

\subsubsection{A finite-core sublevel bound of order at most four}
For normalized actions $I=\rho\xi$, each block frequency is its
constant part plus $\rho$ times a fixed smooth homogeneous function
of $\xi$. For a finite collection of reference divisors whose
constant parts vanish, write their normalized action part as $f(\xi)$.
The proposition proves $f\not\equiv0$.

If $f=L+\alpha\sqrt Q$, its algebraic norm is the nonzero polynomial
$L^2-\alpha^2Q$, of degree at most two. If
$f=L+\alpha\sqrt{Q_1}+\beta\sqrt{Q_2}$ with distinct radicals,
its algebraic norm is
\[
 \mathcal P_f=(L^2-\alpha^2Q_1-\beta^2Q_2)^2
                      -4\alpha^2\beta^2Q_1Q_2,
\]
a nonzero polynomial of degree at most four. The affine cases have
degree one. On $[1,2]^d$ all the other algebraic conjugate factors
are bounded. Hence $|f|<h$ implies $|\mathcal P_f|<C_fh$.

For completeness, a nonzero polynomial $P$ of degree $m\le4$ satisfies
\[
 |\{\xi\in[1,2]^d:|P(\xi)|<h\}|\le C_P h^{1/m}
 \qquad(0<h\le1).
\]
Choose a line direction on which its highest homogeneous component
is nonzero. On every parallel line, the leading coefficient is a
fixed nonzero number. Factoring the resulting univariate polynomial
over $\mathbb C$, the inequality $|P|<h$ forces distance to at least
one of its at most $m$ roots to be at most a constant times $h^{1/m}$.
The real length of this sublevel set is at most a constant times
$h^{1/m}$. Integration over the bounded orthogonal projection of
the cube proves the claim.

Thus a finite collection of block-containing reference resonances
has the explicit bound
\begin{equation}\label{ba-sublevel}
 |\{\xi\in[1,2]^d:|f(\xi)|<h\}|\le C h^{1/4}.
\end{equation}
The constant depends on the fixed tangential set and $K$, not on
$\rho$. A divisor with nonzero constant part in this finite collection
is instead automatically safe for sufficiently small $\rho$.

There are only finitely many block-containing tuples with bounded
$\ell$: there are finitely many blocks, and selected momentum fixes
the index of a second unmodified normal coordinate. For unrestricted
first divisors with a block coordinate, the same statement is immediate.
For large $|\ell|$, the gradients of all normal frequencies on the
normalized cube are uniformly bounded, while $|A\ell|$ grows
linearly in $|\ell|$. Choosing a coordinate of $A\ell$ gives a
fixed-sign derivative on the whole cube once $|\ell|$ is large enough.
Thus ordinary first-order slab estimates treat this remaining tail.
No unbounded R\"ussmann order is required for this finite block part.

The block calculation must be combined with a separate nonidentity
argument for unmodified scalar frequencies. This is supplied by the
prime-sublattice construction below. For the finite block core, stability
under later frequency corrections is obtained by enlarging the reference
sublevel sets by a uniform error bound; no higher parameter derivatives
of the nonlinear corrections are needed.

\subsection{A prime-sublattice arithmetic lemma}

Let $P\ge3$ be a prime which does not divide $d$, and let $c=1/P$.
The sufficient choice $P>d$ is convenient. The tangential indices are
integers. Put $\mathscr R=\mathbb Z_{(P)}$, the ring of rational
numbers whose reduced denominators are not divisible by $P$, and
write $v_P$ for its valuation. All coefficients below belong to this
ring, because their displayed denominators are units modulo $P$.

For the affine quartic coefficients,
\[
 A_{ij}=\frac1{P^2(k_i+k_j)^2-1}\quad(i\ne j),\qquad A_{ii}=0,
 \qquad (g_n)_i=\frac1{P^2(k_i+n)^2-1},
\]
\[
 (b_n)_i=\frac{P|n|}
 {(\operatorname{sgn}n-2Pk_i)^2-P^2n^2},\qquad n\ne0,
\]
one has
\begin{equation}\label{pa-basic}
 A=\mathrm{Id}-\boldsymbol1\boldsymbol1^T+P^2R_A,
 \qquad g_n\equiv-\boldsymbol1\pmod{P^2},\qquad
 b_n\equiv0\pmod P,
\end{equation}
where the entries of $R_A$ lie in $\mathscr R$.

Consider an action gradient of a first or second scalar normal divisor,
\[
 G=A\ell+\sum_{h=1}^{q}\sigma_h v_{a_h,n_h},\qquad q=1,2,
 \quad v_{S,n}=g_n,\quad v_{W,n}=b_n,
\]
subject to
\[
 \boldsymbol1\cdot\ell+\sum_h\sigma_h\mathsf q_{a_h}=0,
 \qquad k\cdot\ell+\sum_h\sigma_h n_h=0,
 \qquad \mathsf q_S=1,\quad\mathsf q_W=0.
\]
Modulo $P$, the gauge rule and \eqref{pa-basic} give
\begin{equation}\label{pa-modp}
 G\equiv\ell\pmod P.
\end{equation}

\begin{lemma}[Selected affine gradients at reciprocal prime speed]
For every nonzero $\ell\in\mathbb Z^d$, every selected first or
second scalar divisor has $G\ne0$. This conclusion is uniform over
all integer normal indices and uses no genericity in the sound speed.
\end{lemma}
\begin{proof}
If the total normal Schr\"odinger charge is $\pm1$ or $\pm2$, then
$G=0$ would imply $\ell\equiv0\pmod P$, contrary to its component
sum being $\mp1$ or $\mp2$. This covers a first Schr\"odinger divisor,
a mixed second divisor, and a same-sign second Schr\"odinger divisor.

For a first wave divisor, $\boldsymbol1\cdot\ell=0$ and
$\sigma n=-k\cdot\ell$. If $s=\min_i v_P(\ell_i)<\infty$,
then $v_P(n)\ge s$, so $v_P((b_n)_i)\ge s+1$.
Equation \eqref{pa-basic} now reads $G=\ell$ modulo $P^{s+1}$,
contradicting $G=0$.

For a Schr\"odinger difference, the gauge rule again gives
$\boldsymbol1\cdot\ell=0$, and momentum gives
$v_P(n-m)\ge s$. The exact difference of the rational expressions
for $g_n$ and $g_m$ is divisible by $P^2(n-m)$ in $\mathscr R$.
Consequently $G=\ell$ modulo $P^{s+2}$, another contradiction.

It remains to treat two wave factors, with arbitrary temporal signs
$\sigma,\tau$ and arbitrary nonzero signed spatial indices $n,m$.
Define
\[
 T_1=\sigma n+\tau m=-k\cdot\ell,
 \qquad T_0=\sigma|n|+\tau|m|.
\]
In particular $v_P(T_1)\ge s$ and
$\boldsymbol1\cdot\ell=0$.

The following exact decomposition controls both spatial-sign cases.
For a fixed tangential index $k_i$, set
\[
 D_i(x)=1+P^2(4k_i^2-x),\qquad
 U_i(x)=\frac{D_i(x)}{D_i(x)^2-16P^2k_i^2},\qquad
 V_i(x)=\frac{4Pk_i}{D_i(x)^2-16P^2k_i^2}.
\]
Their denominators are units for every integer $x$. Directly,
\[
 (b_n)_i=P|n|U_i(n^2)+PnV_i(n^2),
\]
\begin{gather*}
 U_i(x)\equiv1\pmod{P^2},\qquad V_i(x)\in P\mathscr R,\\
 U_i(x)-U_i(y)\in P^2(x-y)\mathscr R,\qquad
 V_i(x)-V_i(y)\in P^3(x-y)\mathscr R.
\end{gather*}
The last two assertions follow by taking the difference of the
rational expressions: every occurrence of $x-y$ in $D_i$ carries
the factor $P^2$, and the numerator of $V_i$ already carries $P$.
Since
$n^2-m^2=(\sigma n+\tau m)(\sigma n-\tau m)$, there are
$u_i,v_i\in\mathscr R$, with $u_i\equiv1\pmod{P^2}$, such that
\begin{equation}\label{pa-wave-decomposition}
 \sigma(b_n)_i+\tau(b_m)_i
       =P[T_0u_i+PT_1v_i].
\end{equation}
For example, take $u_i=U_i(n^2)$ and absorb the differences at
$m^2$ into the $T_1$ coefficient using the preceding divisibilities.

If $G=0$, equations \eqref{pa-basic} and
\eqref{pa-wave-decomposition} give
\[
 0=\ell+PT_0\boldsymbol1+P^2R_A\ell
                 +P^3T_0u'+P^2T_1v,
\]
for vectors $u',v$ with entries in $\mathscr R$. Let
$t=v_P(T_0)$, allowing $t=+\infty$ if $T_0=0$.
If $t\le s$, summing all components has a leading term $dPT_0$
of valuation $t+1$, since $P\nmid d$. Every remaining term has
valuation at least $\min(s+2,t+3)>t+1$. This is impossible.
Hence $t\ge s+1$. But then the full vector equation gives
$\ell\equiv0\pmod{P^{s+2}}$, contradicting the definition of $s$.
This completes all cases.
\end{proof}

For high translated positive tangencies, $A$ is invertible over the
reals by its expansion
$A=(c^2/4K^2)(\boldsymbol1\boldsymbol1^T-\mathrm{Id})+O(K^{-3})$.
The compactness argument in Lemma~\ref{generic-gradient} then
gives a uniform lower bound $|G|\ge\beta|\ell|$ for the selected
affine first and second divisors: large $\ell$ is controlled by
$A\ell$, the coefficient sequences tend to zero at large normal
indices, and momentum makes the bounded-$\ell$ exceptional collection
finite. All its gradients are nonzero by the lemma.

This lemma applies to the unmodified scalar frequencies in the
prime-sublattice block reference. Its selected first condition is
suited to an inverse on the equivariant forcing space. It does not
prove an unrestricted first Melnikov condition on the full
angle--space normal function space. Any use in a Nash--Moser or KAM
scheme must prove that all normal errors and corrections lie in the
claimed equivariant subspace, or separately supply full first
arithmetic. In particular, it is not legitimate to replace the
unrestricted first condition in the scalar-reference theorem silently.

\subsubsection{Unrestricted first Melnikov conditions}
There is a stronger choice which supplies the needed unrestricted
first conditions, without asserting that every first action gradient
is nonzero. Choose an odd prime $P>d$ such that
\begin{equation}\label{pa-nonresidue}
 \left(\frac{d(d-1)}P\right)=-1,
\end{equation}
where the symbol is the Legendre symbol. Choose every offset $m_i$
to be a multiple of $P$, retaining the required finite-order sparse
growth, and take sufficiently large $K\not\equiv0\pmod P$.
Thus all $k_i$ have the same nonzero residue $K$ modulo $P$.
Multiplying a previously chosen sparse offset set by $P$ preserves
its dominance properties, and arbitrarily large translations with
the required residue exist.

The existence of such a prime for every fixed $d\ge2$ uses a standard
imported arithmetic theorem: Dirichlet's theorem~\cite{IrelandRosen} on primes in reduced
residue classes, together with quadratic reciprocity~\cite{IrelandRosen}. Indeed,
$d(d-1)$ lies strictly between $(d-1)^2$ and $d^2$, so its squarefree
part is greater than one. Its associated quadratic Dirichlet character
is nonprincipal and takes the value $-1$ on some reduced residue
class. Dirichlet's theorem gives infinitely many primes in that class;
one can therefore take $P>d$. No uniform bound for the least such
prime is used.

\begin{lemma}[Unrestricted first divisors with zero leading energy]
Under this strengthened tangential choice, if
\[
 \ell\cdot\omega^0+\sigma\Omega^{a,0}_n=0,
 \qquad \omega_i^0=k_i^2,\quad
 \Omega^{S,0}_n=n^2,\quad\Omega^{W,0}_n=|n|/P,
\]
then its action gradient $A\ell+\sigma v_{a,n}$ is nonzero.
No gauge or momentum selection is required in this lemma.
\end{lemma}
\begin{proof}
For a first wave divisor the leading resonance gives
$|n|=-\sigma P\ell\cdot\omega^0$. A zero angle index would force
$n=0$, which is excluded. If $s=\min_i v_P(\ell_i)$, then
$v_P(n)\ge s+1$, and hence every component of $b_n$ has valuation
at least $s+2$. Since $P>d$, the matrix
$A\equiv\mathrm{Id}-\boldsymbol1\boldsymbol1^T\pmod P$ is
invertible over $\mathscr R$: its determinant modulo $P$ is $1-d$.
Thus $A\ell$ has minimum component valuation exactly $s$ and cannot
cancel $\sigma b_n$.

For a first Schr\"odinger divisor, suppose for contradiction that its
gradient vanishes. Modulo $P$ this implies
\[
 \ell-(\boldsymbol1\cdot\ell+\sigma)\boldsymbol1=0,
 \qquad
 \ell\equiv-\frac\sigma{d-1}\boldsymbol1\pmod P.
\]
The zero leading energy then yields
\[
 n^2\equiv\frac{d}{d-1}K^2\pmod P.
\]
The right-hand side is nonzero and has Legendre symbol
$\left(\frac{d(d-1)}P\right)=-1$, because $K^2$ and
$(d-1)^2$ are nonzero squares. This contradicts its being $n^2$.
\end{proof}

This suffices for a full first Melnikov construction. For sufficiently
large $|\ell|$, $A\ell$ dominates all bounded normal-frequency
gradients, giving the usual fixed-sign derivative. For bounded
$\ell$, first divisors which can be small have only finitely many
normal indices. If their leading constant is nonzero, it is an
integer multiple of $1/P$ and hence has absolute value at least $1/P$;
their bounded $O(\rho)$ corrections cannot cancel it for small $\rho$.
For the remaining finite set, the lemma supplies nonzero affine
gradients. The block-containing first divisors are handled separately
by the already proved radical nonidentity and degree-four finite-core
estimate. This proves all required first inequalities on a parameter
set with the same measure bounds as below. It does not prove a
gradient lower bound for first divisors which are safely separated
by their nonzero leading constant, and none is needed for them.

The argument is stable under the stated whole-cube $C^1$ small
frequency perturbations: the finitely many affine gradients retain
a fixed-sign component, the safe constant cases remain separated,
and the large-$\ell$ argument is unchanged. Thus, with
\eqref{pa-nonresidue} and the common nonzero tangential residue, the
conditional inverse below acts on the full normal angle--space
function space. Without this strengthened choice, only its selected
equivariant version has been established here.

\subsubsection{Combined reference measure and a stable-family interface}
Together with the finite radical-block lemma, the prime-sublattice
arithmetic gives the following conditional diagonal statement. Keep
only selected first divisors and selected second divisors, using the
new momentum labels for the finitely many block coordinates. Retain
the zero diagonal actions. Choose
\[
 \tau_0>d-1,\qquad \tau_1>\tau_0+d-1,
 \qquad 0<\gamma\le\Gamma\le\gamma_*\rho.
\]
The relative excluded measure for the explicit reference can be bounded
by
\begin{equation}\label{pa-combined-measure}
 C\left[\frac\Gamma\rho+\frac\gamma\Gamma
                   +\left(\frac\gamma\rho\right)^{1/4}\right].
\end{equation}
Indeed, the unchanged acoustic tail is handled by the three limiting
vectors and the two-threshold count. The selected unmodified scalar
divisors have the uniform first-order gradient bound just proved.
All sufficiently large angle indices, including block-containing
divisors, have a fixed-sign derivative from $A\ell$ dominating the
uniformly bounded normal-frequency derivatives. Only finitely many
low-angle-index block divisors remain; their nonzero constant terms
are safe, and their vanishing constant terms satisfy the degree-four
sublevel estimate. This is the last term in
\eqref{pa-combined-measure}. At zero angle index the finite block
sum has a fixed lower bound of order $\rho$, and all other
non-diagonal allowed cases have nonzero constant leading terms.

For an already diagonalized perturbed family, assume whole-cube
$C^1$ frequency extensions whose differences from this block reference
are $O(\rho^{1+\kappa})$ in supremum norm and $O(\rho^\kappa)$
in action derivative, for some $\kappa>0$. For the unmodified wave
tail impose these same bounds with the weight $|n|$; the finitely many
block modes need no tail weight. The scalar and high-angle-index
gradient bounds persist. For the finite block core one can simply
enlarge the reference exclusion widths by the known supremum error;
no $C^4$ perturbation theorem is needed for this argument. The bound
becomes
\begin{equation}\label{pa-stable-measure}
 C\left[\frac\Gamma\rho+\frac\gamma\Gamma
          +\left(\frac\gamma\rho+\rho^\kappa\right)^{1/4}\right].
\end{equation}
The resulting inverse is on the selected equivariant normal forcing
space; its angle loss and weighted parameter estimates follow by
the same Fourier division and resolvent identity as before.
Under the optional strengthened choice \eqref{pa-nonresidue} and
common tangential residue, the first conditions and inverse can instead
be imposed on the full normal function space, by the preceding lemma.

For example, $\Gamma=\rho^{1+a}$, $\gamma=\rho^{1+b}$ with
$0<a<b<1/2$ make every displayed loss tend to zero and are consistent
with the formal smallness ratio $\rho^{3/2}/\gamma\to0$.
The higher-order sublevel estimate is needed only for a finite core;
there is no need to multiply the infinite-tail summability exponents
by four. The frequency extensions and reducibility are supplied in the
subsequent linear theorems. Their symmetry and convergence
hypotheses are verified in the nonlinear construction.

\section{Preparation of the actual moving normal operator}
\label{paper:preparation}

\subsection{A common finite preparation and its actual normal Hessian}
\label{cp:section}

The global cubic normalization and the finite weak normalization can be
performed in the same coordinates. A half-derivative-loss vector-field
estimate alone does not give the operator statement below. The additional
ingredient is the block structure of the derivatives of their generating
flows. In particular, higher-order cross terms of order $1/2$ are allowed
before the subsequent spatial regularization.

\subsubsection{Hypotheses and analytic operator norms}
Fix $d,L$, with $L\ge4$, and choose the sparse positive tangential set
$S=\{k_1,\ldots,k_d\}$ of the finite weak-normal-form construction,
with $2\min S>c$. Assume $c>0$, $c\notin\mathbb Z$, and that its quartic
quadratic-normal resonant block is absent. Irrational $c$ is a sufficient
condition; the precise alternative is the absence of the pairs
$p_{ab},q_{ab}\in\mathbb Z$ in the quartic resonance audit.

All transformations below preserve the real subspace, gauge rotations,
and spatial translations. In an analytic profile norm write
\begin{align*}
 \|f\|_{a}&=\sum_{\ell,j}e^{a(|\ell|_1+|j|)}|f_{\ell,j}|,
 \qquad w(n,m)=(1+n^2+m^2)^{1/2},\\
 |A|_{r,a}&=\sum_{\ell,j}e^{a(|\ell|_1+|j|)}
  \sup_{n-m=j}w(n,m)^{-r}\max_{\alpha,\beta}
       |A^{\alpha\beta}_\ell(n,m)|.
\end{align*}
The four components and their reflected normal projections are those of
Section~\ref{paper:regularization}. Every assertion at width $a$ uses a
fixed larger input width $a_0>a$. Polynomial coefficient losses are
absorbed by $\sup_{q\ge0}\langle q\rangle^b e^{-(a_0-a)q}<\infty$.
Constants may depend on $a_0-a,c,S,L$; none is asserted uniform as these
fixed data degenerate. The same arguments can instead be read in the
finite-loss Wiener/Sobolev norms introduced there.

For a normal perturbation matrix $P$, define its block-class norm by
\begin{equation}\label{cp:block-norm}
 \|P\|_{\mathcal B,a}
   =|P_{SS}|_{0,a}+|P_{WW}|_{-1,a}+|P_{SW}+P_{WS}|_{1/2,a}.
\end{equation}
The notation $S$ in a block subscript means the Schr\"odinger component,
not the tangential index set. Spatial finite-rank terms with analytic
coefficient vectors belong to every negative-order class after a width
loss. This observation does not assert any angle smoothing.

\subsubsection{One common canonical construction}
Let $\Phi_3$ be the global cubic canonical flow and let $\Psi_{4,2}$
be the quartic quadratic-normal flow. Their exact composition gives
\[
 H\circ\Phi_3\circ\Psi_{4,2}
   =H_2+H_4-P_2+Z_2+\widetilde R_5.
\]
Here $H_4$ is the homogeneous quartic term after cubic elimination,
$P_2$ is its full part with exactly two normal factors, and $Z_2$
is the retained resonant part of that quadratic normal jet. Thus
$H_4-P_2+Z_2$ removes precisely its nonresonant quadratic normal
terms; $\widetilde R_5$ starts at total degree five.
Starting from this Hamiltonian, apply the finite weak construction
only in normal degree one, at degrees $4,\ldots,L$. Denote its
composition by $\Theta_L$ and put
\begin{equation}\label{cp:map}
 \mathcal P_L=\Phi_3\circ\Psi_{4,2}\circ\Theta_L,
 \qquad \widehat H=H\circ\mathcal P_L.
\end{equation}
There is no degree-three generator at this stage: the cubic term has
already been eliminated globally. The normal-linear homological
equations are the same finite, nonresonant equations in the sparse-set
audit. Their generators change only finitely many Fourier coordinates.
No pure-tangential normalization has been omitted. For a pure tangential
monomial of degree at most $L$, gauge and momentum conservation give
$\sum_i\ell_i=0$ and $\sum_i\ell_i k_i=0$, hence
$\sum_i\ell_i m_i=0$. The sparse-offset dominance argument, with
$|\ell|_1\le L$, forces $\ell=0$. Thus every such monomial is already
a product of actions, regardless of its coefficient in the current
Hamiltonian.

Degree counting now gives
\begin{equation}\label{cp:hamiltonian}
 \widehat H=h_L(I)+H_{2,N}+Z_{4,2}(I,z_N)
       +\sum_{q=4}^{L}P_{q,\ge3}
       +\sum_{q=5}^{L}P_{q,2}+R_{L+1},
\end{equation}
where every displayed $P_{q,r}$ has the indicated total degree and at
least, or exactly, the indicated number of normal factors. In particular
there is no normal-linear term through degree $L$, and the entire
quartic quadratic-normal term is exactly $Z_{4,2}$ from the earlier
calculation. Normal-linear generators of degree four change only the
normal-linear quartic part; generators of higher degree change no
quartic part. The quartic pure tangential term remains
\[
 \sum_{i<j}\frac{c^2 I_iI_j}{(k_i+k_j)^2-c^2}.
\]
The symbols $P_{q,\ge3}$ in \eqref{cp:hamiltonian} need not be
action-dependent or nonresonant. They are retained.

On analytic profiles the vector fields of the finite generators are
analytic bounded maps, as are their flow derivatives. The global cubic
flow is analytic in the same profile spaces because its bilinear
Fourier coefficients are bounded by $C_c|r|^{-1/2}$. Thus the composed
maps and all finitely many Taylor jets used here are analytic. The
original Hamiltonian vector field and its pullbacks can lose derivatives;
at fixed smaller analytic width they are still analytic maps. Consequently
the normal forcing at the seed is $O(\varepsilon^L)$ after a width loss,
not merely a scalar Hamiltonian remainder estimate. Its constant depends
on $L$ and on the fixed tangential set.

\subsubsection{Why the wave block retains order minus one}
The following operator argument supplies the missing link between
scalar Taylor degree and the weighted normal matrix class.

\begin{lemma}[Derivative of the cubic flow]
At every sufficiently small analytic background $x=(U,Z)$, let
$S_3(x)=DX_{F_3}(x)$. Modulo the finite normal projections, its
Schr\"odinger--Schr\"odinger block has only equal temporal signs and
has order $-1$; its cross blocks have order $-3/2$; its wave--wave block
vanishes. Moreover
\[
 [A_0,S_3]_{SS}\in\mathfrak A_0,
 \qquad [A_0,S_3]_{SW,WS}\in\mathfrak A_{1/2},
 \qquad [A_0,S_3]_{WW}=0.
\]
All these maps are analytic in $x$, with bounds at width $a$ controlled
by the background at a fixed larger width.
If $T=D\Phi_3(x)$, then
\[
 (T-\mathrm{Id})_{SS}\in\mathfrak A_{-1},\qquad
 T_{SW,WS}\in\mathfrak A_{-3/2},\qquad
 (T-\mathrm{Id})_{WW}\in\mathfrak A_{-3},
\]
with the same statements for $T^{-1}$ and for the background
directional derivative $DT[h]$. For the latter there is no identity
term; its coefficient bounds are linear in the appropriate norm of $h$.
\end{lemma}
\begin{proof}
The generator contains only $z_ru_k\bar u_{k+r}$ and its conjugate,
with coefficient $h_r/\Delta_{r,k}$. Thus its Schr\"odinger vector field
is linear in $u$, its wave vector field is quadratic in $u$, and the
asserted zero and equal-temporal-sign blocks follow directly.
For a Schr\"odinger--Schr\"odinger matrix entry put $r=n-m$.
On comparable, same-sign large $n,m$,
\[
 \left|\frac{h_{n-m}}{c|n-m|-(n-m)(n+m)}\right|
       \le C_c w(n,m)^{-1},\qquad n\ne m.
\]
The zero shift is absent. On the complementary set, spatial coefficient
decay absorbs a power of $w$; the finitely many remaining indices have
bounded denominators since $c\notin\mathbb Z$. Multiplication by the
Schr\"odinger spectral gap is controlled directly by
\[
 \frac{(n^2-m^2)h_{n-m}}
      {c|n-m|-(n^2-m^2)}
 =-h_{n-m}
   +\frac{c|n-m|h_{n-m}}
          {c|n-m|-(n^2-m^2)}.
\]
Its absolute value is at most $C_c\langle n-m\rangle^{1/2}$,
which proves the order-zero commutator estimate after a coefficient loss.

For cross entries the coefficient shift is the background Schr\"odinger
index. On the high comparable set its cubic divisor has size comparable
to $w(n,m)^2$, while $h_r$ has size at most $C_cw^{1/2}$.
The complementary set is treated by coefficient decay and
$|\Delta_{r,k}|\ge d_c|r|$. This gives order $-3/2$.
Multiplication by the cross spatial gap gives order $1/2$.

Along the generator flow, $T(\tau)$ solves
$\partial_\tau T=S_3(\Phi_3^\tau x)T$, $T(0)=\mathrm{Id}$.
First bound $T,T^{-1}$ in the order-zero algebra on a larger strip.
Then the identity $T_{WS}=\int S_{WS}T_{SS}$ gives order $-3/2$,
and $T_{SS}-\mathrm{Id}=\int(S_{SS}T_{SS}+S_{SW}T_{WS})$ gives
order $-1$. From $T_{SW}=\int(S_{SS}T_{SW}+S_{SW}T_{WW})$,
an initial order-zero bound first gives order $-1$; inserting that
bound a second time gives order $-3/2$, because the first product
then has order $-2$. Finally $T_{WW}-\mathrm{Id}=\int S_{WS}T_{SW}$
has order $-3$. Only a fixed finite number of product estimates and
strip reductions has been used. This avoids summing an infinite series
with successively increasing derivative requirements.
The inverse equation and the differentiated integral equation prove the
other assertions. In the differentiated equation $DS_3[h]$ has precisely
the same block orders as $S_3$, since $S_3$ is linear in the background.
\end{proof}

Let $A_H(x)=iDX_H(x)$, with the harmless fixed sign convention chosen so
that its principal matrix is $A_0$. The pullback identity gives
\begin{equation}\label{cp:hessian-pullback}
 DX_{H\circ\Phi_3}(x)
 =T^{-1}DX_H(\Phi_3x)T
       -T^{-1}DT[X_{H\circ\Phi_3}(x)].
\end{equation}
The second term is essential; a Hessian cannot be pulled back by matrix
conjugation alone at a noncritical point. Analytic width loss controls
the background vector $X_{H\circ\Phi_3}(x)$ appearing in this formula.
Its derivative loss acts on that coefficient vector, not on the normal
argument of the matrix.

The physical perturbation has blocks of orders $0,1/2,0$ in
$SS,SW,WW$, respectively, with the last block actually zero.
The preceding derivative-flow lemma and
\[
 \partial_\tau[A_0,T]=[A_0,S_3]T+S_3[A_0,T]
\]
therefore imply
\begin{equation}\label{cp:class-after-cubic}
 A_{H\circ\Phi_3}(x)-A_0\in\mathcal B.
\end{equation}
In its wave block every contribution involving the original cross term
uses another cross factor of order $-3/2$, giving order at most $-1$.
The $WW$ part of the second term in \eqref{cp:hessian-pullback} is of
order at most $-3$. The $SS$ part of $[A_0,T]$ is order zero and its
$WW$ part is order $-1$. These statements also prove analytic bounds
in the norm \eqref{cp:block-norm}. They hold at smooth backgrounds,
not only at the pure tangential seed.
One may justify the commutator estimate without an unbounded Gronwall
argument by the exact formula
\[
 [A_0,T(\tau)]
   =\int_0^\tau T(\tau,s)[A_0,S_3(s)]T(s)\,ds,
 \qquad T(\tau,s)=T(\tau)T(s)^{-1}.
\]
The established block orders of both propagator factors give the
claimed orders in this finite product. All identities first hold on
the common analytic core and extend at the smaller width by these bounds.

\begin{lemma}[Preservation under the remaining finite preparation]
The quartic quadratic-normal flow and the finite weak flows preserve
\eqref{cp:class-after-cubic}, with analytic bounds after a fixed width
loss.
\end{lemma}
\begin{proof}
Ignore spatially smoothing finite-rank terms from tangential rows and
columns. The normal derivative of $X_{F_{4,2}}$ has no Schr\"odinger--wave
cross block. In the Schr\"odinger block its equal-temporal-sign entries
have order $-1$ and its opposite-temporal-sign entries have order $-2$.
In the wave block the corresponding orders are $-1$ and $-2$.
Here is the direct divisor check, stronger than a bound on its vector
field alone. The shifts of the quadratic normal matrices belong to a
fixed finite set determined by two tangential indices. A nonresonant
Schr\"odinger term $v_a\bar v_bu_n\bar u_m$ has $n-m=b-a$;
when $a\ne b$ its divisor grows linearly in the high index. When
$a=b$, $n=m$ and the action term is retained. Pairing terms have a
quadratic high-index divisor. The unreduced pure Schr\"odinger
coefficients are bounded. Wave coefficients before division are of
order $-1$. Equal-temporal-sign wave divisors are uniformly bounded
away from zero; opposite-temporal-sign divisors grow linearly at high
indices. Finitely many exceptional low indices are harmless under the
stated nonresonance assumption.

Consequently $[A_0,DX_{F_{4,2}}]$ has Schr\"odinger order zero and
wave order $-1$. For equal temporal signs use the fixed spatial shift
to estimate $|n|^2-|m|^2=O(w)$ in the Schr\"odinger block and
$|n|-|m|=O(1)$ in the wave block; for opposite signs use the
quadratic or linear gap and the additional smoothing just established.
The derivative-flow and pullback argument of the preceding lemma
now preserves $\mathcal B$. Tangential derivatives produce finite-rank
terms with analytic coefficient vectors at each flow time. Their
time integrals remain spatially smoothing after a width loss, but need
not have finite rank because their coefficient vectors vary with time.
Only the smoothing property is used in this flow argument.
The quartic generator is
quadratic in normal variables, so this assertion also holds at nearby
backgrounds with nonzero normal components.

Each weak generator changes only finitely many coordinates. Its flow
derivative is the identity plus finite rank, and its second derivative
has finite-dimensional range and dependence. Multiplication of a matrix
in $A_0+\mathcal B$ by these finite-coordinate corrections, together
with the second term in the pullback formula, adds only spatially
smoothing finite-rank matrices at analytic backgrounds. Thus each
finite weak flow preserves the claimed class.
\end{proof}

\subsubsection{The seed estimate in the common coordinates}
Set $I_i=\varepsilon^2\xi_i$, $\xi\in[1,2]^d$, and use the seed
$u_{k_i}=\varepsilon\sqrt{\xi_i}e^{-i\theta_i}$ with all normal
coordinates zero. Let $A_{\rm seed}$ denote the actual compressed
normal Hamiltonian matrix of $\widehat H$ at this seed. This is a
normal Hessian in the prepared coordinates, before replacing the seed
by a moving invariant torus.

\begin{proposition}[Common-coordinate seed preparation]
Under the preceding hypotheses, for every fixed $a<a_0$ and all
sufficiently small $\varepsilon$,
\begin{equation}\label{cp:seed}
 A_{\rm seed}=A_0+D_2(I)+P(\theta;\varepsilon,\xi),
 \qquad \|P\|_{\mathcal B,a}^{\mathrm{Lip}(\xi)}
                 \le C\varepsilon^3.
\end{equation}
In fact gauge symmetry improves the diagonal remainder to
\[
 |P_{SS}|_{0,a}^{\mathrm{Lip}(\xi)}
   +|P_{WW}|_{-1,a}^{\mathrm{Lip}(\xi)}\le C\varepsilon^4,
 \qquad |P_{SW,WS}|_{1/2,a}^{\mathrm{Lip}(\xi)}
                          \le C\varepsilon^3.
\]
The positive signed diagonal entries of $D_2$ are exactly
\begin{align*}
 \Gamma_n(I)&=\sum_{b\in S}
                 \frac{c^2I_b}{(b+n)^2-c^2},\qquad n\notin S,\\
 C_j(I)&=\sum_{b\in S}
            \frac{c|j|I_b}{(c\operatorname{sgn}j-2b)^2-j^2},
             \qquad j\ne0.
\end{align*}
The negative signed entries have the corresponding negative values
with reflected physical Fourier indices. The first formula is bounded
(indeed order $-2$ at large $n$); the second has order $-1$.
The quartic tangential twist is the same matrix $G$ as before.
\end{proposition}
\begin{proof}
The two block-preservation lemmas prove that the full seed Hessian
minus $A_0$ is analytic, with values in $\mathcal B$ after a fixed
width loss. Complexify the amplitudes and the independent conjugate
coordinates in a small common neighborhood. The amplitude substitution
is analytic in $\varepsilon$ and in a fixed complex neighborhood of
$[1,2]^d$ after choosing the positive branch of each square root.
The identity \eqref{cp:hamiltonian} identifies its Taylor coefficients:
the degree-zero normal Hessian is $A_0$, its coefficient linear in
$\varepsilon$ vanishes, and its quadratic coefficient is precisely
$D_2$. All remaining terms vanish to at least third order in
$\varepsilon$. The Banach-valued Taylor formula, or Cauchy's estimate
in this common analytic neighborhood, proves \eqref{cp:seed}.
Cauchy's estimate in $\xi$ also proves the stated unweighted
Lipschitz estimate in normalized actions. No estimate in raw actions
uniform as $\varepsilon\to0$ is being asserted.
Finally, changing $\varepsilon$ to $-\varepsilon$ at the seed is the
gauge rotation by $\pi$. Every preparation map is gauge equivariant.
The $SS,WW$ Hessian blocks are therefore even in $\varepsilon$, while
the cross blocks are odd. After subtracting their degree-two terms,
the diagonal remainders start at degree four, proving the improvement.
\end{proof}

\subsubsection{Spatial regularization supplies the weighted remainder}
Apply the earlier exact spatial homological construction to the cross
block of \eqref{cp:seed}, now of amplitude $O(\varepsilon^3)$.
Its block-diagonal background is $D_2+P_{SS}+P_{WW}$, of size
$O(\varepsilon^2)$ with Schr\"odinger order zero and wave order $-1$.
The proof of that construction uses precisely these block orders, so
it applies without requiring that the background be multiplication by
the original physical density. With bounded normalized-action
Lipschitz norm of $\omega$, after $J\ge1$
steps,
\begin{equation}\label{cp:regularized}
 T_J^{-1}(\partial_\omega+iA_{\rm seed})T_J
 =\partial_\omega+i\bigl(A_0+D_2+P^{\rm reg}\bigr),
\end{equation}
where at a smaller fixed analytic width
\[
 |P^{\rm reg}_{SS}|_{0,a}
   +|P^{\rm reg}_{WW}|_{-1,a}\le C\varepsilon^4,
 \qquad
 |P^{\rm reg}_{SW,WS}|_{1/2-2J,a}\le C\varepsilon^3.
\]
These bounds also hold in normalized-action Lipschitz norm.
The additional diagonal correction from this spatial regularization is
$O(\varepsilon^6)$ in order $-1$. Indeed a diagonal term requires two
cross factors; both the generator and the retained/time-differentiated
cross coefficient have amplitude $O(\varepsilon^3)$. Terms involving
the size-$\varepsilon^2$ diagonal background and two cross generators
are smaller. In particular no quartic diagonal coefficient is changed.

For explicit comparison with a weighted normal-matrix norm, put
$\mathsf w_S(n)=1$ and $\mathsf w_W(n)=\langle n\rangle^{1/2}$ and set
\[
 \|P\|_{a,\mathsf w}
 =\sum_{\ell,j}e^{a(|\ell|_1+|j|)}
   \sup_{n-m=j}\max_{\alpha,\beta}
    \mathsf w_\alpha(n)\mathsf w_\beta(m)
          |P^{\alpha\beta}_\ell(n,m)|.
\]
Since $\mathsf w_W(n)\mathsf w_W(m)\le Cw(n,m)$, and one wave
weight costs at most $w^{1/2}$, any $J\ge1$ yields
\begin{equation}\label{cp:weighted}
 \|P^{\rm reg}\|_{a,\mathsf w}^{\mathrm{Lip}(\xi)}
                      \le C\varepsilon^3.
\end{equation}
This is the actual common-coordinate seed estimate. It does not follow
from the scalar normal form alone or the half-derivative-loss
remainder estimate.

The estimate \eqref{cp:weighted} is the seed input to the normal
reducibility theorem. Its moving-embedding comparison is made uniform
in Section~\ref{npu:section}, and the coupled induction verifies the
smallness conditions. The quadratic-normal seed remainder remains
$O(\varepsilon^3)$; it is not claimed to improve to arbitrary order
when the weak normal-form order is increased.

\subsubsection{Retaining the rational-speed finite quartic blocks}
The absence of quartic pairing resonances was used above only to write
$D_2$ as a scalar diagonal matrix. All analytic block-order arguments
remain valid when the finitely many resonant entries are retained in a
reference matrix. The generator $F_{4,2}$ divides only nonzero divisors;
the retained entries have finite spatial support and hence do not change
any high-index order estimate.

\begin{corollary}[Preparation at reciprocal prime sound speed]
Let $d\ge2$ and $c=1/p$, where $p>d$ is an odd prime. Choose the sparse
offsets first and then translate them by a sufficiently large $K$ so
that the disjointness and ellipticity inequalities of the retained
quartic-pair construction hold. There is a common preparation with the
same seed estimates as above, except that its reference normal operator
contains the explicitly retained finite quartic wave-pair blocks.
After their periodic phase changes with canonical action lifts and
their bounded Bogoliubov diagonalizations, the weighted remainder is
still $O(\varepsilon^3)$, uniformly in normalized-action Lipschitz norm.
The diagonal remainder is $O(\varepsilon^4)$ at the prepared seed.
\end{corollary}
\begin{proof}
The integer pair-index formulas extend from $c=1/3$ to every reciprocal
odd integer: their parity check uses that $p$ is odd. The disjointness
proof uses the leading terms $pK(b-a)$ and finitely many fixed lower
terms. The ellipticity proof applies to every fixed $0<c<1/2$, and
therefore applies here. In particular the ratio $2|g|/|D|\le3/4$ gives
a complex neighborhood of $\xi\in[1,2]^d$ on which each diagonalizing
matrix and its inverse are analytic and bounded, with bounded
normalized-parameter derivatives independent of $\varepsilon$.

For each pair use the periodic phase rotation and its action lift,
as specified in the finite-block construction. This changes only
finitely many normal indices. At the seed the connection frequency is
$-(\omega_b-\omega_a)$. With $\omega=\nabla h_L(I)$, its difference
from the quartic connection is $O(\varepsilon^4)$; the higher pure
tangential Taylor remainder contributes the same or a smaller order.
Gauge symmetry excludes odd pure-tangential scalar degrees. Thus the
phase/action lift introduces only a finite-rank $O(\varepsilon^4)$
error beyond the retained quartic reference.

Freeze the Bogoliubov matrix at the external parameter $\xi$. For each
fixed parameter this is a constant normal canonical transformation,
extended by the identity on tangential variables. No transformation
depending on the dynamical actions is needed for this linear normal
preparation. Its bounded matrix and inverse preserve all spatial orders
and amplitude estimates, since its support is finite. The spatial
regularization can be performed before these finite basis changes;
conjugating its remainder afterward leaves the asserted weighted bound.
If another external frequency is prescribed, add explicitly
$C\|\omega-\nabla h_L(I)\|^{\mathrm{Lip}}$ to the remainder bound;
that error cannot be silently included in $O(\varepsilon^3)$.
\end{proof}

The new momentum labels after the phase changes are essential. In
particular the rotated mode $y_p$ has label $p-(b-a)=-q$, which agrees
with the label of $\bar z_q$ and makes its Bogoliubov mixing translation
compatible. The finite comparison below uses this fixed prepared model,
with those labels. Scaling its solutions back by the invariant-sublattice
map gives the speed-one solutions after the nonlinear construction
in the main text. This corollary itself is a preparation statement.

The finite-preparation corollary also holds at $c=1/Q$ for any fixed
integer $Q\ge3$, provided its pair indices are integers. For odd $Q$
the preceding parity proof applies; for even $Q$, choose all offsets
even, so that every gap is even and
$\frac12(b-a)[1\pm Q(a+b)]$ is integral. The cubic denominators are
still nonzero, and the ellipticity and block-order arguments use only
$0<c<1/2$, fixed offsets, and sufficiently large translation. Thus the
rational physical-speed construction with $Q=bP$, offsets divisible by
$P$ for odd $Q$ and by $2P$ for even $Q$, satisfies the same actual
seed preparation estimate. Primality and residue conditions enter its
separate arithmetic theorem, not this analytic preparation step.

For the local inverse, the phase change is applied as the exact linear
conjugacy of $\partial_\omega+iA_{\rm seed}$, including its
$-iM^{-1}\partial_\omega M$ term. The canonical action lift explains
the autonomous coordinate geometry, but its normal Hessian at a
noninvariant seed must not be substituted for that conjugated operator
without the defect term from the chain rule. At $\omega=\nabla h_L(I)$,
the difference between the actual linear connection and the quartic
reference is the explicit $O(\rho^2)$ finite matrix already included
in the prepared remainder.

\subsubsection{A local comparison for finitely prepared moving operators}
Use separate angle and spatial analytic widths,
\[
 \|f\|_{a,b}=\sum_{\ell,j}e^{a|\ell|_1+b|j|}|f_{\ell,j}|,
\]
and the corresponding matrix envelopes. A fixed finite number of
polynomial coefficient weights may be appended to these norms. Let
$i=(\Theta,y,Z)$ range over a common positive-action neighborhood of
the prepared seed, and put $\Theta(\varphi)=\varphi+\vartheta(\varphi)$.
The following are the admissibility conditions for this local statement:
\begin{itemize}
\item The action chart has a fixed positive complex margin comparable
to $\varepsilon^2$, and $D\Theta$ has a uniformly bounded inverse.
\item The rescaled embeddings
$(\vartheta,\varepsilon^{-2}y,\varepsilon^{-1}Z)$ and their
normalized-parameter Lipschitz norms are bounded. A fixed finite number
of analytic derivatives, chosen for the finite preparation order, are
bounded as well. These bounds are imposed on a common slightly larger
neighborhood, rather than inferred from closeness in a weaker norm.
\item The finitely many generating flows and exponentials used below
have uniform low operator bounds on that neighborhood. In particular
the admissible domain stays inside the domains of the finite canonical
maps and their inverses. The sound speed, tangential set, Fourier
projections, and spatial cutoffs are the same for both embeddings.
\end{itemize}
These are open finite-preparation conditions, not assertions that a
future iteration automatically preserves them.

For an isotropic $i$, use its explicit symplectic tube $G_i$ to pull the
normal Hessian back to the fixed normal space, and then perform the
fixed number $J$ of spatial regularization steps. Apply, if desired,
the same parameter-dependent finite phase and Bogoliubov preparations
described above. Denote the resulting perturbation of the same fixed
reference operator by $\mathcal R(i)$. The same reference is subtracted
for both embeddings. All these operations are finite; no limiting
reducibility transformation is included in this definition.

\begin{proposition}[Finite-preparation comparison]
On an admissible neighborhood as above there are fixed finite integers
$q,m\ge0$ and a constant $C$ such that, for
$0<\delta<\min(a,b)/4$,
\begin{equation}\label{cp:comparison}
 \|\mathcal R(i)-\mathcal R(j)\|_{a-\delta,b-\delta,\mathsf w}^{\mathrm{Lip}}
 \le C\varepsilon^{-q}\delta^{-m}
                \|i-j\|_{a,b}^{\mathrm{Lip}}.
\end{equation}
The two families use the same frequency family with bounded normalized
Lipschitz norm. If their frequencies differ, the right-hand side also
contains $C\varepsilon^{-q}\delta^{-m}
\|\omega_i-\omega_j\|^{\mathrm{Lip}}$.
The exponents depend on the fixed finite construction and are not
claimed optimal. The comparison can include the explicit Hodge
isotropization, provided its corrected embeddings remain in the
admissible positive-action domain.
\end{proposition}
\begin{proof}
First consider already isotropic embeddings. The explicit tube uses
only $i$, its first angle derivatives, matrix inversion of
$D\Theta$, and the fixed canonical operator $J$. Its normal Hessian
is exactly
\[
 H_{zz}(i)+H_{zy}(i)C_i+C_i^*H_{yz}(i)+C_i^*H_{yy}(i)C_i,
 \qquad C_i=-(D\Theta)^{-T}(DZ)^*J.
\]
Consequently the difference of two tubes is computed on the same
normal model without identifying two unspecified normal bundles.
Every extra term is spatially finite rank with analytic coefficient
vectors. The earlier operator-class proof controls $H_{zz}$ on the
same background neighborhood.

All operations in this formula have first and second Fr\'echet
derivatives with finite bounds. Derivatives of the action-angle square
roots produce finite inverse powers of $\varepsilon$, because the
actions stay a fixed fraction of $\varepsilon^2$ away from zero.
The identity
$M_i^{-1}-M_j^{-1}=M_i^{-1}(M_j-M_i)M_j^{-1}$ controls the matrix
inverses. Each angle or spatial differentiation costs at most a fixed
power of $\delta^{-1}$ at the smaller widths. The canonical finite
flows have analytic dependence with the derivative bounds proved
above; the admissible low bounds control their variational equations.

Next, each spatial homological generator is obtained by applying a
fixed linear matrix multiplier with the proved high-frequency gap.
Its differences satisfy precisely the same multiplier estimate.
Products and adjoints have the envelope product bounds, and exponential
differences are controlled by the exact identity
\[
 e^A-e^B=\int_0^1e^{(1-t)A}(A-B)e^{tB}\,dt.
\]
The assumed uniform low bounds control the two exponential factors.
Their differentiated identities give second derivative bounds as well.
The time-dependent conjugation term introduces only one additional
angle derivative at each step. Since the number of steps is fixed,
assigning a fixed fraction of the total width loss to each product,
differentiation, and fixed-order recovery yields finite powers
$\varepsilon^{-q}\delta^{-m}$, never an infinite sequence of losses.
The final finite phase matrices and Bogoliubov matrices have bounded
normalized-parameter derivatives and finite spatial support, so they
obey the same comparison.

Integrate the first Fr\'echet derivative on the segment joining $i$
and $j$ to obtain the supremum bound. The formulas defining the tube
extend analytically off the isotropic locus, so that segment need not
consist of isotropic embeddings. Apply the second derivative bound
and the uniform rescaled parameter-Lipschitz bounds to the difference
of the first derivatives at two parameter points. This proves the
stated Lipschitz version, enlarging the finite powers if needed.

For isotropization, use the explicit map
\[
 B=i^*\Omega,\qquad
 \rho_j=\Delta_\varphi^{-1}\sum_k\partial_kB_{kj},\qquad
 y_\delta=y+(D\Theta)^{-T}\rho.
\]
The zero-average Hodge multiplier is fixed and bounded at the stated
widths, with at most finite angle derivative losses in the coefficient
products. Thus its first and second differences have the same finite
analytic bounds. This local comparison uses no inverse of
$\partial_\omega$. Diophantine factors enter the separate estimate
that makes the correction small in terms of the invariance defect;
they are not hidden in \eqref{cp:comparison}.
\end{proof}

Estimate~\eqref{cp:comparison} compares explicit finite preparations.
It does not compare independently selected limiting KAM conjugacies,
Cantor sets, eigenvalue labels, or normal inverses. Those require their
own continuation and small-divisor estimates. In particular, bounded
finite-preparation Lipschitz dependence does not prove convergence.

\subsubsection{Equivariance is preserved by the geometric inverse}
Let $g=(\alpha,\beta)\in\mathbb T^2$, put
$v_g=\alpha\boldsymbol1+\beta k$, and let $R_g$ be the canonical
unitary normal action with coordinate multipliers
$e^{i(q\alpha+\nu\beta)}$. The charge $q$ and momentum label $\nu$
are the original ones before block preparation and the updated ones
after the fixed finite phase change. The phase-space symmetry is
\[
 \mathcal A_g(\theta,y,z)=(\theta-v_g,y,R_gz).
\]
It preserves the symplectic form, commutes with $J$ in normal
coordinates, and leaves the prepared Hamiltonian invariant.

An embedding $i=(\varphi+\vartheta,Y,Z)$ is called equivariant if
\[
 i(\varphi-v_g)=\mathcal A_g i(\varphi).
\]
Equivalently, $\vartheta$ and $Y$ are invariant under these domain
translations, and $Z(\varphi-v_g)=R_gZ(\varphi)$. In the Fourier
convention $e^{i\ell\cdot\varphi}$, the normal component condition is
exactly $\boldsymbol1\cdot\ell+q=0$ and $k\cdot\ell+\nu=0$.

\begin{lemma}[Covariance of the geometric Newton reduction]
Suppose the input embedding and forcing are equivariant. Whenever
the geometric construction, normal inverse, and effective twist are
defined, the isotropized embedding and the correction supplied by
the displayed conditional inverse are equivariant as well. The
constant action-drift counterterm preserves this conclusion.
\end{lemma}
\begin{proof}
Since the symmetry is symplectic, the pulled-back two-form
$B=i^*\Omega$ is invariant under $\varphi\mapsto\varphi-v_g$.
The zero-mean Hodge multiplier commutes with every domain
translation. Hence $\rho=\Delta^{-1}\operatorname{div}B$ is invariant.
Also $M=D\Theta$ is invariant. The action correction $M^{-T}\rho$
is therefore invariant, and $i_\delta$ is equivariant.

Differentiating the normal covariance gives
$DZ(\varphi-v_g)=R_gDZ(\varphi)$. As $R_g$ is unitary and commutes
with $J$, the tube coefficient satisfies
\[
 C(\varphi-v_g)=C(\varphi)R_g^{-1}.
\]
Consequently its explicit tubular map obeys
\[
 G_i(\psi-v_g,\eta,R_gw)=\mathcal A_gG_i(\psi,\eta,w).
\]
The pulled-back Hamiltonian is invariant under the symmetry on the
left. In particular
\[
 K_{20}(\psi-v_g)=K_{20}(\psi),\qquad
 K_{11}(\psi-v_g)=R_gK_{11}(\psi),
\]
\[
 K_{02}(\psi-v_g)=R_gK_{02}(\psi)R_g^{-1}.
\]
It follows that $L_N=\partial_\omega-JK_{02}$ commutes with the
combined transport $f(\varphi)\mapsto R_g^{-1}f(\varphi-v_g)$.
Its unique inverse, when it exists on the full forcing space,
commutes as well and preserves the equivariant subspace. If only
the restricted inverse is used, the same preservation is part of
its domain and range statement.

The zero-mean inverse of $\partial_\omega$ commutes with domain
translations. Thus $\eta^{\rm osc}$ is invariant and $W_0,W_c\eta_0$
are equivariant. The averaged effective twist is a fixed matrix on
the invariant finite-dimensional action space, so its inverse gives
a constant invariant $\eta_0$. The angle correction is invariant
after applying the zero-mean cohomological inverse. Hence all three
components of the correction have the required covariance.

Finally, adding $\zeta\cdot\theta$ changes under the symmetry only
by a constant. Its differential and its vector field are invariant.
The counterterm direction is constant, $M^T\widehat\zeta$ is an
invariant action forcing, and its mean removal preserves all the
preceding identities.
\end{proof}

The invariance map itself preserves equivariance because the
Hamiltonian vector field is equivariant and the fixed operator
$\partial_\omega$ commutes with domain translations. Starting from
the tangential seed, every defined Newton step using this inverse
therefore remains in the equivariant embedding class. This proves
symmetry preservation for the nonlinear iteration; it does not supply
its analytic-domain, smallness, or convergence estimates.

\subsection{Uniform bounds for the finite preparation}
\label{npu:section}

The finite normal form has two roles in the nonlinear construction.
It makes the invariance defect small to a prescribed amplitude order,
and it places the normal Hessian in the operator class used for
reducibility. These roles require different estimates. Increasing
the weak normal-form order improves the first estimate, whereas the
normal remainder retains its cubic amplitude size.

This section proves uniform bounds for the maps connecting these two
estimates. We combine the finite-coordinate weak transformations into
one analytic map, and then rescale the action and normal variables.
The resulting derivative losses are independent of the weak order
$L$. Constants and admissible radii may depend on $L$, which is fixed
before the amplitude tends to zero.

\subsubsection{Finite-support maps and tame bounds}
Fix a finite order $L$ and its sparse tangential set. Let $E_L$ be the
union of the Fourier supports of all normal-linear generators of
degrees $4,\ldots,L$, together with the tangential coordinates.
This set is finite: at each degree there are finitely many tangential
exponents, and momentum determines the sole normal index. Each
generating vector field depends only on, and has range in, $E_L$.
Consequently their composition has the exact form
\[
 \Theta_L=\mathrm{Id}+F_L\Pi_{E_L},
 \qquad \operatorname{range}F_L\subset E_L.
\]
Its inverse has the same property. There is a physical-coordinate
radius $r_L>0$ on which both maps are analytic. For every fixed
$0\le j\le8$ their derivatives are bounded on the half-radius ball
by constants $C_{L,j}$ independent of the small amplitude $\varepsilon$.

These assertions also hold for analytic angle profiles with values in
the spatial Wiener space
\[
 \|f\|_{a,b,N}=\sum_{\ell,n}
 e^{a|\ell|_1+b|n|}\langle\ell,n\rangle^N|f_{\ell,n}|,
\]
for each fixed $N\ge0$. Indeed this is a Banach algebra, the finite
coordinate projections are bounded, and the finite-dimensional
analytic power series defines an analytic composition map on a small
ball. The finitely many spatial injection weights are bounded by a
constant depending on $E_L,N,b_0$ for all $b\le b_0$. There is no
loss of angle or spatial width in this finite-support map.

The global cubic flow and the quartic quadratic-normal flow, with
resonant terms retained, are also analytic bounded maps on these
profile spaces. The cubic generator has bounded bilinear Fourier
coefficients $O_c(|r|^{-1/2})$. In the quartic generator, two
tangential factors give finitely many spatial shifts; its nonresonant
normal matrices have the previously proved nonpositive orders and
bounded coefficients. Its tangential rows are bounded quadratic
functionals of the normal variables. Their finite-time variational
equations give bounded jets of every fixed order. Their inverses are
obtained by the negative-time flows.

Thus the common physical-coordinate map
$\mathcal P_L=\Phi_3\circ\Psi_{4,2}\circ\Theta_L$ has bounded
fixed-order jets on each fixed profile scale, with constants $C_L$.
Neither the number of jets used below nor their spatial derivative
order depends on $L$. The radius, the support, and the constants may
depend arbitrarily on $L$; the amplitude is subsequently chosen small
enough to stay in that radius.

For higher norms we use tame estimates with a fixed low-norm ball. For a product of $m$ profiles, the
polynomial Fourier weight gives
\[
 \|f_1\cdots f_m\|_{a,b,s}
 \le C_s m^s\sum_{j=1}^m\|f_j\|_{a,b,s}
                       \prod_{h\ne j}\|f_h\|_{a,b,0},
\]
with a harmless adjustment of the constant or power of $m$.
The bounded multilinear kernels of the generating fields obey the
same estimate. The zero-weight variational equation first controls
the low norm on its small ball. The equation for one high norm is
then a linear Gronwall estimate with low-norm coefficients. The same
argument for each of the finitely many differentiated equations gives
tame fixed-order jets: in every term just one background or direction
factor is measured at the high index. For the combined finite-support
map the assertion follows equally from its convergent analytic power
series; the polynomial factor $m^s$ is summable on a smaller fixed
low-radius ball. Consequently Cauchy estimates recover higher profile weights with
polynomial losses of analytic width. The constants in the low-norm
flow bounds remain uniform under these losses.

\subsubsection{Conformal action--normal scaling}
In the action--normal coordinates, $z$ denotes the full normal vector,
consisting of the Schr\"odinger modes outside the tangential set and all
nonzero acoustic modes.
Put $\rho=\varepsilon^2$ and use
\[
 y=\rho Y,\qquad z=\varepsilon Z,\qquad
 t_i=\varepsilon\sqrt{\xi_i+Y_i}\,e^{-i\theta_i},
 \qquad \xi\in[1,2]^d.
\]
Work in a fixed complex neighborhood with $|Y_i|<1/2$ and the
corresponding analytic branch of the square root. The symplectic form
is $\rho$ times the standard form in $(\theta,Y,Z)$, so the
rescaled Hamiltonian is
\[
 \mathcal H_\varepsilon(\theta,Y,Z;\xi)
   =\rho^{-1}\widehat H
       \bigl(\varepsilon\sqrt{\xi+Y}\,e^{-i\theta},
             \varepsilon Z\bigr).
\]
After the factor $\varepsilon$ has been extracted, every fixed-order
derivative of the square-root chart is uniformly bounded. We therefore
estimate the complete preparation in these scaled variables.

Since $\widehat H=H_2+H_4+\cdots$ has no cubic term,
\begin{equation}\label{npu:scaled-expansion}
 \mathcal H_\varepsilon
 =\sum_i k_i^2(\xi_i+Y_i)+H_{2,N}(Z)
                         +\rho\mathcal H_{\ge4,\varepsilon}.
\end{equation}
The last factor is analytic in $\varepsilon$, in the scaled profiles,
and in a fixed complex neighborhood of the normalized actions, on a
sufficiently small $L$-dependent physical ball.

For $0\le j\le3$, and also for one normalized-parameter difference,
one consequently has the vector-field estimate
\begin{equation}\label{npu:field-jets}
 \bigl\|D^j(X_{\mathcal H_\varepsilon}-X_{H_{2,\varepsilon}})(i)
                   [h_1,\ldots,h_j]\bigr\|_{a-\delta,b-\delta,N}
 \le C_L\rho\,\delta^{-2}\prod_{r=1}^j
                      \|h_r\|_{a,b,N}.
\end{equation}
The product is one when $j=0$, and the background lies in the fixed
bounded scaled neighborhood. To justify the loss, first regard the
original vector field as an analytic map from the profile space with
$N$ spatial derivatives to the space with $N-2$ derivatives. The
principal Schr\"odinger term has order two, and the other original
terms have lower order. Pullback by the bounded canonical maps and
their fixed jets preserves this two-derivative bound. The Taylor
coefficients of degrees below four have already been removed.
After scaling, their nonlinear vector field therefore has the factor
$\rho$. Recovering two derivatives on the smaller spatial strip
costs at most $C\delta^{-2}$. Fixed Fr\'echet or parameter derivatives
of the analytic maps do not introduce additional spatial differential
operators. This proves \eqref{npu:field-jets}.

\subsubsection{Coefficient losses and comparison of normal operators}
The operator preparation requires more coefficient derivatives than
\eqref{npu:field-jets}, but their number is fixed. Here is a conservative
budget which permits the common choice $N=64$ in the nonlinear norm.
For matrix orders $r,r'$ the envelope product estimate is
\begin{equation}\label{npu:product}
 |AB|_{r+r',s}\le C_s\bigl(
 |A|_{r,s+|r'|}|B|_{r',|r|}
 +|A|_{r,|r'|}|B|_{r',s+|r|}\bigr).
\end{equation}
All refined orders used in the finite preparation have absolute value
at most three. The following allowances are deliberately rounded up:
\[
\begin{array}{l|r}
\text{operation} & \text{additional coefficient weights}\\ \hline
\text{cubic flow, refined derivatives, and connection term}&12\\
\text{quartic quadratic-normal flow and its pullback}&12\\
\text{one combined finite-support weak map}&4\\
\text{Hodge correction and explicit normal tube}&8\\
\text{one spatial cross regularization and its time derivative}&8
\end{array}
\]
Their sum is $44$, so $N_0=48$ leaves a fixed margin.

The detailed order recoveries are given in
Lemma~\ref{npu:budget-detail}. They are finite, and the row associated
with the weak map is used only once, irrespective of $L$.

All low estimates can now be made on the \emph{same} current strip,
using the fixed $48$ weights of the input. In the conformal scaling,
the normal Hessian of the quadratic part in
\eqref{npu:scaled-expansion} is exactly $A_0$ even after the tube:
its tangential Hamiltonian is linear in $Y$, and its normal part is
quadratic in $Z+w$. The remaining Hessian therefore has size
$C_L\rho$ in the stated low block classes. Hodge isotropization
commutes with the conformal scaling and introduces no negative
amplitude powers. In particular the spatial regularization generator
satisfies, on the same strip,
\[
 |S_{\rm reg}|_{-3/2,0}\le C_L\rho,\qquad
 |S_{\rm reg}|_{\mathsf w,0}\le C_L\rho.
\]
Thus its exponential has a uniform low bound $e^{C_L\rho}$,
independent of the subsequent width losses.

For higher coefficient weights use the tame low/high algebra estimate.
It implies directly, by summing the powers with one high factor,
\[
 |e^S-\mathrm{Id}|_{\mathsf w,N}
 \le C_N e^{C_N|S|_{\mathsf w,0}}|S|_{\mathsf w,N}.
\]
The Duhamel formula for exponential differences and its derivatives
gives the same structure. Consequently only polynomial width losses
are paid for the higher coefficients and their parameter differences.
For clarity, if $L_N(i)=\partial_\omega+iA(i)$ is the normal operator
in the explicit tube, the finite preparation is the exact identity
\begin{align*}
 \mathcal P(i)^{-1}L_N(i)\mathcal P(i)
       &=\partial_\omega+i\Lambda^B+i\mathcal R(i),\\
 \mathcal R(i)&=\mathcal P(i)^{-1}A(i)\mathcal P(i)
       -i\mathcal P(i)^{-1}\partial_\omega\mathcal P(i)-\Lambda^B.
\end{align*}
The connection term is included, also at a noninvariant approximate
torus. All operators act on the same fixed labelled normal space.
In particular, for scaled embeddings with a bounded $64$-weight
norm, the finite prepared remainder satisfies
\begin{equation}\label{npu:comparison}
 |\mathcal R(i)-\mathcal R(j)|_{a-\delta,b-\delta,\mathsf w,64}
 ^{\mathrm{Lip}(\gamma/\rho)}
 \le C_L\rho\,\delta^{-48}
              \|i-j\|_{a,b,64}^{\mathrm{Lip}(\gamma/\rho)}.
\end{equation}
The same fixed frequency family is used on both sides. The final
phase and Bogoliubov maps are finite and parameter dependent but
independent of the moving embedding. Their low bounds and fixed
parameter derivatives change only $C_L$. At zero amplitude they
commute with the degenerate rotated leading block, so they do not
create a moving order-one remainder.

The hypotheses are a bounded low-jet ball, a fixed positive action
margin, and a uniform inverse bound for $D\Theta$. The iteration in
Section~\ref{ni:section} maintains all three conditions.

The same comparison applies to the finite normal conjugacies themselves.
Let $\mathcal P(i)$ denote the spatial regularizer followed by the
fixed phase and Bogoliubov maps, so that its input normal space is
the fixed $w$-space of the explicit tube. Then
\begin{equation}\label{npu:conjugacy-comparison}
 |\mathcal P(i)^{\pm1}-\mathcal P(j)^{\pm1}|
       _{a-\delta,b-\delta,\mathsf w,64}^{\mathrm{Lip}(\gamma/\rho)}
 \le C_L\rho\delta^{-48}
              \|i-j\|_{a,b,64}^{\mathrm{Lip}(\gamma/\rho)}.
\end{equation}
Indeed the homological multiplier is fixed and linear, so its
generator difference has the same bound as the cross-coefficient
difference. The exact exponential difference formula and the
low/high estimate just proved give \eqref{npu:conjugacy-comparison};
replace the generator by its negative for the inverse. The fixed
finite maps change only the constant. If the tube differential and
its inverse are included in the notation for the preparation, their
explicit finite formulas give the same estimate without the favorable
factor $\rho$, still with no negative amplitude power.

Along a sequence of approximate tori we will estimate the high-jet
norms of these conjugacies by telescoping from their seed value.
Equation~\eqref{npu:conjugacy-comparison} and the superexponential
decay of the embedding increments make this series convergent. This
provides the uniform high-jet bound needed to conjugate the normal
inverse back to the tube coordinates.

\begin{lemma}[Coefficient-loss bounds]
\label{npu:budget-detail}
The finite preparation satisfies the coefficient allowances in the
preceding table. In particular, the comparison loss $48$ in
\eqref{npu:comparison}--\eqref{npu:conjugacy-comparison} is independent
of $L$. Any larger fixed loss can be used after increasing the fixed
profile weight accordingly.
\end{lemma}
\begin{proof}
We use the following rule. An operator of order
$r$ has allowance $m$ if its coefficient norm at index $s$ is
controlled tamely by profiles at index $s+m$, with the other factors
in a fixed low norm. From \eqref{npu:product}, the allowance for a
product of orders $r,r'$ with allowances $m,m'$ is at most
\begin{equation}\label{npu:allowance-rule}
 \max\{m+|r'|,\,m'+|r|\}.
\end{equation}
Round up to an integer when convenient. An operator may always be
placed in a larger spatial order before applying this rule; this
avoids paying for negative orders that the desired output does not
need. The order-zero algebra and its low/high exponential estimate
cost no additional coefficient weights.

For the cubic generator, the refined bounds for $S_3$ and
$C_3=[A_0,S_3]$ have allowance two. Its order-zero bounds have
allowance zero, since its bilinear coefficients are bounded. The
following table follows directly from the integral equations for
$T=D\Phi_3$:
\[
\begin{array}{l|r|r|l}
 \text{quantity}&\text{order}&\text{allowance}&\text{recovery}\\\hline
 T_{SS},T_{WW},T_{SW},T_{WS}&0&0&\text{order-zero flow}\\
 T_{WS}&-3/2&2&\int S_{WS}T_{SS}\\
 T_{SS}-\mathrm{Id}&-1&4&
       \int(S_{SS}T_{SS}+S_{SW}T_{WS})\\
 T_{SW}\text{, first bound}&-1&2&
       \int(S_{SS}T_{SW}+S_{SW}T_{WW})\\
 T_{SW}\text{, second bound}&-3/2&3&
       \text{insert its first bound once}\\
 T_{WW}-\mathrm{Id}&-3&5&\int S_{WS}T_{SW}
\end{array}
\]
For example the second $T_{SW}$ bound uses
$(-1,2)\times(-1,2)$, giving order $-2$ and allowance three,
and $(-3/2,2)\times(0,0)$, giving allowance two.
The $WW$ entry then has allowance at most $3+3/2$, rounded to five.
The inverse satisfies the reversed integral equation; the same
allowances hold, possibly exchanging the two cross allowances.
The propagator $T(\tau,s)$ can be estimated from its own variational
equation starting at $s$, so it has the same bounds. Differentiated
flow equations have the same orders: they replace a coefficient by
its derivative but introduce no additional spatial differentiation.

The exact commutator integral is $\int T(\tau,s)C_3(s)T(s)\,ds$.
Its $SS$, cross, and $WW$ target orders are respectively $0,1/2,-1$.
The largest products needed for the wave block are
\[
 T_{WS}C_{SS}T_{SW},\qquad
 T_{WS}C_{SW}T_{WW},\qquad
 T_{WW}C_{WS}T_{SW}.
\]
Rule \eqref{npu:allowance-rule} bounds their allowances by five
when the recovered propagator bounds are used directly; seven is
a safe common allowance also allowing an explicit composition of
propagators. Left multiplication by $T^{-1}$ costs at most another
$3/2$ in the terms involving a cross block. Thus the following
rounded bounds suffice:
\[
\begin{array}{l|r}
 \text{quantity in the required block class}&\text{allowance}\\\hline
 [A_0,T]&7\\
 T^{-1}[A_0,T]&9\\
 T^{-1}DT[X_{H\circ\Phi_3}]&9\\
 T^{-1}(DX_H-A_0)T&9
\end{array}
\]
For the connection row, $DT$ has orders $-1,-3/2,-3$ and
allowances $4,3,5$; its coefficient direction $X_{H\circ\Phi_3}$
costs at most two spatial derivatives. Applying
\eqref{npu:allowance-rule} to $T^{-1}DT[X]$ therefore costs at most
nine. The physical perturbation has orders $0,1/2,0$ with zero
wave block and at most one coefficient weight; the same product
check proves its row. Twelve leaves a margin for all cubic rows.

For the quartic flow there is a simpler recovery. Modulo tangential
rows and columns its derivative generator is block diagonal of
orders $-1$ or $-2$, with finitely many shifts. The remaining rows
and columns may be placed in order $-3$ with allowance at most
three. To verify this last assertion, their infinite coefficient
vectors are the order-$-1$ normal matrix applied to the background
normal vector; recovering three spatial weights costs at most two,
and one extra weight covers the finite projections and shifts.
Purely finite entries cost only a constant depending on the fixed
modes.

The order-zero flow still has allowance zero. Its diagonal
increments have order $-1$ with allowance at most three. Its cross
blocks have order $-3$ with the same allowance: use a diagonal
propagator on each side of the cross generator in its integral
equation. The direct commutator has orders $0,-1,-1$ in the
$SS,WW,$ and cross positions, with allowance at most three.
For example, in its transported $WW$ block one may place each
propagator cross entry in order $-1$ when paired with a
Schr\"odinger order-zero entry. Rule \eqref{npu:allowance-rule}
then gives allowance four, rather than estimating a needless
order-$-6$ product. The connection term costs at most five after
the two-derivative vector-field direction. Multiplying the already
prepared perturbation by these propagators increases its inherited
allowance by at most two in the cross products. The additional
twelve assigned to this stage is therefore conservative.

For the single combined weak map all nonidentity derivatives have
fixed finite support in both input and output. They may be assigned
any needed negative spatial order without a coefficient loss.
Multiplication by a column or row of the existing order-$1/2$
cross perturbation, followed by recovery of wave order $-1$, costs
at most two weights. The projected vector-field direction in its
connection term costs at most two more. This accounts for four
independently of $L$.

The tube uses $M^{-1}$ and $DZ$. In its finite-rank Hessian terms,
placing one full spatial weight on either coefficient vector
controls wave order $-1$; an inherited order-$1/2$ column then
costs at most two additional weights. The angle derivative in
$DZ$ and the products in $B=i^*\Omega_0$ cost at most two more;
the Hodge multiplier has negative order. Matrix inversion is tame
with one high factor. Eight therefore covers the tube, Hodge map,
and their fixed first and second differences.

Finally one spatial regularization suffices for the weighted matrix
class. Its generator has order $-3/2$ with no extra loss from its
fixed divisor. The bad-index cross part enters weighted order zero
after one coefficient weight. The product of cross orders $1/2$
and $-3/2$ has wave order $-1$ after at most two coefficient
weights by \eqref{npu:allowance-rule}. The time derivative costs
one angle weight. Every other integrand in the exact conjugation
formula is already in the weighted algebra and is conjugated using
the low/high exponential estimate. Eight is again more than needed.
These checks justify a total below $48$ with fixed-order jets.

The particular integers in the table are not essential for the
amplitude estimates. If a larger fixed allowance $b\ge48$ is used, replace the
input jet weight by $N=b+16$ and the comparison loss by $b$.
The homological exponents are unchanged by a fixed polynomial
coefficient weight. In the nonlinear scalar induction it suffices
to choose
\[
 B\ge2^{\max\{\nu_*+2,\,M_*+b+1\}}.
\]
The initial defect, correction, and preparation increment still
have powers $\varepsilon^{11},\varepsilon^8,\varepsilon^{10}$.
All added strip factors enter fixed constants or geometric factors
in the iteration index. Thus $L=12$ remains sufficient for any
such fixed budget, and the independence from $L$ is explicit.
\end{proof}

\subsubsection{The initial defect and mixed action-normal coefficient}
Let the scaled seed be $(\theta,Y,Z)=(\varphi,0,0)$, use zero
counterterm, and prescribe $\omega=\nabla h_L(\rho\xi)$.
The remaining scalar Hamiltonian starts at total physical degree
$L+1$. At the seed its normal derivative is $O(\varepsilon^L)$,
its angle derivative is $O(\varepsilon^{L+1})$, and its action
derivative is $O(\varepsilon^{L-1})$. The retained terms with two or
more normal factors contribute no seed forcing. Therefore
\begin{equation}\label{npu:initial-defect}
 \|\mathcal F(i_0,0)\|_{a,b,64}^{\mathrm{Lip}(\gamma/\rho)}
 \le C_L\varepsilon^{L-1},
\end{equation}
on fixed smaller initial strips, in the scaled component norm
$(\delta\theta,\rho^{-1}\delta y,\varepsilon^{-1}\delta z)$.
Normalized-action derivatives have the same powers: each derivative
of the seed physical amplitude is still $O(\varepsilon)$.

In unscaled variables the mixed coefficient is
$K_{11}=O(\varepsilon^{L-2})$, because one action derivative of the
normal forcing costs two amplitude powers. In the conformally
scaled Hamiltonian this becomes
\[
 \overline K_{11}=O(\varepsilon^{L-1}),\qquad
 \overline K_{20}=\rho[A+O(\rho)].
\]
On a fixed interior strip, a scaled embedding at distance $r$ from
the seed satisfies, by \eqref{npu:field-jets},
\[
 |\overline K_{20}-\rho A|\le C_L\rho(\rho+r),\qquad
 |\overline K_{11}|\le C_L(\varepsilon^{L-1}+\rho r).
\]
Thus the finite-dimensional twist inverse has size $O(\rho^{-1})$.
This factor will enter the geometric inverse explicitly.

\subsubsection{Choice of the preparation order}
The coefficient budget $48$, the profile weight $64$, the jet order
eight, and the vector-field loss two were fixed without using $L$.
The frequency and measure exponents depend on $d$ and the chosen
fixed KAM exponents, not on $L$. One may therefore first choose a
finite $L$ large enough to beat the resulting amplitude powers,
then choose its sparse offsets, prime and translation, and finally
decrease $\varepsilon$ below all the resulting $L$-dependent
constant thresholds.

With $\gamma=\varepsilon^{5/2}$ and
$\rho=\varepsilon^2$, a geometric correction estimate of size
$C\rho\gamma^{-2}\delta^{-\mu}e$
has amplitude factor $\varepsilon^{-3}$. The initial correction is
then $O_L(\varepsilon^{L-4})$ on a fixed initial loss, and
\eqref{npu:comparison} makes its normal-operator increment
$O_L(\varepsilon^{L-2})$. A quadratic defect constant
$C_L\varepsilon^{-6}$ also satisfies its initial smallness
condition when $L=12$, since
$\varepsilon^{-6}\varepsilon^{L-1}=\varepsilon^5\to0$.
The first correction is then $O_L(\varepsilon^8)$ and the first
new normal remainder is $O_L(\varepsilon^{10})$.
All these powers leave room for the geometric strip factors and a
ball of scaled radius $O(\varepsilon^2)$. This verifies the finite
preparation and initial-amplitude inputs to the induction in
Section~\ref{ni:section}, where its domain and inverse hypotheses
are maintained at every step.

\section{The geometric approximate inverse}
\label{ngi:section}

We reduce the linearized invariance equation to a triangular system
consisting of two tangential cohomological equations and the normal
equation. The averaged action equation is solved by the effective
twist matrix. Since the torus is only approximately invariant, the
reduction has two errors: the defect of the symplectic chart and the
change from the original torus to its isotropic correction. Both
errors are proportional to the invariance defect.

The construction in this section assumes a normal inverse at the
particular isotropic torus under consideration. The reducibility
argument supplies that inverse during the nonlinear iteration.
All loss exponents below are independent of the finite order $L$.

\subsection{The invariance equation and admissible tori}
Put $\rho=\varepsilon^2$, $I=\rho\xi$, $\xi\in[1,2]^d$, and write
the action and normal variables as
\[
 y=\rho Y,\qquad z=\varepsilon Z,
 \qquad \mathcal H_\varepsilon(\theta,Y,Z)
     =\rho^{-1}\widehat H(\theta,\rho Y,\varepsilon Z).
\]
Here $\widehat H(\theta,y,z)$ is the prepared Hamiltonian after the
action-angle substitution
$u_{k_i}=\sqrt{I_i+y_i}\,e^{-i\theta_i}$. The scaled Hamiltonian agrees with the one in
Section~\ref{npu:section}; $Z$ contains both normal species.
The pulled-back symplectic form is $\rho$ times the standard canonical
form in $(\theta,Y,Z)$. Hence the scaled equations are exactly the
canonical equations of $\mathcal H_\varepsilon$. A constant raw
action drift $\zeta$ is scaled as $\kappa=\zeta/\rho$. The local
Hamiltonian is $\mathcal H_\varepsilon+\kappa\cdot\theta$ and its
vector field is globally defined. The scaled invariance map is
\[
 \mathcal F(i,\kappa)
 =\partial_\omega i-X_{\mathcal H_\varepsilon}(i)+(0,\kappa,0),
 \qquad i=(\varphi+\vartheta,Y,Z).
\]
The correction variables, including $\kappa$, are measured in these
scaled coordinates throughout this section.

Use the analytic Wiener norm with the fixed joint jet weight $N=64$:
\[
 \|f\|_{a,b,N}=\sum_{\ell,n}
 e^{a|\ell|_1+b|n|}\langle\ell,n\rangle^{64}|f_{\ell,n}|.
\]
Tangential variables have no spatial index. Sum component norms and
use the usual real normal pairing. The parameter norm is
$\|f\|^\lambda=\sup_\xi\|f(\xi)\|+
\lambda\operatorname{Lip}_\xi f$, with $\lambda=\gamma/\rho$.
All frequency and embedding families below are on the same parameter
set. Suppose
\[
 \|\omega\|^{\sup}\le C_L,
 \quad \operatorname{Lip}_\xi\omega\le C_L\rho,
 \quad |\omega\cdot\ell|\ge\gamma\langle\ell\rangle^{-\tau_t}
 \quad(\ell\ne0).
\]
The cohomological inverse consequently satisfies
\begin{equation}\label{ngi:cohomology}
 \|\partial_\omega^{-1}\Pi_0f\|_{a-\delta,b,N}^{\lambda}
 \le C_L\gamma^{-1}\delta^{-\mu}\|f\|_{a,b,N}^{\lambda},
 \qquad \mu\ge2\tau_t+1.
\end{equation}
Indeed the parameter difference of the divisor costs
$\lambda\gamma^{-2}\operatorname{Lip}\omega\le C_L\gamma^{-1}$.
Here $\Pi_0$ removes the angle average.

The uniform scaled preparation supplies
\begin{equation}\label{ngi:field-jet}
 \|D^j(X_{\mathcal H_\varepsilon}-X_{H_{2,\varepsilon}})(i)
           [h_1,\ldots,h_j]\|_{a-\delta,b-\delta,N}^{\lambda}
 \le C_L\rho\delta^{-2}\prod_{q=1}^j\|h_q\|_{a,b,N}^{\lambda},
 \qquad 0\le j\le3,
\end{equation}
with the usual omission of the product when $j=0$ and bounded input
profiles. The quadratic Hamiltonian $H_{2,\varepsilon}$ is linear in
$Y$ and quadratic with constant coefficients in $Z$. The rescaled
square-root chart has uniform jets because $\xi+Y$ stays away from
zero. The two derivative loss in \eqref{ngi:field-jet} is independent
of $L$: the finite weak changes are treated as one finite-support
analytic map, not as $L$ consecutive losses.

We use the uniform preparation bounds of Section~\ref{npu:section}.
In particular, the finite normal conjugacies have uniform low norms,
while their higher coefficient norms obey polynomial Cauchy estimates.
The choices of coefficient loss $48$ and profile weight $N=64$ are
fixed throughout.

\begin{definition}[Admissible approximate torus]\label{ngi:admissible}
Fix interior widths $a_\#,b_\#$ with a positive separation from the
working widths. Constants may depend on this separation. An approximate
torus is called admissible if the following conditions hold:
\begin{enumerate}
\item $i$ and its isotropization $i^\flat$ have degree one, lie in
the fixed positive scaled action chart, and obey
$\|i-i_*\|_{a,b,N}^{\lambda},\|i^\flat-i_*\|_{a',b',N}^{\lambda}\le r$
on the widths used below, where $i_*=(\varphi,0,0)$ and $r$ is small.
In particular $\|D\vartheta\|_{a,0}<1/4$, and
$(D\Theta)^{-1}=(\mathrm{Id}+D\vartheta)^{-1}$ is uniformly
bounded on that same complex strip.
\item At $i^\flat$, the actual normal operator in the explicit
symplectic tube has a compatible family of real inverses satisfying
\begin{equation}\label{ngi:normal-admissible}
 \|L_N^{-1}f\|_{a-\delta,b-\delta,N}^{\lambda}
 \le C_N\gamma^{-1}\delta^{-\mu}\|f\|_{a,b,N}^{\lambda}.
\end{equation}
The constant $C_N$ is uniform over the admissible states and the
relevant widths. Compatibility means that inverses at overlapping
widths agree. The inverse acts on the full normal forcing space used
in the iteration, including the retained finite blocks.
\item With $a_A=\sigma_{\min}(A)>0$ and
$b_r=C_L(\varepsilon^{L-1}+\rho r)$, the fixed-interior smallness
conditions are
\begin{equation}\label{ngi:schur-small}
 C_L\bigl[\rho(\rho+r)+\gamma^{-1}b_r^2\bigr]
       \le \tfrac14\rho a_A,
 \qquad b_r^2\le C\rho\gamma.
\end{equation}
Constants here include the fixed-interior inverse bound; these
conditions will be verified below from a small controlled neighborhood.
\end{enumerate}
\end{definition}
The normal inverse in the second condition is constructed separately
at each iterate. The first and third conditions control the coordinate
chart and the finite-dimensional part of the inverse.

\subsection{Isotropic correction}
Use the standard scaled symplectic form $\Omega_0$ and set
\[
 E=\mathcal F(i,\kappa),\quad B=i^*\Omega_0,\quad
 \beta_j=\Omega_0(E,\partial_j i),\quad
 q_j=\Delta_\varphi^{-1}\sum_k\partial_kB_{kj}.
\]
The action drift adds the closed one-form $\kappa\cdot d\Theta$;
therefore $\partial_\omega B=d\beta$ still holds. With
$M=D\Theta$, put $i^\flat=(\Theta,Y+M^{-T}q,Z)$. The Hodge identity
gives exact isotropy. For $e=\|E\|_{a,b,N}^{\lambda}$, the cohomological
and product estimates imply the safe bounds
\begin{align}
 \|i^\flat-i\|_{a-2\delta,b-2\delta,N}^{\lambda}
   &\le C_L\gamma^{-1}\delta^{-(\mu+1)}e,
       \label{ngi:isocorrection}\\
 \|\mathcal F(i^\flat,\kappa)\|_{a-4\delta,b-4\delta,N}^{\lambda}
   &\le C_L\gamma^{-1}\delta^{-(\mu+3)}e.
       \label{ngi:isodefect}
\end{align}
In \eqref{ngi:isocorrection}, the exterior derivative and the Hodge
operator have cancelling orders; the extra derivative is the one in
$Di$. Multiplication by $M^{-T}$ is tame in the fixed jet norm.

For \eqref{ngi:isodefect}, subtract the two invariance equations.
The correction has only an action component. The linear quadratic
vector field is independent of actions, so it gives no difference.
The remaining difference is bounded by
\eqref{ngi:field-jet}, and $\partial_\omega(i^\flat-i)$ costs one
angle derivative. Two further strips cover both estimates. The
counterterm is unchanged. In particular, no constant defect term has
been introduced: the right-hand side is proportional to $e$.
The bound \eqref{ngi:isocorrection} will ensure that $i^\flat$
remains inside the admissible coordinate domain.

\subsection{A symplectic tube and the effective twist}
In scaled variables the tube is
\[
 G(\psi,\eta,w)=
 \bigl(\Theta(\psi),Y^\flat(\psi)+M^{-T}\eta+Cw,Z(\psi)+w\bigr),
 \qquad C=-M^{-T}(DZ)^*J.
\]
It is symplectic for $\Omega_0$. The factor $\rho$ has cancelled from
both the action and the normal parts of the physical symplectic form.
Let $\mathcal B=DG(\psi,0,0)$. Its exact action and inverse are
\[
 \mathcal B(\widehat\psi,\widehat\eta,\widehat w)
 =\bigl(M\widehat\psi,
       DY^\flat\widehat\psi+M^{-T}\widehat\eta+C\widehat w,
       DZ\widehat\psi+\widehat w\bigr),
\]
\[
 \widehat\psi=M^{-1}g_\theta,
 \quad \widehat w=g_z-DZ\widehat\psi,
 \quad \widehat\eta=M^T(g_y-DY^\flat\widehat\psi-C\widehat w).
\]
After one additional strip loss, the fixed jet norm satisfies
\begin{equation}\label{ngi:tube-bounds}
 \|\mathcal B\|+\|\mathcal B^{-1}\|\le C_L\delta^{-4},
 \qquad \|D^2G[h,k]\|\le C_L\delta^{-6}\|h\|\|k\|.
\end{equation}
These are polynomial losses. Uniform same-strip low bounds follow
from $N\ge2$ and the small $D\vartheta$ norm. In the higher jet norm,
the inverse-matrix identity or its convergent Neumann expansion gives
a tame bound with one higher coefficient norm. All factors in
\eqref{ngi:tube-bounds} involve only two angle derivatives, products,
and finite-dimensional matrix inversion. No negative amplitude power
occurs in these scaled formulas.

Write $K=\mathcal H_\varepsilon\circ G$. The subscripts in
$K_{20}$, $K_{11}$ and $K_{02}$ refer to the action and normal
degrees in its Taylor expansion at $(\eta,w)=(0,0)$:
\[
 K=K_{00}+K_{10}\cdot\eta+\langle K_{01},w\rangle
   +\tfrac12\eta\cdot K_{20}\eta
   +\langle K_{11}\eta,w\rangle
   +\tfrac12\langle K_{02}w,w\rangle+O_3(\eta,w).
\]
Here the coefficients depend on $\psi$ and the angle brackets in
the expansion denote the real normal pairing. Set
\[
 A_i=K_{20},\qquad B_i=K_{11},\qquad
 L_N=\partial_\omega-JK_{02}.
\]
On the fixed interior strip, the finite weak normal form and
\eqref{ngi:field-jet} give
\begin{equation}\label{ngi:twist-continuity}
 \|A_i-\rho A\|^{\lambda}\le C_L\rho(\rho+r),
 \qquad \|B_i\|^{\lambda}\le b_r.
\end{equation}
To check this directly,
\[
 A_i=M^{-1}\mathcal H_{YY}(i^\flat)M^{-T},\qquad
 B_i=(\mathcal H_{ZY}+C^*\mathcal H_{YY})(i^\flat)M^{-T}.
\]
The quadratic Hamiltonian contributes neither $YY$ nor $ZY$ Hessians.
At the seed the first is $\rho A+O(\rho^2)$; the normal-linear
weak normal form gives the second as $O(\varepsilon^{L-1})$.
Changing the scaled embedding by $r$ changes these nonlinear jets by
$O(\rho r)$ on the fixed interior strip. This proves
\eqref{ngi:twist-continuity}. On a variable strip loss $\delta$, the
same statements hold with an additional safe factor $\delta^{-6}$;
the amplitude powers remain unchanged.

Define the actual effective matrix using the compatible normal inverse,
\[
 \mathcal M_i=\left\langle A_i+B_i^*L_N^{-1}JB_i\right\rangle.
\]
We estimate this average on the fixed interior strip. This keeps
its inverse bound uniform as the stepwise width losses tend to zero. Equations \eqref{ngi:normal-admissible} and
\eqref{ngi:twist-continuity} imply
\[
 \|\mathcal M_i-\rho A\|^{\lambda}
 \le C_L\bigl[\rho(\rho+r)+\gamma^{-1}b_r^2\bigr].
\]
Hence \eqref{ngi:schur-small} gives
\begin{equation}\label{ngi:schur-inverse}
 \|\mathcal M_i^{-1}\|^{\lambda}\le C_L\rho^{-1}.
\end{equation}
The parameter estimate follows from the inverse difference identity;
the weighted Lipschitz norm of $\mathcal M_i$ is $O(\rho)$.
Self-adjointness of $L_N^{-1}J$ gives symmetry of $\mathcal M_i$.

For the intended scale $\gamma=\rho^{5/4}$, any neighborhood
$r\le c\varepsilon$ and any fixed $L\ge4$ satisfies
\eqref{ngi:schur-small} for sufficiently small $\varepsilon$.
The stronger choice $r\le c\varepsilon^2$ also works and is useful
for the later density reconstruction. Constants may depend on $L$,
but neither the amplitude exponents nor the strip losses do.

\subsection{Triangular inversion and the defect estimates}
For a forcing $f$, put $g=\mathcal B^{-1}f$. The principal triangular
system, including the action counterterm, is
\begin{equation}\label{ngi:triangular-system}
\begin{aligned}
 \partial_\omega\widehat\psi-A_i\widehat\eta-B_i^*\widehat w
      &=g_\theta,\\
 \partial_\omega\widehat\eta+M^T\widehat\kappa&=g_y,\\
 L_N\widehat w-JB_i\widehat\eta&=g_z.
\end{aligned}
\end{equation}
We first solve the action equation, then the normal equation, and
finally the angle equation. The constant part of the action correction
is chosen to make the last right-hand side have zero average. This gives
\begin{align*}
 \widehat\kappa&=\langle g_y\rangle,\qquad
 \eta^{\rm osc}=\partial_\omega^{-1}
             (g_y-M^T\widehat\kappa),\\
 W_0&=L_N^{-1}(g_z+JB_i\eta^{\rm osc}),
 \qquad W_c=L_N^{-1}JB_i,\\
 \eta_0&=-\mathcal M_i^{-1}
       \left\langle g_\theta+A_i\eta^{\rm osc}+B_i^*W_0\right\rangle,\\
 \widehat\eta&=\eta^{\rm osc}+\eta_0,
 \qquad \widehat w=W_0+W_c\eta_0,\\
 \widehat\psi&=\partial_\omega^{-1}
       (g_\theta+A_i\widehat\eta+B_i^*\widehat w).
\end{align*}
The last right-hand side has zero mean exactly. Set
\[
 T_i f=(\mathcal B(\widehat\psi,\widehat\eta,\widehat w),
                                  \widehat\kappa).
\]
This correction will be applied to the original $i$, not to $i^\flat$.
The chart is held fixed when evaluating $D\mathcal F(i)T_i$.

\begin{proposition}[Geometric approximate inverse]\label{ngi:inverse-proposition}
Assume $0<\gamma\le\rho\le1$ and the stated admissibility conditions.
Let $\mu$ be as in \eqref{ngi:normal-admissible} and
\eqref{ngi:cohomology}, and set
\[
 M_*=4\mu+48,\qquad N_*=5\mu+96.
\]
For sufficiently small current defect so that the isotropization
remains admissible, the construction above has the bounds
\begin{align}
 \|T_i f\|_{a-16\delta,b-16\delta,N}^{\lambda}
   &\le C_L\rho\gamma^{-2}\delta^{-M_*}
                         \|f\|_{a,b,N}^{\lambda},
       \label{ngi:T-bound}\\
 \|(D\mathcal F(i,\kappa)T_i-\mathrm{Id})f\|
       _{a-16\delta,b-16\delta,N}^{\lambda}
   &\le C_L\rho\gamma^{-3}\delta^{-N_*}
               \|\mathcal F(i,\kappa)\|_{a,b,N}^{\lambda}
               \|f\|_{a,b,N}^{\lambda}.
       \label{ngi:error-bound}
\end{align}
The derivative in the second line includes the counterterm variable.
There is no forcing-compatibility restriction. The exponents $M_*,N_*$ are independent of $L$.
\end{proposition}
\begin{proof}
We first track the amplitude factors, and then the analytic widths.
Put $b=b_r$. The input norm is $\|g\|$,
the cohomological and normal inverse factors are $C\gamma^{-1}$,
$\|A_i\|\le C\rho$, $\|B_i\|\le b$, and
$\|\mathcal M_i^{-1}\|\le C\rho^{-1}$.
The displayed formulas give, term by term,
\[
 \|\widehat\eta\|\le C\gamma^{-1}\|g\|,
 \quad
 \|\widehat w\|\le C\bigl(\gamma^{-1}+b\gamma^{-2}\bigr)\|g\|,
 \quad
 \|\widehat\psi\|\le C\rho\gamma^{-2}\|g\|,
\]
where $b^2\le C\rho\gamma$ and $\gamma\le\rho$ have been used.
For example the longest chain contains four $B_i$ factors, two normal
inverses, two cohomological inverses and one Schur inverse, so its
amplitude factor is bounded by
\[
 \rho^{-1}b^4\gamma^{-4}\le C\rho\gamma^{-2}.
\]
Every shorter chain is bounded by the same quantity. These estimates
hold in weighted parameter norm because each input factor satisfies
its corresponding weighted bound. Restoring strips, there are at
most two normal and two cohomological inverses. The at most four
nonlinear coefficient factors cost at most $\delta^{-24}$; input
and output tubes cost $\delta^{-8}$. The remaining fixed products,
counterterm factors and derivative recoveries fit within the surplus
$16$ powers in $M_*$. This proves \eqref{ngi:T-bound}.

For the first defect error put
$e^\flat=\mathcal F_{K+\kappa\Theta}(\psi,0,0)
             =\mathcal B^{-1}\mathcal F(i^\flat,\kappa)$.
The exact chart identity is
\[
 D\mathcal F(i^\flat,\kappa)\mathcal B h
   =\mathcal B D\mathcal F_{K+\kappa\Theta}(u_*)h
        +D^2G(u_*)[h,e^\flat].
\]
The counterterm derivative is transported exactly:
$\mathcal B(0,M^T\widehat\kappa,0)=(0,\widehat\kappa,0)$.
The difference between $D\mathcal F_{K+\kappa\Theta}$ and its
triangular part has the exact coefficients
\[
 \begin{pmatrix}
 De^\flat_\theta\widehat\psi\\
 De^\flat_y\widehat\psi-(De^\flat_\theta)^T\widehat\eta
                         +(D(Je^\flat_z))^*\widehat w\\
 De^\flat_z\widehat\psi
 \end{pmatrix}.
\]
Thus \eqref{ngi:isodefect}, \eqref{ngi:tube-bounds} and the solved
triangular system bound this error by
$C_L\rho\gamma^{-3}$ times the defect, the forcing, and a finite
power of $\delta^{-1}$.

The second error is the one caused by applying the correction at $i$
instead of $i^\flat$. The constant quadratic vector field and the
action drift cancel in the derivative difference, so
\eqref{ngi:field-jet} gives
\[
 \|(D\mathcal F(i,\kappa)-D\mathcal F(i^\flat,\kappa))v\|
 \le C_L\rho\delta^{-2}\|i-i^\flat\|\,\|v\|.
\]
Insert \eqref{ngi:isocorrection} and \eqref{ngi:T-bound}; its
amplitude factor is $\rho^2\gamma^{-3}\le\rho\gamma^{-3}$.
This also is proportional to the original defect.

For completeness, an allocation of the strips is: two losses for
isotropization, two for its defect, one for the tube coefficients,
at most four for the two normal and two cohomological solves, two
for products and transport, and three for the two error calculations.
Two further losses cover endpoint placement and the fixed jet norms.
The error powers are bounded by $M_*+\mu+48=N_*$.
This uses at most $16\delta$ in each width and proves
\eqref{ngi:error-bound}.
\end{proof}

\subsection{The quadratic Newton estimate}
For the Newton correction $(\Delta i,\Delta\kappa)=-T_i\mathcal F(i,\kappa)$,
the counterterm is affine and the quadratic principal vector field
has zero second derivative. Equation \eqref{ngi:field-jet} therefore
gives the Taylor bound with coefficient $C_L\rho\delta^{-2}$.
Combining it with the preceding proposition, and spending a fixed
additional fraction of the available strips if necessary, yields
\[
 \|\mathcal F(i+\Delta i,\kappa+\Delta\kappa)\|
 \le C_L\bigl(\rho\gamma^{-3}+\rho^3\gamma^{-4}\bigr)
           \delta^{-\nu_*}\|\mathcal F(i,\kappa)\|^2,
 \qquad \nu_*=8\mu+100.
\]
For $\rho^2\le\gamma\le\rho$, this simplifies to
$C_L\rho\gamma^{-3}\delta^{-\nu_*}\|\mathcal F\|^2$.
In particular, at $\gamma=\rho^{5/4}$ the correction factor is
$\rho\gamma^{-2}=\varepsilon^{-3}$ and the quadratic-error factor
is $\rho\gamma^{-3}=\varepsilon^{-11/2}$. A weaker common bound
$C_L\varepsilon^{-6}$ is also valid for $0<\varepsilon\le1$.

The finite preparation order can now be chosen using these fixed
amplitude exponents. In the coupled iteration, the normal inverse is
constructed at the current isotropic torus, the Schur estimate is
checked on the fixed interior strip, and the two corrections are kept
inside the admissible domain. The resulting quadratic defect bound is
the estimate used in Section~\ref{ni:section}.

\section{Normal reducibility and parameter exclusions}
\label{paper:reducibility}

\subsection{A scalar Melnikov set for the quartic reference operator}

Fix $d\ge2$ and distinct positive integers $k_1,\ldots,k_d$.
Write $k=(k_i)$, $\omega^0=(k_i^2)$, and choose a sound speed
$0<c<\min_i k_i$. Define
\[
 A_{ii}=0,\qquad A_{ij}=\frac{c^2}{(k_i+k_j)^2-c^2}\quad(i\ne j),
\]
and, for normal Schr\"odinger indices $n\notin\mathcal S:=\{k_i\}$
and wave indices $m\ne0$,
\[
 (g_n)_i=\frac{c^2}{(k_i+n)^2-c^2},\qquad
 (b_m)_i=\frac{c|m|}{(c\operatorname{sgn}m-2k_i)^2-m^2}.
\]
For $I\in Q_\rho=[\rho,2\rho]^d$, consider the exactly affine
\emph{reference} frequencies
\begin{equation}\label{ref-frequencies}
 \omega(I)=\omega^0+AI,\qquad
 \Omega^S_n(I)=n^2+g_n\cdot I,\qquad
 \Omega^W_m(I)=c|m|+b_m\cdot I.
\end{equation}
They are the diagonal coefficients of the quartic normal form in the
nonresonant sound-speed case. They are not asserted to be the exact
normal frequencies of the nonlinear PDE.
The reference is diagonal by definition; at rational noninteger sound
speed the actual quartic jet may also have resonant blocks, irrespective
of whether a scalar reference measure theorem applies.

For a normal species $a\in\{S,W\}$, put $\mathsf q_S=1$,
$\mathsf q_W=0$, and let its index set be as above. We use the angle
convention in which a Hamiltonian monomial
$e^{-i\ell\cdot\theta}\prod_{h=1}^{p}z_{a_h,n_h}^{\sigma_h}$,
where $\sigma_h=1$ means an unbarred coordinate and $\sigma_h=-1$
its conjugate, has divisor
\begin{equation}\label{ref-divisor}
 \Delta_{\ell,\boldsymbol a,\boldsymbol n,\boldsymbol\sigma}(I)
 =\ell\cdot\omega(I)+\sum_{h=1}^{p}\sigma_h\Omega^{a_h}_{n_h}(I).
\end{equation}
The gauge and momentum selection rules are
\begin{equation}\label{selection}
 \sum_i\ell_i+\sum_h\sigma_h\mathsf q_{a_h}=0,
 \qquad k\cdot\ell+\sum_h\sigma_h n_h=0.
\end{equation}
Here $\dot\theta=\omega$ and the tangential seed is
$u_{k_i}=\sqrt{I_i}e^{-i\theta_i}$. Thus the displayed monomial
has time factor $e^{-i\Delta t}$. In a doubled physical matrix, an
entry $e^{i\ell\cdot\theta}R^{ab}_\ell(n,m)$ instead has the
selection rules $k\cdot\ell+n-m=0$ and
$\sum_i\ell_i+q_a-q_b=0$, with charges
$q=(1,-1,0,0)$, and homological divisor
$\ell\cdot\omega+\lambda_a(n)-\lambda_b(m)$.
Converting a quadratic Hamiltonian monomial to a matrix entry exchanges
the canonical Fourier sign and uses the appropriate conjugate component;
the canonical and physical formulas therefore agree after relabeling.

We impose second Melnikov inequalities only for $p=2$ tuples satisfying
\eqref{selection}. In contrast, the first Melnikov inequalities below
are imposed for \emph{all} normal indices and all $\ell$, without a
selection restriction. This latter distinction permits an inverse of
the diagonal normal operator on the full angle--space function space.

\subsubsection{Generic sound speed and uniform transversality}
\begin{lemma}\label{generic-gradient}
For the fixed positive tangential set there is a countable set
$\mathcal E_{\mathcal S}$ of positive algebraic numbers such that,
whenever $c\notin\mathcal E_{\mathcal S}$, all denominators above are
nonzero, $A$ is invertible, and every action gradient of
\eqref{ref-divisor} is nonzero for:
\begin{enumerate}
\item $p=1$, arbitrary $\ell\ne0$ and arbitrary normal index;
\item $p=2$, $\ell\ne0$ and the selection rules \eqref{selection}.
\end{enumerate}
There is then a constant $\beta>0$, depending on $c,\mathcal S$, such
that all these gradients satisfy
\begin{equation}\label{uniform-gradient}
 |\nabla_I\Delta|\ge\beta|\ell|.
\end{equation}
In particular every positive transcendental $c$ lies outside the
exceptional set. This lemma does not cover $c=1$.
\end{lemma}
\begin{proof}
All entries are rational functions of $c$ with rational coefficients.
Their poles are among integer sound speeds. At infinity,
\[
 A\longrightarrow\Id-\boldsymbol1\boldsymbol1^T,
 \qquad g_n\longrightarrow-\boldsymbol1,
 \qquad b_m\longrightarrow0.
\]
The limiting matrix is invertible for $d\ge2$, so $\det A$ is not
identically zero. For a selected divisor, its gradient tends to
\[
 \ell-\Bigl(\sum_i\ell_i+\sum_h\sigma_h\mathsf q_{a_h}\Bigr)
       \boldsymbol1=\ell.
\]
It is therefore a nonzero rational vector whenever $\ell\ne0$.

For an unrestricted first wave divisor, the limit is
$\ell-(\sum_i\ell_i)\boldsymbol1$, nonzero for $\ell\ne0$ and
$d\ge2$. For a first Schr\"odinger divisor the limit is
$\ell-(\sum_i\ell_i+\sigma)\boldsymbol1$. It can vanish only when
$d=2$ and $\ell=-\sigma(1,1)$. In that case the exact gradient is
$\sigma(g_n-A(1,1)^T)$. If it vanished identically as a rational
function, then
\[
 (k_1+n)^2=(k_1+k_2)^2=(k_2+n)^2.
\]
Subtracting gives $n=-(k_1+k_2)/2$, which would imply
$|k_1-k_2|=2(k_1+k_2)$, impossible for distinct positive $k_i$.
Thus this gradient is also not identically zero.

For each divisor the common zeros of its gradient are contained in
the finite algebraic zero set of a nonzero component numerator.
Take their countable union, together with poles and zeros of
$\det A$. This constructs $\mathcal E_{\mathcal S}$. The argument
at $c\to\infty$ is used only to exclude a rational-function identity;
it does not change the assumed physical range $c<\min k_i$.

To prove uniformity, put $a=\sigma_{\min}(A)>0$ and
$B_0=\sup_n|g_n|+\sup_m|b_m|<\infty$.
Both normal coefficient sequences tend to zero at infinity. For
$|\ell|\ge4B_0/a+1$, the triangle inequality gives a lower bound
$a|\ell|/2$. The remaining $\ell$ lie in a finite set. For a first
divisor, sufficiently large normal indices again give this lower bound.
For a selected second divisor with bounded $\ell$, momentum forces
both normal indices to be large if either one is sufficiently large.
Their two coefficient vectors are then small, and the same lower
bound applies. Only finitely many tuples remain. Their gradients
are nonzero by the preceding argument; the minimum of their ratios
$|\nabla_I\Delta|/|\ell|$, together with $a/2$, gives $\beta>0$.
\end{proof}

\subsubsection{Limiting wave divisors and their tails}
For a wave difference term take signs $+,-$. Momentum gives
$n-m=-k\cdot\ell=:q$. If $n,m$ have the same spatial sign
$s\in\{1,-1\}$, then
\begin{equation}\label{wave-limit}
 \Delta=\ell\cdot(\omega-sc k)+(b_n-b_m)\cdot I.
\end{equation}
If $q=0$, the normal frequencies cancel identically and the divisor
is just $\ell\cdot\omega$.

Choose a fixed integer
$N_*\ge2\max_{i,s}|cs-2k_i|+2$. Writing $n=sx$, $x>0$, gives
\[
 (b_{sx})_i=\frac{cx}{(cs-2k_i)^2-x^2},\qquad
 \left|\frac{\dd}{\dd x}(b_{sx})_i\right|\le\frac{3c}{x^2}
 \quad(x\ge N_*).
\]
The derivative formula is
$c((cs-2k_i)^2+x^2)/((cs-2k_i)^2-x^2)^2$.
It follows, for same-sign indices with $\min(|n|,|m|)\ge N_*$,
that
\begin{equation}\label{tail-correction}
 |(b_n-b_m)\cdot I|
 \le\frac{6cd\rho\,|n-m|}{\min(|n|,|m|)^2}.
\end{equation}

Suppose all three limiting vectors obey
\begin{equation}\label{three-diophantine}
 |\ell\cdot(\omega+sc k)|\ge2\gamma\langle\ell\rangle^{-\tau_0},
 \quad s\in\{-1,0,1\},\quad \ell\ne0.
\end{equation}
Then every same-sign wave difference with
\begin{equation}\label{tail-threshold}
 \min(|n|,|m|)\ge N_\ell:=N_*+1+
 \left\lceil\sqrt{\frac{6cd\rho|k\cdot\ell|
                                 \langle\ell\rangle^{\tau_0}}\gamma}
 \right\rceil
\end{equation}
satisfies
$|\Delta|\ge\gamma\langle\ell\rangle^{-\tau_0}$.
This is a uniform exclusion of an entire infinite tail, not a union
bound over infinitely many independent resonances.

\subsubsection{The reference Cantor set}
\begin{theorem}\label{reference-cantor}
Assume $d\ge2$, $0<c<\min\mathcal S$ and
$c\notin\mathcal E_{\mathcal S}$. Choose
\[
 \tau_0>d-1,\qquad \tau_1\ge\tau_0,\qquad
 \tau_1>d-1+\frac{\tau_0+1}{2}.
\]
For example $\tau_0=2d+2$, $\tau_1=3d+3$ suffice.
There are $\rho_0,\gamma_*,C>0$, depending on the fixed data, such
that for $0<\rho\le\rho_0$ and $0<\gamma\le\gamma_*\rho$, a closed
set $\mathcal C_{\rho,\gamma}\subset Q_\rho$ has the following
properties:
\begin{enumerate}
\item The three limiting Diophantine conditions
\eqref{three-diophantine} hold.
\item For every $\ell\in\Z^d$, every normal index and both signs,
\[
 |\ell\cdot\omega+\sigma\Omega_n^a|
 \ge\gamma\langle\ell\rangle^{-\tau_1}.
\]
These first Melnikov inequalities have no momentum restriction.
\item Every selected second divisor \eqref{ref-divisor}, $p=2$,
satisfies the same lower bound, except the identically zero
$\ell=0$ diagonal action terms, which are retained.
\item The relative excluded measure satisfies
\begin{equation}\label{reference-measure}
 \frac{|Q_\rho\setminus\mathcal C_{\rho,\gamma}|}{\rho^d}
 \le C\left(\frac\gamma\rho+\sqrt{\frac\gamma\rho}\right).
\end{equation}
\end{enumerate}
Thus $\gamma=\rho^{1+\delta}$, $\delta>0$, gives a set of relative
measure tending to one as $\rho\to0$.
\end{theorem}
\begin{proof}
An affine function with gradient of norm at least $b|\ell|$ has a
sublevel slab $|F|<h$ in $Q_\rho$ of measure at most
$2\sqrt d\,h\rho^{d-1}/(b|\ell|)$: slice along a coordinate where
the gradient has magnitude at least $b|\ell|/\sqrt d$.
Applying this to the three limiting vectors, whose derivative is
$A$, bounds their relative bad measure by $C\gamma/\rho$ because
$\sum_{\ell\ne0}\langle\ell\rangle^{-(\tau_0+1)}<\infty$.

For each fixed $\ell\ne0$, it remains to count the possible normal
tuples not already protected by \eqref{tail-threshold}. Frequencies
and their action corrections are uniformly bounded by their leading
growth plus $O(\rho)$.
\begin{itemize}
\item An unrestricted first Schr\"odinger divisor can be small only
if $|n|\le C\langle\ell\rangle^{1/2}$; a first wave divisor requires
$|n|\le C\langle\ell\rangle$.
\item For two Schr\"odinger variables with opposite signs, momentum
fixes $n-m=q$. If $q=0$, the normal terms cancel. Otherwise
$n^2-m^2=q(n+m)$ bounds the number of potentially resonant pairs by
$C\langle\ell\rangle$. For equal signs, $n^2+m^2$ gives an even
smaller count.
\item For a mixed Schr\"odinger--wave pair, momentum implies
$|m|\le |n|+|k||\ell|$. Smallness of the divisor then gives
$n^2\le C\langle\ell\rangle+c|n|$, so there are only
$C\langle\ell\rangle^{1/2}$ possibilities for $n$, and $m$ is fixed
by momentum and the signs.
\item Wave sums and wave differences with opposite spatial signs
have at most $C\langle\ell\rangle$ possibilities. Same-sign wave
differences have, outside the protected tail, at most
$C(N_\ell+|k\cdot\ell|)$ possibilities. The case $q=0$ again reduces
to the tangential divisor.
\end{itemize}
Since $\gamma\le\rho$ and $\tau_0>d-1\ge1$, the total count is at most
\[
 C\sqrt{\rho/\gamma}\,
       \langle\ell\rangle^{(\tau_0+1)/2}.
\]
By Lemma~\ref{generic-gradient}, each remaining affine divisor has
gradient at least $\beta|\ell|$. Apply the slab estimate with
$h=\gamma\langle\ell\rangle^{-\tau_1}$ and sum. The relative loss
is bounded by
\[
 C\sqrt{\gamma/\rho}
 \sum_{\ell\ne0}
 \langle\ell\rangle^{-(\tau_1+1-(\tau_0+1)/2)},
\]
which converges by the stated exponent condition.

At $\ell=0$, all nonzero first normal frequencies are bounded away
from zero for small $\rho$, except possibly the Schr\"odinger zero
mode. That mode satisfies
\[
 \Omega^S_0=\sum_i\frac{c^2I_i}{k_i^2-c^2}
 \ge\rho\sum_i\frac{c^2}{k_i^2-c^2}>0.
\]
Choose $\gamma_*$ below this positive coefficient, and shrink
$\rho_0$ if needed. For selected second divisors at $\ell=0$, gauge
and momentum leave either diagonal action terms or wave sums with
opposite spatial indices. The latter have nonzero leading frequency
$\pm2c|n|$ and are safe for small $\rho$. This completes the exclusions.
The intersection of the closed lower-bound conditions is closed.
\end{proof}

\subsection{A genuine inverse for the diagonal reference}
Define the diagonal normal operator on doubled canonical normal
coordinates by its multipliers
\[
 (\mathcal D_I f)_{\ell,n,a,\sigma}
   =i\bigl(\ell\cdot\omega(I)+\sigma\Omega^a_n(I)\bigr)
           f_{\ell,n,a,\sigma}.
\]
For $I\in\mathcal C_{\rho,\gamma}$, Fourier division gives
\begin{equation}\label{diagonal-inverse}
 \|\mathcal D_I^{-1}f\|_{H^s(\T^{d+1})}
 \le\gamma^{-1}\|f\|_{H^{s+\tau_1}}.
\end{equation}
The loss is only in the angle Fourier weight; the displayed joint
Sobolev norm is a convenient weaker notation. This is an inverse on
the full normal function space, not merely on equivariant forcing.

For normalized parameters $I=\rho\xi$, put
$\lambda=\gamma/\rho$ and use the weighted norm
$\|F\|^{\mathrm{Lip}(\lambda)}=\sup\|F\|+\lambda\operatorname{Lip}_\xi F$.
The identity $D^{-1}-\widetilde D^{-1}
=D^{-1}(\widetilde D-D)\widetilde D^{-1}$ and
\[
 |D(\xi)-D(\xi')|
 \le C\rho\langle\ell\rangle|\xi-\xi'|
\]
give the uniform tame parameter estimate
\begin{equation}\label{diagonal-inverse-lip}
 \|\mathcal D^{-1}f\|_{H^s}^{\mathrm{Lip}(\gamma/\rho)}
 \le C\gamma^{-1}
       \|f\|_{H^{s+2\tau_1+1}}^{\mathrm{Lip}(\gamma/\rho)}.
\end{equation}
Likewise a momentum- and gauge-compatible quadratic homological
equation for the reference frequencies can be solved off its retained
diagonal by dividing each matrix entry by \eqref{ref-divisor}. In the
Fourier envelope norms of Section~\ref{paper:regularization} this preserves
the spatial order and costs $\tau_1$ coefficient indices, or
$2\tau_1+1$ in the weighted Lipschitz estimate.

\subsection{Stability and a two-threshold measure estimate}
The stronger discrete tail estimate \eqref{tail-correction} is available
for the explicit quartic reference. For perturbed diagonal frequencies
one can avoid assuming a discrete derivative asymptotic by separating
the limiting-divisor threshold from the final Melnikov threshold.

\begin{proposition}[Stable diagonal families]\label{stable-family}
Keep the generic sound speed and tangential set above. Suppose real
frequency families on $Q_\rho$ have the form
\[
 \widetilde\omega=\omega+e,\qquad
 \widetilde\Omega^S_n=\Omega^S_n+e^S_n,\qquad
 \widetilde\Omega^W_n=\Omega^W_n+e^W_n,
\]
where for some fixed $C,\kappa>0$,
\begin{align*}
 |e|+\sup_n|e^S_n|+\sup_{n\ne0}|n|\,|e^W_n|
 &\le C\rho^{1+\kappa},\\
 \|D_Ie\|+\sup_n|D_Ie^S_n|
       +\sup_{n\ne0}|n|\,|D_Ie^W_n|
 &\le C\rho^{\kappa}.
\end{align*}
Assume these are $C^1$ families. Choose
\[
 \tau_0>d-1,\qquad \tau_1>\tau_0+d-1.
\]
For sufficiently small $\rho$ and
$0<\gamma\le\Gamma\le\gamma_*\rho$, there is a closed parameter set
on which the limiting inequalities for
$\widetilde\omega,\widetilde\omega\pm ck$ hold with constant
$2\Gamma$ and exponent $\tau_0$, and all the first and selected
second Melnikov inequalities hold with constant $\gamma$ and exponent
$\tau_1$. Its relative excluded measure is at most
\begin{equation}\label{two-scale-measure}
 C'\left(\frac\Gamma\rho+\frac\gamma\Gamma\right).
\end{equation}
For example $\Gamma=\rho^{1+a}$ and
$\gamma=\rho^{1+2a}$, $a>0$, give relative loss $O(\rho^a)$.
The diagonal inverse estimates \eqref{diagonal-inverse} and
\eqref{diagonal-inverse-lip} hold for these perturbed diagonal families.
\end{proposition}
\begin{proof}
Let $a_0=\sigma_{\min}(A)$ and let $\beta$ be the uniform reference
gradient constant. For a first or selected second divisor with
$\ell\ne0$, its gradient differs from the reference vector by at most
$3C\rho^\kappa|\ell|$, after enlarging $C$ for the finitely many
species. Require
\[
 3C\rho^\kappa\le\frac{\beta}{2\sqrt d},\qquad
 C\rho^\kappa\le\frac{a_0}{2\sqrt d}.
\]
For each divisor fix a coordinate of its constant reference gradient
having magnitude at least $\beta|\ell|/\sqrt d$. The perturbed
derivative retains its sign and at least half this magnitude on the
whole cube. Thus the slicing estimate remains valid, with twice its
constant, even though the divisor is no longer affine. The second
displayed condition does the same for limiting divisors.

The wave assumptions and the explicit reference formula imply
\[
 |\widetilde\Omega^W_n-c|n||\le C_1\rho/|n|.
\]
For same-sign indices, the correction in a wave difference is bounded
by $2C_1\rho/\min(|n|,|m|)$, without a discrete derivative estimate.
Under the limiting inequality with threshold $2\Gamma$, all indices
with
\[
 \min(|n|,|m|)\ge
 1+\left\lceil2C_1\frac\rho\Gamma
                    \langle\ell\rangle^{\tau_0}\right\rceil
\]
are safe. For fixed $\ell$, the remaining potentially resonant tuples
therefore number at most
$C_2(\rho/\Gamma)\langle\ell\rangle^{\tau_0}$, using the previous
counts and $\tau_0>1$. Each finite Melnikov slab has relative measure
at most $C_3(\gamma/\rho)\langle\ell\rangle^{-(\tau_1+1)}$.
Their sum is $O(\gamma/\Gamma)$ because
$\tau_1+1-\tau_0>d$. Limiting exclusions contribute
$O(\Gamma/\rho)$. The zero-angle-index cases remain safe because
their $O(\rho)$ or nonzero leading lower bounds dominate the specified
$o(\rho)$ changes. This proves \eqref{two-scale-measure}.
The derivative estimates in normalized parameters remain
$O(\rho\langle\ell\rangle)$, proving the stated inverse estimates.
\end{proof}

The proposition is an interface theorem for already diagonalized real
normal frequencies. It does not assert that the actual operator has
such a diagonalization. Its hypotheses require only an order-$-1$
bound on acoustic frequency corrections, not a full asymptotic series.

\subsection{Analytic reducibility in the weighted normal algebra}

This section proves an abstract linear theorem. Its hypothesis is a
\emph{prepared normal operator in a common system of coordinates}.
The theorem does not assert that the moving normal operator of the
Zakharov equation has already been put into this form. In particular,
its smallness hypothesis is an amplitude estimate, in addition to a
spatial-order statement.

\subsubsection{A closed weighted matrix algebra}
Use doubled physical components $a\in\{S+,S-,W+,W-\}$ and set
\[
 q=(1,-1,0,0),\qquad
 w_{S\pm}(n)=1,\qquad w_{W\pm}(n)=\langle n\rangle^{1/2}.
\]
The normal component index sets are respectively
$\mathbb Z\setminus\mathcal S$, $\mathbb Z\setminus(-\mathcal S)$,
$\mathbb Z\setminus\{0\}$, and $\mathbb Z\setminus\{0\}$.
Matrices are extended by zero at missing component indices. Write
$W(n)=\operatorname{diag}(w_a(n))$. For a Fourier matrix
\[
 R(\theta)^a_b(n,m)=\sum_{\ell\in\mathbb Z^d}
             R^a_{b,\ell}(n,m)e^{i\ell\cdot\theta},
\]
define, for $a,b>0$,
\begin{equation}\label{ar-algebra-norm}
 |R|_{a,b}:=\sum_{\ell\in\mathbb Z^d,\,j\in\mathbb Z}
 e^{a|\ell|_1+b|j|}
 \sup_{n-m=j}\|W(n)R_\ell(n,m)W(m)\|_{\mathrm{op}}.
\end{equation}
The repeated letter $a$ in a component superscript is only a component
label; subscripts $a,b$ of the norm denote strip widths. On a parameter
set $E\subset[1,2]^d$, use
\[
 |R|_{a,b,E}^{\operatorname{Lip}(\lambda)}
 =\sup_{\xi\in E}|R(\xi)|_{a,b}
 +\lambda\sup_{\xi\ne\xi'\in E}
       \frac{|R(\xi)-R(\xi')|_{a,b}}{|\xi-\xi'|},
 \qquad \lambda=\gamma/\rho.
\]
The same notation is used for finite-dimensional frequency vectors.

\begin{lemma}[Weighted ideal]\label{ar-algebra}
The matrices with finite norm \eqref{ar-algebra-norm} form a Banach
algebra, with
\[
 |RS|_{a,b}\le |R|_{a,b}|S|_{a,b},\qquad
 |RS|_{a,b}^{\operatorname{Lip}(\lambda)}
 \le |R|_{a,b}^{\operatorname{Lip}(\lambda)}
       |S|_{a,b}^{\operatorname{Lip}(\lambda)}.
\]
The identity belongs to its unitization, and
$e^S-1$ belongs to the algebra with norm at most $e^{|S|}-1$.
These statements hold after imposing the gauge and momentum rules
\begin{equation}\label{ar-selection}
 R^a_{b,\ell}(n,m)\ne0\ \Longrightarrow\
 k\cdot\ell+n-m=0,\qquad
 \sum_i\ell_i+q_a-q_b=0.
\end{equation}
They also preserve the usual doubled reality condition and the
Hamiltonian Lie algebra under commutators and exponentials.
\end{lemma}
\begin{proof}
In a product with intermediate spatial index $p$,
\[
 W(n)R(n,p)S(p,m)W(m)
 =[W(n)R(n,p)W(p)]W(p)^{-2}[W(p)S(p,m)W(m)].
\]
Since $\|W(p)^{-2}\|\le1$, summation of the two Fourier convolutions
proves the product bound. The parameter difference of a product is
estimated by the product rule. Completeness and the exponential estimate
follow from absolutely convergent series. The two equations in
\eqref{ar-selection} add under matrix multiplication, since the
intermediate index and component charge cancel. Reality and symplecticity
are the usual algebraic involution and Lie-group identities.
\end{proof}

The class contains bounded Schr\"odinger blocks, acoustic blocks
whose entries gain one derivative in the symmetric weight
$\sqrt{\langle n\rangle\langle m\rangle}$, and cross blocks with
at least the indicated half-derivative weight. It therefore contains
analytic Fourier-envelope operators of Schr\"odinger order zero,
acoustic order $-1$, and cross order $-3/2$ or smaller. An order
assertion without the envelope norm in \eqref{ar-algebra-norm} is not
by itself a verification of this hypothesis.

For clarity, a real Hamiltonian normal equation is written as
$\mathcal L=\omega\cdot\partial_\theta+i(\Lambda+R)$.
With $\Sigma=\operatorname{diag}(1,-1,1,-1)$, its zero-order matrix obeys
$R^*\Sigma=\Sigma R$, together with the doubled conjugation relation. The
homological generators obey $S^*\Sigma+\Sigma S=0$ and the corresponding real
relation. Thus $e^S$ is a real symplectic transformation of the normal
fibres. All adjoints here include the spatial matrix indices, and
relations between angle Fourier coefficients use $\ell\mapsto-\ell$.

\subsubsection{Statement and quantitative hypotheses}
Keep the tangential set, reference frequencies, generic sound speed,
and reference-gradient constant $\beta>0$ of
Lemma~\ref{generic-gradient}. Choose
\begin{equation}\label{ar-exponents}
 \tau_0>\max\{1,d-1\},\qquad
 \tau>\tau_0+d-1,
 \qquad P=\lceil2\tau+2\rceil.
\end{equation}
Let $a_0,b_0>0$, $\delta_0=\min\{a_0/4,1/4\}$, and
$Q=[1,2]^d$. Parameters are $I=\rho\xi$, $\xi\in Q$.
Allow a fixed real Lipschitz tangential-frequency correction
$e(\xi)$ and put $\omega_*(\xi)=\omega(\rho\xi)+e(\xi)$.
The reference doubled diagonal is
\begin{align*}
 \lambda^0_{S+}(n)&=\Omega^S_n(\rho\xi),&
 \lambda^0_{S-}(n)&=-\Omega^S_{-n}(\rho\xi),\\
 \lambda^0_{W+}(n)&=\Omega^W_n(\rho\xi),&
 \lambda^0_{W-}(n)&=-\Omega^W_{-n}(\rho\xi).
\end{align*}
The appearance of $-n$ in the conjugate components is essential.

\begin{theorem}[Analytic linear reducibility]\label{ar-theorem}
For the fixed data above, there are constants $\rho_*,\gamma_*,c_*,C>0$
such that the following holds. Suppose
\[
 0<\rho<\rho_*,\qquad
 0<4\gamma\le\Gamma\le\gamma_*\rho,
\]
and a real Hamiltonian operator on the fixed doubled normal space has
the prepared form
\begin{equation}\label{ar-prepared}
 \mathcal L_0=\omega_*\cdot\partial_\theta+i\Lambda^0+iR_0(\theta,\xi),
 \qquad
 |e|^{\operatorname{Lip}(\gamma/\rho)}
 +|R_0|_{a_0,b_0,Q}^{\operatorname{Lip}(\gamma/\rho)}
 \le r_0\le c_*\gamma\delta_0^P.
\end{equation}
Assume $R_0$ obeys \eqref{ar-selection}. Then there is a compact set
$\mathcal C_\infty\subset Q$ with
\begin{equation}\label{ar-measure}
 |Q\setminus\mathcal C_\infty|
 \le C\left(\frac\Gamma\rho+\frac\gamma\Gamma\right),
\end{equation}
real globally Lipschitz normal frequencies $\Omega^{S,\infty}_n$,
$\Omega^{W,\infty}_n$, and real symplectic transformations
$\mathcal T(\theta,\xi)$ on $\mathcal C_\infty$, such that
\begin{equation}\label{ar-conjugation}
 \mathcal T^{-1}\mathcal L_0\mathcal T
 =\omega_*\cdot\partial_\theta+i\Lambda^\infty.
\end{equation}
Here $\Lambda^\infty$ has the same doubled sign convention, and
\begin{align}
 |\mathcal T-1|_{a_0/2,b_0}^{\operatorname{Lip}(\gamma/\rho)}
 +|\mathcal T^{-1}-1|_{a_0/2,b_0}^{\operatorname{Lip}(\gamma/\rho)}
 &\le C\frac{r_0}{\gamma\delta_0^P},\label{ar-T-bound}\\
 \sup_n|\Omega^{S,\infty}_n-\Omega^S_n|^{\operatorname{Lip}(\gamma/\rho)}
 +\sup_{n\ne0}\langle n\rangle
       |\Omega^{W,\infty}_n-\Omega^W_n|^{\operatorname{Lip}(\gamma/\rho)}
 &\le Cr_0.\label{ar-frequency-bound}
\end{align}
The frequency norms in \eqref{ar-frequency-bound} are understood with
a uniform supremum and a uniform Lipschitz seminorm over indices.
On $\mathcal C_\infty$ all unrestricted first normal divisors and all
selected second divisors, apart from the retained zero-angle diagonal,
are bounded below by $\gamma\langle\ell\rangle^{-\tau}$.
Moreover
\[
 |\ell\cdot(\omega_*+sck)|\ge
 2\Gamma\langle\ell\rangle^{-\tau_0}
 \quad(\ell\ne0,\ s=-1,0,1).
\]
No spatial regularity is lost by the resulting normal inverse.
\end{theorem}

The theorem is scalar: at an exceptional sound speed the actual
quartic resonant blocks cannot be replaced by the displayed diagonal
without a separate proof. In particular this theorem does not apply
to $c=1$ simply by substituting $c=1$ into the reference formulas.

\subsubsection{Homological estimate and preservation of the domain}
Let $\Lambda$ be a current real diagonal with global frequency
corrections of weighted Lipschitz size at most $Cr_0$. Suppose the
selected divisors for $|\ell|_1\le N$ satisfy
$|\ell\cdot\omega_*+\lambda_a(n)-\lambda_b(m)|
\ge\gamma\langle\ell\rangle^{-\tau}$ away from the retained diagonal.
Let $Z$ be the $(\ell,j)=(0,0)$ componentwise diagonal of $R$, and let
$P_N=\Pi_NR-Z$, where $\Pi_N$ truncates angle Fourier indices.
Solve
\begin{equation}\label{ar-homological}
 [\omega_*\cdot\partial_\theta+i\Lambda,S]=-iP_N,
 \qquad
 S^a_{b,\ell}(n,m)
 =-\frac{(P_N)^a_{b,\ell}(n,m)}
 {\ell\cdot\omega_*+\lambda_a(n)-\lambda_b(m)}.
\end{equation}
The retained entries of $S$ vanish. The doubled Hamiltonian symmetries
of the denominator give the real Hamiltonian generator relations for
$S$. Its selection rules are unchanged.

The parameter variation of every denominator is bounded by
$C\rho\langle\ell\rangle|\xi-\xi'|$. Indeed the reference gradients
are uniformly bounded, and the corrections contribute at most
$C r_0/\lambda=C\rho(r_0/\gamma)$ to the Lipschitz constant.
Consequently the reciprocal denominator has weighted Lipschitz norm
at most $C\gamma^{-1}\langle\ell\rangle^{2\tau+1}$.
Entrywise multiplication by this scalar preserves all spatial weights.
For $0<\delta\le1$,
\begin{equation}\label{ar-S-bound}
 |S|_{a-\delta,b}^{\operatorname{Lip}(\lambda)}
 \le C\gamma^{-1}\delta^{-P}
             |R|_{a,b}^{\operatorname{Lip}(\lambda)}.
\end{equation}
The finite component dimension causes only a fixed constant when passing
from entrywise division to the matrix operator norm. The analytic bound
uses $\sup_{t\ge0}e^{-\delta t}\langle t\rangle^{2\tau+1}
\le C\delta^{-P}$; no count of lattice points is needed in this
Fourier $\ell^1$ norm.

There is no hidden use of a bounded Schr\"odinger principal operator.
For each finite $N$, $S$ is an angle trigonometric polynomial and
\eqref{ar-homological} shows that
$[i\Lambda,S]=-iP_N-\omega_*\cdot\partial_\theta S$ is bounded.
Exponential spatial coefficient decay maps finitely supported vectors
into the domain of $\Lambda$. The bounded commutator identity extends
from this core by closure, showing that $S$, $e^S$ and $e^{-S}$ preserve
that domain. Thus the conjugation identities are identities of closed
operators, initially on analytic angle functions with normal spatial
regularity $H^2$ in Schr\"odinger components and $H^1$ in wave
components. Their bounded remainder identities extend to the ambient
normal space. The domain argument does not enter the smallness estimates.

\subsubsection{A convergent iteration with explicit sequences}
Set $\chi=3/2$ and
\begin{align*}
 \delta_n&=\delta_0 2^{-n},&
 a_n&=a_0-\sum_{j<n}\delta_j,\\
 N_0&=\lceil8/\delta_0\rceil,&
 N_n&=\lceil N_0 3^n\rceil,\\
 \gamma_n&=\gamma(1+2^{-n}),&
 \mathfrak r_n&=r_0\exp(1-\chi^n).
\end{align*}
Thus $a_\infty=a_0-2\delta_0\ge a_0/2$.
First restrict to the fixed limiting-divisor set
\[
 \mathcal C_0=\{\xi\in Q:
 |\ell\cdot(\omega_*+sck)|\ge
 2\Gamma\langle\ell\rangle^{-\tau_0}
 \text{ for every }\ell\ne0,\ s=-1,0,1\}.
\]
At step $n$, define $\mathcal C_{n+1}\subset\mathcal C_n$ by the
unrestricted first and selected second Melnikov inequalities for the
current frequencies $\Omega^n$, all $|\ell|_1\le N_n$, and threshold
$\gamma_n\langle\ell\rangle^{-\tau}$. The retained diagonal entries
are omitted. All zero-angle inequalities not retained hold uniformly
when $\rho_*,\gamma_*,c_*$ are sufficiently small, by the zero-angle
classification in the reference theorem. In particular the normal
Schr\"odinger zero mode has reference frequency bounded below by
a positive constant times $\rho$, because $c<\min k_i$; its total
correction is $O(r_0)\ll\rho$.

Inductively write, on $\mathcal C_n$,
\[
 \mathcal L_n=\omega_*\cdot\partial_\theta+i\Lambda^n+iR_n,
 \qquad |R_n|_{a_n,b_0}^{\operatorname{Lip}(\lambda)}\le\mathfrak r_n.
\]
Solve \eqref{ar-homological} on $\mathcal C_{n+1}$ with cutoff $N_n$,
and set $\mathcal L_{n+1}=e^{-S_n}\mathcal L_ne^{S_n}$,
$\Lambda^{n+1}=\Lambda^n+Z_n$ there. Each real diagonal increment is
extended to $Q$ with its Lipschitz constant preserved: apply scalar
McShane extension to an independent real component, then clip to its
original range, and copy the doubled conjugate component. For each
wave frequency extend $\langle n\rangle Z_{n,nn}$ and divide by
$\langle n\rangle$ afterwards. The resulting global diagonal
increment has weighted supremum and Lipschitz bounds at most a fixed
constant times $\mathfrak r_n$. Its restriction to the current Cantor
set is unchanged. No extension of the off-diagonal remainder is used.

The exact conjugation, with $T_n=(1-\Pi_{N_n})R_n$, gives
\begin{align*}
 R_{n+1}=T_n
 &+\int_0^1 e^{-tS_n}[R_n,S_n]e^{tS_n}\,dt\\
 &-\int_0^1\int_0^t e^{-sS_n}[P_{N_n},S_n]e^{sS_n}\,ds\,dt.
\end{align*}
It follows from Lemma~\ref{ar-algebra} that, whenever the generator
norm is bounded by a fixed small constant,
\begin{equation}\label{ar-recurrence}
 |R_{n+1}|_{a_{n+1},b_0}^{\operatorname{Lip}(\lambda)}
 \le e^{-N_n\delta_n}\mathfrak r_n
       +C\gamma^{-1}\delta_n^{-P}\mathfrak r_n^2.
\end{equation}
The first term is at most $\mathfrak r_{n+1}/2$, since
$N_n\delta_n\ge8\chi^n$. The ratio of the second term to
$\mathfrak r_{n+1}$ is at most
\[
 C\frac{r_0}{\gamma\delta_0^P}
 2^{nP}\exp\{1-(2-\chi)\chi^n\}.
\]
The supremum over $n\ge0$ is finite. Shrinking $c_*$ by this fixed
constant closes the induction. The same estimates show
\[
 \sum_n |S_n|_{a_{n+1},b_0}^{\operatorname{Lip}(\lambda)}
 \le C\frac{r_0}{\gamma\delta_0^P},\qquad
 \sum_n\mathfrak r_n\le Cr_0.
\]
They prove convergence of the product of exponentials, its inverse,
and the globally extended frequency corrections, with
\eqref{ar-T-bound}--\eqref{ar-frequency-bound}.

For later use, the same choice of $c_*$ ensures
\begin{equation}\label{ar-old-divisors}
 2\mathfrak r_n\le
 (\gamma_n-\gamma_{n+1})\langle N_n\rangle^{-\tau}
 =\gamma 2^{-n-1}\langle N_n\rangle^{-\tau}
 \qquad(n\ge0).
\end{equation}
Indeed $\langle N_n\rangle\le(11/\delta_0)3^n$, and
\[
 \sup_{n\ge0}(2\,3^\tau)^n e^{1-\chi^n}<\infty.
\]
The inequality follows from $P\ge\tau$ and
$r_0/\gamma\le c_*\delta_0^P$. Thus all required smallness conditions
are consequences of the single displayed hypothesis
\eqref{ar-prepared}, with a sufficiently small constant depending on
the fixed data. They introduce no additional power of $\gamma$.

\subsubsection{Cantor measure and the limiting Melnikov inequalities}
The global frequency extensions have uniform bounds
\[
 \sup_n|\Omega^{S,j}_n-n^2|\le C\rho,\qquad
 \sup_{m\ne0}|m|\,|\Omega^{W,j}_m-c|m||\le C\rho
 \quad\text{for every iteration number }j.
\]
Their deviations from the affine reference have Lipschitz constant in
the original action variable $I$ at most $Cr_0/\gamma$.
This includes the fixed correction $e$ in $\omega_*$. Choose $c_*$ so
small that, for every nonzero-angle first or selected second divisor,
the error has Lipschitz constant at most
$\beta|\ell|_1/(2\sqrt d)$ relative to its constant reference gradient.
For the limiting divisors use the analogous bound involving the least
singular value of $A$. One coordinate of each reference gradient has
magnitude at least $\beta|\ell|_1/\sqrt d$, after adjusting $\beta$
for norm equivalence. Along that coordinate the full, merely Lipschitz
divisor is strictly monotone, with slope in the difference-quotient
sense at least half the reference slope. The one-dimensional sublevel
estimate and Fubini therefore apply without assuming differentiability.

This proves $|Q\setminus\mathcal C_0|\le C\Gamma/\rho$. For finite
Melnikov exclusions the relative measure of each extended divisor slab
is bounded by
\begin{equation}\label{ar-one-slab}
 C\frac\gamma\rho\langle\ell\rangle^{-\tau-1},
\end{equation}
uniformly in the step, since $\gamma_n\le2\gamma$.

The acoustic tail is protected by $\mathcal C_0$ at every step. For
same-sign wave indices with $n-m=-k\cdot\ell$ and spatial sign $s$,
\[
 \ell\cdot\omega_*+\Omega^{W,j}_n-\Omega^{W,j}_m
 =\ell\cdot(\omega_*-sck)+E,
 \qquad |E|\le\frac{2C\rho}{\min(|n|,|m|)}.
\]
If the minimum exceeds
$1+\lceil2C(\rho/\Gamma)\langle\ell\rangle^{\tau_0}\rceil$,
the divisor is at least
$\Gamma\langle\ell\rangle^{-\tau_0}$, which dominates all finite
thresholds because $2\gamma\le\Gamma$ and $\tau\ge\tau_0$.
Using the reference first-divisor, Schr\"odinger, mixed, and acoustic
counts, the number of potentially excluded tuples at a fixed
$\ell\ne0$ is therefore at most
\begin{equation}\label{ar-count}
 C(\rho/\Gamma)\langle\ell\rangle^{\tau_0}.
\end{equation}
For completeness: first Schr\"odinger and mixed tuples contribute
$O(\langle\ell\rangle^{1/2})$, first wave and Schr\"odinger differences
contribute $O(\langle\ell\rangle)$, wave sums and opposite-sign wave
differences contribute $O(\langle\ell\rangle)$, and the remaining
same-sign wave differences contribute the acoustic cutoff plus
$O(|k\cdot\ell|)$. Momentum determines the second normal index in
every selected pair. Cancellation cases that do not depend on the
normal index are already protected by the limiting condition.
This explains both the factor $\rho/\Gamma$ and the restriction
$\tau_0>1$.

Finally \eqref{ar-old-divisors} means that, on $\mathcal C_n$, every
inequality previously imposed with $|\ell|_1\le N_{n-1}$ automatically
survives the frequency update and the new threshold. Thus only the new
shell $N_{n-1}<|\ell|_1\le N_n$ can be excluded at step $n$ (with
$N_{-1}=0$). A fixed nonzero angle index is newly tested at exactly
one step. Multiplying \eqref{ar-one-slab} by \eqref{ar-count} and
summing over these disjoint shells gives
\[
 |\mathcal C_0\setminus\mathcal C_\infty|
 \le C\frac\gamma\Gamma
 \sum_{\ell\ne0}\langle\ell\rangle^{-(\tau+1-\tau_0)}
 \le C'\frac\gamma\Gamma,
\]
because $\tau+1-\tau_0>d$. This proves \eqref{ar-measure}.
For any fixed divisor, let the iteration number tend to infinity after
its angle index is below the cutoff. Uniform convergence of the normal
frequencies and $\gamma_n\downarrow\gamma$ give the asserted limiting
Melnikov inequalities. Passing to the limit in the conjugation on any
slightly smaller analytic angle strip proves
\eqref{ar-conjugation}; by uniqueness of analytic continuation the
operator identity has the asserted analytic domain. This finishes the
proof of Theorem~\ref{ar-theorem}.

\subsubsection{The actual inverse supplied by the conditional theorem}
For $0<b\le b_0$, use the vector analytic norm
\[
 \|f\|_{a,b}=\sum_{\ell,n,a'}
       e^{a|\ell|_1+b|n|}|f_{\ell,n}^{a'}|.
\]
Operators from the weighted algebra act boundedly on this space,
since all weights $w_{a'}$ are at least one. Fixed finite-component
norm-equivalence constants are harmless. Put
$\mathcal D_\infty=\omega_*\cdot\partial_\theta+i\Lambda^\infty$.
The unrestricted first Melnikov inequalities prove, for
$0<\sigma<\min\{a,1\}$ and $a\le a_0/2$,
\begin{align*}
 \|\mathcal D_\infty^{-1}f\|_{a-\sigma,b}
 &\le C\gamma^{-1}\sigma^{-\tau}\|f\|_{a,b},\\
 \|\mathcal D_\infty^{-1}f\|_{a-\sigma,b}^{\operatorname{Lip}(\gamma/\rho)}
 &\le C\gamma^{-1}\sigma^{-(2\tau+1)}
                   \|f\|_{a,b}^{\operatorname{Lip}(\gamma/\rho)}.
\end{align*}
Hence
\begin{equation}\label{ar-actual-inverse}
 \mathcal L_0^{-1}=
 \mathcal T\mathcal D_\infty^{-1}\mathcal T^{-1},\qquad
 \|\mathcal L_0^{-1}f\|_{a-\sigma,b}^{\operatorname{Lip}(\gamma/\rho)}
 \le C\gamma^{-1}\sigma^{-(2\tau+1)}
                   \|f\|_{a,b}^{\operatorname{Lip}(\gamma/\rho)}.
\end{equation}
This is an inverse of the entire prepared linear operator on the full
normal forcing space. It is not a Neumann series with an angle-loss
operator. Spatial Sobolev versions follow by inserting polynomial
spatial weights and using the fixed exponential decay in $n-m$;
the Sobolev regularity index is unchanged. The angle derivative loss
and the parameter weight remain explicit.

\subsection{Reducibility for the retained-block reference}

The preceding scalar theorem has a block-reference extension which is
suited to the original sound speed $c=1$. The extension uses the
reciprocal-prime arithmetic and the finite quartic-block arithmetic;
its preparation hypothesis is verified for the actual moving-normal
operator in Sections~\ref{npu:section} and~\ref{ni:section}.

Fix an odd prime $P>d$ and work first at speed $c=1/P$. Choose the
positive tangential indices $k_i=K+m_i$ with fixed distinct offsets
and $K$ sufficiently large for the disjointness, ellipticity,
nonproportional-radical, and trace-gradient conclusions above.
The prime-sublattice arithmetic applies to the unmodified scalar
frequencies. Retain and diagonalize every disjoint quartic wave block.
The reference canonical frequencies of the two new coordinates are
\[
 \Omega^{P_{ab}}=T_{ab}-\beta_{ab},\qquad
 \Omega^{Q_{ab}}=-T_{ab}-\beta_{ab},
 \quad
 \beta_{ab}=\sqrt{(B_{ab}\cdot I)^2/4-\kappa_{ab}^{\,2}I_aI_b}.
\]
Their canonical momentum labels are $r_{ab}=-q_{ab}>0$ and
$-r_{ab}$, both with gauge charge zero. Their constant frequency
parts are respectively $-cr_{ab}$ and $cr_{ab}$. The unmodified
coordinate $z_{r_{ab}}$ remains present with label $r_{ab}$ and
constant frequency $cr_{ab}$. These facts are part of the reference,
not perturbative corrections to the original wave labels.

\subsubsection{The labelled matrix algebra and equivariant forcing}
Let $\mathcal J$ denote all doubled normal coordinates after the finite
phase rotations and the Bogoliubov diagonalizations. Each
$\alpha\in\mathcal J$ has a momentum label $\nu_\alpha\in\mathbb Z$,
a gauge charge $q_\alpha\in\{-1,0,1\}$, and a reference diagonal
frequency $\lambda^B_\alpha(I)$. Conjugation defines an involution
$\alpha\mapsto\bar\alpha$ satisfying
\[
 \nu_{\bar\alpha}=-\nu_\alpha,
 \quad q_{\bar\alpha}=-q_\alpha,
 \quad \lambda^B_{\bar\alpha}=-\lambda^B_\alpha.
\]
Schr\"odinger coordinates have their original momentum labels and
charges; wave coordinates, including the new ones, have charge zero.
For example the three wave coordinates with label $r_{ab}$ are
$P_{ab}$, $\overline{Q}_{ab}$, and $z_{r_{ab}}$. Their reference
frequencies are
\[
 T_{ab}-\beta_{ab},\qquad T_{ab}+\beta_{ab},
 \qquad \Omega^W_{r_{ab}}.
\]
Distinct pairs have distinct $r_{ab}$, and no $r_{ab}$ is a removed
positive wave index from another pair. Thus each momentum label has
at most three wave coordinates and two Schr\"odinger coordinates.
In particular its doubled multiplicity is at most five.

Group a matrix by momentum labels $\nu,\mu$, padding the finite fibres
by zero to dimension five. Assign weight $1$ to a Schr\"odinger
coordinate and $\langle\nu\rangle^{1/2}$ to a wave coordinate. The
norm \eqref{ar-algebra-norm}, with $n,m$ replaced by $\nu,\mu$ and
the diagonal weight matrices replaced accordingly, defines the same
closed weighted algebra. The product proof only uses
$\|W(\nu)^{-2}\|\le1$ and bounded fibre multiplicity. It is
unaffected by repeated momentum labels. The physical selection rules
become
\begin{equation}\label{rr-selection}
 R^\alpha_{\beta,\ell}\ne0\ \Longrightarrow\
 k\cdot\ell+\nu_\alpha-\nu_\beta=0,
 \qquad \sum_i\ell_i+q_\alpha-q_\beta=0.
\end{equation}

At this stage use the first-divisor arithmetic that has actually been
proved, namely the selected one. Define the equivariant forcing space
$\mathscr E$ by
\begin{equation}\label{rr-forcing}
 f_{\ell,\alpha}=0\quad\text{unless}\quad
 k\cdot\ell+\nu_\alpha=0,\qquad
 \sum_i\ell_i+q_\alpha=0.
\end{equation}
Every selected matrix preserves $\mathscr E$: add the two equalities
in \eqref{rr-selection} to the corresponding equalities for the input
coefficient. Diagonal Fourier division also preserves it. Consequently
all products, exponentials, and inverse constructions below act on
$\mathscr E$. An assertion about arbitrary normal forcing would require
unrestricted first-divisor arithmetic and is not silently included.

The finite relabelling is compatible with the usual spatial regularity
norms: it changes only finitely many fixed physical modes. Norm-equivalence
constants may depend on $K$ and the fixed tangential set. The phase
rotations and the finite Bogoliubov transformation need not be close to
the identity; they are part of the preparation before applying the
small-remainder theorem.
When the actual tangential frequency is $\omega_*=\omega^{(4)}+e$,
the phase rotation contributes the additional diagonal term
$-(e_b-e_a)$ on its rotated coordinate. After the finite Bogoliubov
change this is a bounded finite matrix of size $O(|e|)$; it must be
included in the prepared remainder, rather than omitted from the
reference comparison.

\subsubsection{A finite reference core protected for the entire iteration}
The reference frequencies have the form
$\lambda^B_\alpha(\rho\xi)=\lambda^{B,0}_\alpha+
\rho F_\alpha(\xi)$ for the finite block coordinates; the functions
$F_\alpha$ are fixed smooth functions on $[1,2]^d$. Their gradients
are uniformly bounded there, because each block gap is bounded below
by a positive constant times $\rho$. The unmodified scalar frequency
gradients are also uniformly bounded.

Let $a_A>0$ be the least singular value of $A$. Choose a fixed integer
$L_*$ sufficiently large that a coordinate of $A\ell$ dominates
the sum of any two normal-frequency gradients whenever
$|\ell|_1>L_*$. Concretely, if every such sum has Euclidean norm at
most $M_B$, a choice larger than $4\sqrt d\,M_B/a_A$, with an
additional fixed norm-equivalence factor, suffices. For these angle
indices, a selected first or second divisor has a fixed-sign derivative
in that coordinate, of magnitude at least $c_A|\ell|_1$ on the
entire action box. The same remains true under sufficiently small
Lipschitz perturbations of the frequencies.

For unmodified scalar divisors at any nonzero angle index, the
reciprocal-prime lemma instead supplies the uniform gradient bound
$\beta|\ell|_1$. Only the finite collection $\mathfrak F$ of
block-containing selected first and second tuples with
$0<|\ell|_1\le L_*$ remains. Finiteness follows from finite block
number and bounded momentum-label multiplicity: if a second coordinate
is unmodified, its momentum label is fixed by the selection rule.
For $D\in\mathfrak F$, write
\[
 \Delta_D^B(\rho\xi)=d_D+\rho f_D(\xi).
\]
If $d_D\ne0$, this divisor is uniformly safe for small $\rho$.
If $d_D=0$, the finite-block arithmetic gives
$f_D\not\equiv0$ and
\begin{equation}\label{rr-core-sublevel}
 |\{\xi\in[1,2]^d:|f_D(\xi)|<h\}|
 \le C_D h^{1/4}\qquad(0<h\le1).
\end{equation}
Its proof uses a nonzero algebraic-norm polynomial of degree at most
four. This estimate concerns the explicit reference functions and
requires no differentiability assumption on future frequency changes.

For a prescribed preparation bound $r_0$, exclude once and for all
the finite reference set
\begin{equation}\label{rr-fixed-core}
 \bigcup_{D\in\mathfrak F}
 \{\xi:|\Delta_D^B(\rho\xi)|<2\gamma+C_{\rm core}r_0\}.
\end{equation}
Here $C_{\rm core}$ is larger than $L_*+2C_{\rm freq}$, where
$C_{\rm freq}r_0$ bounds the total normal-frequency change in the
convergent linear iteration. Such a constant is fixed before choosing
the smallness constant. The term $L_*r_0$ also covers a fixed
tangential-frequency correction of supremum size $r_0$.
The excluded measure is bounded by
\begin{equation}\label{rr-fixed-core-measure}
 C\left(\frac{\gamma+r_0}{\rho}\right)^{1/4}.
\end{equation}
On the complement, every divisor in this finite core remains at least
$2\gamma$ throughout the iteration and at the limit. In particular it
meets all thresholds
$\gamma_n\langle\ell\rangle^{-\tau}$ with
$\gamma_n=\gamma(1+2^{-n})$.

The zero-angle cases do not need a sublevel exclusion. The coordinate
diagonal is retained. Within one repeated momentum fibre the only
small non-diagonal gap is
\[
 \Omega^{P_{ab}}+\Omega^{Q_{ab}}=-2\beta_{ab},
 \qquad 2\beta_{ab}\ge c_B\rho.
\]
Differences involving $z_{r_{ab}}$ have nonzero leading parts
$\pm2cr_{ab}$. Distinct pairs cannot couple at zero angle because
their positive labels differ; mixed Schr\"odinger--wave entries are
excluded there by gauge charge. These gaps survive the total
$O(r_0)$ normal correction when $r_0\ll\gamma\ll\rho$.
The selected first conditions have no zero-angle component: the
Schr\"odinger charge is nonzero, and all wave momentum labels are
nonzero.

\subsubsection{Conditional analytic corollary}
\begin{theorem}[Prime-sublattice normal reducibility]\label{rr-theorem}
Fix the reciprocal-prime block reference above. Let the angle and
spatial coefficient strips be $a_0,b_0>0$, set
$\delta_0=\min\{a_0/4,1/4\}$, and choose exponents
\[
 \tau_0>\max\{1,d-1\},\qquad
 \tau>\tau_0+d-1,
 \qquad P_*=\lceil2\tau+2\rceil.
\]
There are constants $c_*,\rho_*,\gamma_*,C>0$, depending on the fixed
reference, such that the following holds. Suppose
\[
 0<\rho<\rho_*,\qquad
 0<4\gamma\le\Gamma\le\gamma_*\rho,
 \qquad \lambda=\gamma/\rho,
\]
and an actual prepared real Hamiltonian normal operator has the form
\begin{equation}\label{rr-prepared}
 \mathcal L_0=\omega_*\cdot\partial_\theta+i\Lambda^B+iR_0,
 \qquad \omega_*=\omega^0+A\rho\xi+e(\xi),
\end{equation}
in the labelled coordinates above, with exact selection rules
\eqref{rr-selection}, and
\[
 |e|^{\operatorname{Lip}(\lambda)}
 +|R_0|_{a_0,b_0,[1,2]^d}^{\operatorname{Lip}(\lambda)}
 \le r_0\le c_*\gamma\delta_0^{P_*}.
\]
Then on a compact parameter set $\mathcal C_\infty$ there is a real
symplectic selected transformation $\mathcal T$ such that
\[
 \mathcal T^{-1}\mathcal L_0\mathcal T
 =\omega_*\cdot\partial_\theta+i\Lambda^\infty.
\]
Its excluded relative measure satisfies
\begin{equation}\label{rr-measure}
 |[1,2]^d\setminus\mathcal C_\infty|
 \le C\left[
 \frac\Gamma\rho+\frac\gamma\Gamma
       +\left(\frac\gamma\rho\right)^{1/4}\right].
\end{equation}
The transformation and normal-frequency corrections satisfy the bounds
\eqref{ar-T-bound}--\eqref{ar-frequency-bound}, with the wave weight
understood as $\langle\nu_\alpha\rangle$. All selected first and
second Melnikov inequalities hold with constant $\gamma$ and exponent
$\tau$, except for the retained zero-angle coordinate diagonal.
The operator therefore has a normal inverse on $\mathscr E$ with
\begin{equation}\label{rr-inverse}
 \|\mathcal L_0^{-1}f\|_{a-\sigma,b}^{\operatorname{Lip}(\lambda)}
 \le C\gamma^{-1}\sigma^{-(2\tau+1)}
           \|f\|_{a,b}^{\operatorname{Lip}(\lambda)},
 \quad f\in\mathscr E,\quad a\le a_0/2,\quad b\le b_0,
\end{equation}
for $0<\sigma<\min\{a,1\}$. There is no spatial regularity loss.
\end{theorem}
\begin{proof}
Use the iteration and explicit sequences from
Theorem~\ref{ar-theorem}, in the finite-multiplicity weighted algebra.
The current divisor Lipschitz constant in normalized parameters is
still $O(\rho\langle\ell\rangle)$: the finite radical reference has
bounded action gradient, and the total extended normal-frequency
change has action Lipschitz constant $O(r_0/\gamma)$. Thus the
homological estimate, the quadratic recurrence, the global scalar
extensions of real diagonal increments, domain preservation, and the
convergent product proof apply without any change in the powers of
$\gamma$ or in the angle loss.

Start with the intersection of the three limiting-divisor set and
the complement of \eqref{rr-fixed-core}. The finite core is now safe
at every step by its uniform reference margin. The chosen smallness
constant simultaneously ensures all zero-angle gaps survive, the
unmodified scalar transversality persists, and the high-angle-index
block transversality persists. The finite core contributes
\eqref{rr-fixed-core-measure}; since $r_0\le c_*\gamma$, this is
bounded by the last term of \eqref{rr-measure}.

Outside the finite core, the measure of each potentially resonant
tuple at fixed nonzero $\ell$ is at most
$C(\gamma/\rho)\langle\ell\rangle^{-\tau-1}$ by the fixed-sign
coordinate derivative. The unmodified acoustic tail has the same
asymptotics and the same labels as before. The limiting conditions
protect same-sign acoustic differences above
$C(\rho/\Gamma)\langle\ell\rangle^{\tau_0}$, so the previous total
count remains
$C(\rho/\Gamma)\langle\ell\rangle^{\tau_0}$.
At fixed $\ell$ each selected first divisor has only boundedly many
possible coordinates by \eqref{rr-forcing}. Each block-containing
selected second divisor also adds only boundedly many possibilities,
because the block coordinate is in a fixed finite list and momentum
fixes the other label. These finite additions fit the same count.

The estimate
$2\mathfrak r_n\le(\gamma_n-\gamma_{n+1})
\langle N_n\rangle^{-\tau}$ preserves all old conditions. Hence each
angle index is newly excluded in only one cutoff shell, and summation
gives $C\gamma/\Gamma$ as before. Limiting exclusions contribute
$C\Gamma/\rho$. This proves \eqref{rr-measure} and the limiting
Melnikov inequalities. The selected conjugacy preserves
$\mathscr E$, and the selected first inequalities invert the diagonal
on exactly that space. Conjugating its Fourier inverse proves
\eqref{rr-inverse}.
\end{proof}

\subsubsection{A strengthened tangential choice gives a full forcing inverse}
\begin{corollary}[Full normal inverse on the prime sublattice]
\label{rr-full-inverse}
In addition to the hypotheses of Theorem~\ref{rr-theorem}, choose
\[
 P>d,\qquad
 \left(\frac{d(d-1)}P\right)=-1,\qquad
 m_i\in P\mathbb Z,\qquad K\not\equiv0\pmod P.
\]
Here the symbol is the Legendre symbol, and $K$ still satisfies all
the finite large-translation requirements. Then the parameter set can
be chosen so that every unrestricted first normal divisor satisfies
the same Melnikov inequality. The measure estimate
\eqref{rr-measure}, the conjugacy bounds, and the inverse estimate
\eqref{rr-inverse} hold on the \emph{full} normal angle--space forcing
space, with no condition \eqref{rr-forcing} on $f$.
\end{corollary}
\begin{proof}
The strengthened prime arithmetic proves nonzero action gradients for
unrestricted scalar first divisors whose leading energy vanishes.
For bounded nonzero $|\ell|$, only finitely many normal indices can
give small first divisors. Among them, a nonzero leading energy is an
integer multiple of $1/P$ and remains separated from zero for small
$\rho$, uniformly throughout the iteration. The remaining finite
scalar collection has nonzero affine gradients, whose fixed-sign
components survive the $O(r_0/\gamma)$ Lipschitz corrections. For
large $|\ell|$, $A\ell$ dominates every bounded reference
normal-frequency gradient, with no gauge or momentum condition
required. Thus every potentially excluded unrestricted scalar first
divisor has the ordinary first-order slab estimate.

Enlarge $\mathfrak F$ to include all unrestricted first tuples with
a block coordinate and bounded angle index. This still adds only
finitely many tuples. The block nonidentity theorem and the same
degree-four sublevel estimate apply, and the enlarged one-time margin
protects them throughout the iteration. At zero angle index, all
unrestricted first frequencies have a nonzero leading term except
the Schr\"odinger zero mode. That mode has
\[
 \Omega^S_0(\rho\xi)
 =\rho\sum_i\frac{c^2\xi_i}{k_i^2-c^2}\ge c_0\rho>0,
\]
and its $O(r_0)$ correction is harmless after shrinking the fixed
constants.

At fixed nonzero $\ell$, unrestricted first Schr\"odinger tuples
contribute $O(\langle\ell\rangle^{1/2})$, unrestricted first wave
tuples contribute $O(\langle\ell\rangle)$, and the finite block
coordinates contribute $O(1)$. These counts fit the existing bound
$C(\rho/\Gamma)\langle\ell\rangle^{\tau_0}$ because $\tau_0>1$.
The old-cutoff stability and disjoint-shell summation are unchanged.
The first conditions now permit diagonal Fourier division for
arbitrary normal forcing, proving the full inverse assertion.
\end{proof}

For every fixed finite $d\ge2$ the strengthened prime exists by the
Dirichlet/quadratic-reciprocity argument given in the arithmetic
section. A sparse offset set can first be multiplied by $P$, and
arbitrarily large permitted translations $K$ can then be chosen.
This changes constants and finite exceptional labels, but none of
the convergence or measure exponents.

\subsubsection{Extension to every positive rational physical sound speed}
Let the original sound speed be $c_{\rm phys}=a/b>0$, where
$a,b$ are coprime positive integers. Choose an odd prime $P>d$ such
that
\[
 P\nmid b,\qquad \left(\frac{d(d-1)}P\right)=-1.
\]
Such primes exist by the same Dirichlet/quadratic-reciprocity argument,
after removing the finitely many prime divisors of $b$. Set
$M=aP$ and $Q=bP$. The invariant spatial sublattice $M\mathbb Z$
and the scaling
\[
 u(t,x)=M U(M^2t,Mx),\qquad
 \eta(t,x)=M^2N(M^2t,Mx)
\]
convert the physical system into the normalized system at speed
$c'=c_{\rm phys}/M=1/Q$.

\begin{corollary}[Rational-speed arithmetic and conditional inverse]
The preceding block arithmetic, reference measure estimates, and
conditional full normal inverse extend to this normalized system.
Choose fixed sparse offsets divisible by $P$ when $Q$ is odd and
by $2P$ when $Q$ is even, and then choose sufficiently large
$K\not\equiv0\pmod P$. All constants may depend on the fixed
physical rational speed and on the chosen sublattice.
\end{corollary}
\begin{proof}
Work in $\mathbb Z_{(P)}$. Replacing the reciprocal-prime denominator
$P$ by $Q=bP$ in the exact coefficient formulas gives
\[
 A_{ij}=\frac1{Q^2(k_i+k_j)^2-1},\qquad
 (g_n)_i=\frac1{Q^2(k_i+n)^2-1},
\]
\[
 (b_n)_i=\frac{Q|n|}
 {(\operatorname{sgn}n-2Qk_i)^2-Q^2n^2}.
\]
Since $v_P(Q)=1$, all denominators remain units and the congruences
$A\equiv\mathrm{Id}-\boldsymbol1\boldsymbol1^T\pmod{P^2}$,
$g_n\equiv-\boldsymbol1\pmod{P^2}$, and $b_n\equiv0\pmod P$
are unchanged. The exact acoustic pair decomposition now reads
$Q[T_0u_i+QT_1v_i]$, with $u_i\equiv1\pmod{P^2}$ and
$v_i\in\mathbb Z_{(P)}$. The selected-divisor valuation proof is
therefore identical, because $b$ is a unit and $P\nmid d$.

For an unrestricted first wave divisor with zero leading energy,
$|n|=-\sigma Q\ell\cdot k^2$ again gains one factor of $P$;
the invertibility of $A$ modulo $P$ rules out a zero gradient.
For the Schr\"odinger first divisor, the common nonzero tangential
residue and the same Legendre-symbol contradiction apply unchanged.
Nonzero low-angle leading energies are integer multiples of $1/Q$
and are safe for sufficiently small actions.

For $k_i<k_j$, the quartic resonant pair indices are
\[
 p_{ij}=\frac{(k_j-k_i)[1+Q(k_i+k_j)]}{2},\qquad
 q_{ij}=\frac{(k_j-k_i)[1-Q(k_i+k_j)]}{2}.
\]
If $Q$ is
odd their integrality follows from parity as before; if $Q$ is even,
the chosen even gaps give integrality. Their leading terms are
$\pm QK(k_j-k_i)$. Distinct gaps separate for large $K$, and equal
gaps force equal sums when indices agree. A collision between a
positive removed index and the opposite of a negative one would
require $Q(s-s')=2$, impossible since $Q\ge3$.

All ellipticity, trace, and distinct-square-class proofs used only
fixed $0<c'<1/2$, integer pair indices, and a sufficiently large
translation. They therefore apply at $c'=1/Q$. The finite label
multiplicity and the acoustic tail estimates are unchanged, so the
conditional reducibility and full forcing inverse have the same
exponents and measure bounds, with different fixed constants.
\end{proof}

This extension supplies the arithmetic and linear inverse used
by the nonlinear construction at positive rational physical speeds.
It makes no stability assertion outside the invariant
$M\mathbb Z$ subspace.

\subsection{Incremental reducibility along the nonlinear iteration}

The shrinking-strip issue can be resolved at the linear level by
reusing the preceding diagonalization. The following proposition makes
the comparison hypothesis explicit. The sequence of operators is an
input to this linear proposition. Section~\ref{ni:section} constructs
that sequence from the actual nonlinear Newton scheme.

Use either the generic-speed reference of Theorem~\ref{ar-theorem},
or the reciprocal-prime block reference with the strengthened full-first
choice of Corollary~\ref{rr-full-inverse}. Write the reference as
$\Lambda^B$ in both cases. In the latter case all indices and weights
are the changed momentum labels. Put
\[
 p_*=\lceil2\tau+2\rceil,\qquad
 \kappa_*=\tau+1-\tau_0-d>0.
\]
The parameter weight throughout is the fixed number $\lambda=\gamma/\rho$.
The tangential frequency
$\omega_*=\omega^0+A\rho\xi+e(\xi)$ is also fixed throughout.

\subsubsection{Statement with a summable strip budget}
Choose $a_0,b_0>0$, and set
\[
 h=\min\{a_0/16,1/16\},\qquad h_j=h2^{-j},\qquad
 a_{-1}=a_0,\qquad a_j=a_{j-1}-4h_j.
\]
Thus $a_\infty=a_0-8h\ge a_0/2$. At stage $j$, the inner reducibility
consumes $2h_j$ of angle width. The other $2h_j$ are left available
for applying the inverse and forming the next prepared operator. Define
\[
 b_j^{\rm ang}=a_{j-1}-2h_j,\qquad
 \gamma_j=\gamma(1+2^{-j}),\qquad
 M_j=\left\lceil h^{-1}2^{j+1}\right\rceil.
\]
The superscript distinguishes this angle width from the fixed spatial
coefficient width $b_0$.

\begin{proposition}[Incremental linear reducibility]\label{ir-theorem}
There are constants $c_*,C,\rho_*,\gamma_*>0$ depending on the fixed
reference and exponents such that the following holds. Suppose
\[
 0<\rho<\rho_*,\qquad 0<8\gamma\le\Gamma\le\gamma_*\rho.
\]
Let a sequence of prepared real Hamiltonian operators, in one fixed
normal coordinate system, be supplied in the form
\begin{equation}\label{ir-sequence}
 \mathcal L_j=\omega_*\cdot\partial_\theta+i\Lambda^B+iR_j,
 \qquad j=0,1,\ldots.
\end{equation}
Every $R_j$ obeys the same momentum and gauge matrix selection rules.
Initially it is defined on the full normalized action box, with
\[
 |e|^{\operatorname{Lip}(\lambda)}
 +|R_0|_{a_0,b_0}^{\operatorname{Lip}(\lambda)}\le r_0.
\]
At each later stage the difference $R_j-R_{j-1}$ need only be supplied
on the preceding Cantor set, analytic on the angle strip $a_{j-1}$,
and satisfying
\begin{equation}\label{ir-increment-hypothesis}
 |R_j-R_{j-1}|_{a_{j-1},b_0}^{\operatorname{Lip}(\lambda)}
 \le q_j,\qquad q_j\le q_*\exp\{1-(3/2)^j\}.
\end{equation}
Assume
\begin{equation}\label{ir-smallness}
 r_0+q_*\le c_*\gamma h^{p_*}.
\end{equation}
Then there exist nested compact sets $\mathcal C_j$ and selected real
symplectic transformations $\mathcal T_j$ such that
\[
 \mathcal T_j^{-1}\mathcal L_j\mathcal T_j
 =\omega_*\cdot\partial_\theta+i\Lambda_j^\infty
 \quad\text{on }\mathcal C_j.
\]
The transformation and its inverse are uniformly bounded in the
unitized weighted algebra on the strip $b_j^{\rm ang}$, and
\begin{align}
 |\mathcal T_j-\mathcal T_{j-1}|_{b_j^{\rm ang},b_0}^{\operatorname{Lip}(\lambda)}
 &\le C\frac{q_j}{\gamma h_j^{p_*}}
       \quad(j\ge1),\label{ir-T-increments}\\
 |\Lambda_j^\infty-\Lambda_{j-1}^\infty|_{\rm diag}^{\operatorname{Lip}(\lambda)}
 &\le Cq_j. \label{ir-frequency-increments}
\end{align}
The diagonal norm has weight $1$ on Schr\"odinger components and
$\langle\nu\rangle$ on wave components. The diagonal increments have
global real Lipschitz extensions. Their accumulated size relative to
the reference is at most $C(r_0+q_*)$.

All unrestricted first and selected second Melnikov inequalities hold
for $\Lambda_j^\infty$ on $\mathcal C_j$ with constant $\gamma_j$.
The intersection $\mathcal C_\infty$ satisfies
\begin{equation}\label{ir-measure}
 |[1,2]^d\setminus\mathcal C_\infty|
 \le C\left[\frac{\Gamma}{\rho}+\frac{\gamma}{\Gamma}
       +\left(\frac{\gamma}{\rho}\right)^{1/4}\right]
\end{equation}
in the block-reference case; omit the last term in the generic-speed
case. On each $\mathcal C_j$ the inverse obeys
\begin{equation}\label{ir-inverse}
 \|\mathcal L_j^{-1}f\|_{b_j^{\rm ang}-\sigma,b}^{\operatorname{Lip}(\lambda)}
 \le C\gamma^{-1}\sigma^{-(2\tau+1)}
             \|f\|_{b_j^{\rm ang},b}^{\operatorname{Lip}(\lambda)}
 \quad(0<b\le b_0),
\end{equation}
for $0<\sigma<\min\{b_j^{\rm ang},1\}$, uniformly in $j$.
Taking $\sigma=h_j$ leaves at least the angle width $a_j$.
The operators, diagonalizations and diagonal frequencies converge on
$\mathcal C_\infty$ on every fixed strip of width at most $a_\infty$;
their limits satisfy the corresponding conjugation and inverse
statements, with Melnikov constant $\gamma$.
\end{proposition}

The selected-forcing version needs only the weaker reciprocal-prime
arithmetic: replace unrestricted first conditions by selected first
conditions and restrict inverses to the equivariant forcing space.
The proof is otherwise identical.

\paragraph{Variant with spatial analytic-width losses.}
The same proposition holds with a nonincreasing sequence of available
spatial widths $\beta_0=b_0\ge\beta_1\ge\cdots\downarrow\beta_\infty>0$.
At stage $j\ge1$, measure \eqref{ir-increment-hypothesis} on
$(a_{j-1},\beta_j)$ and measure the new transformation on
$(b_j^{\rm ang},\beta_j)$. The previous transformation restricts from
$\beta_{j-1}$ to $\beta_j$ with no increase of norm. The inner
homological estimates and products consume no additional spatial
width, so the entire proof is unchanged. In \eqref{ir-inverse} use
$0<b\le\beta_j$, and take limits on spatial widths at most
$\beta_\infty$. The losses in the finite-preparation comparison
\eqref{cp:comparison} may therefore be allocated to any summable
spatial-width budget whose total is less than $b_0$. The fixed-$b_0$
version is not being used to assert a comparison without spatial loss.

\subsubsection{The threshold needed for a valid restart}
A literal restart of the earlier theorem is not sufficient. If the
previous diagonal has constant $\gamma_{j-1}$, a fresh inner sequence
$\gamma_j(1+2^{-n})$ starts at $2\gamma_j>\gamma_{j-1}$ and may
exclude old low-angle parameters even when the operator has not changed.
The inner thresholds at outer stage $j\ge1$ must instead be
\begin{equation}\label{ir-inner-thresholds}
 s_{j,n}=\gamma_j+(\gamma_{j-1}-\gamma_j)2^{-n},
 \qquad n=0,1,\ldots.
\end{equation}
They start exactly at $\gamma_{j-1}$ and decrease to $\gamma_j$.
Writing $g_j=\gamma_{j-1}-\gamma_j=\gamma2^{-j}$, their successive
gaps are $g_j2^{-n-1}$. The divisor lower bound remains at least
$\gamma$, so the homological inverse still costs only $\gamma^{-1}$.
However preservation of old inner cutoffs uses the smaller gap $g_j$,
and requires
\begin{equation}\label{ir-stagewise-smallness}
 q_j\le c\,g_j h_j^{p_*}.
\end{equation}
This is an extra factor $2^{-j}$ in the iteration margin, not an extra
inverse power of $\gamma$.

The superexponential hypothesis and \eqref{ir-smallness} imply
\eqref{ir-stagewise-smallness} for all $j$, after reducing $c_*$, since
\[
 \sup_{j\ge1}2^{j(p_*+1)}\exp\{1-(3/2)^j\}<\infty.
\]
They also give
\[
 \sum_{j\ge1}\frac{q_j}{\gamma h_j^{p_*}}
 \le C\frac{q_*}{\gamma h^{p_*}},\qquad
 \sum_{j\ge1}q_j\le Cq_*.
\]

\subsubsection{Conjugation, accumulated extensions and convergence}
First apply the initial linear theorem with final constant
$\gamma_0=2\gamma$ and inner strip-loss scale $h$. Its proof works
with any chosen scale at most one quarter of the available strip;
the special choice in its statement is not essential.
The hypothesis $8\gamma\le\Gamma$ meets its two-threshold requirement.
Using weight $2\gamma/\rho$ at this first application changes the
input norm by at most a factor two, absorbed in $c_*$. It produces
$\mathcal T_0$ and $\Lambda_0^\infty$, analytic on
$a_0-2h=b_0^{\rm ang}$, with the claimed initial estimates.
In the block case begin on the stronger fixed core guard
\eqref{ir-core-guard}, so the initial restriction already reserves
the error budget for all later updates.

At stage $j\ge1$, restrict to $\mathcal C_{j-1}$. Since the tangential
frequency is fixed, the exact identity is
\begin{equation}\label{ir-common-coordinate-identity}
 \mathcal T_{j-1}^{-1}\mathcal L_j\mathcal T_{j-1}
 =\omega_*\cdot\partial_\theta+i\Lambda_{j-1}^\infty+iE_j,
 \qquad
 E_j=\mathcal T_{j-1}^{-1}(R_j-R_{j-1})\mathcal T_{j-1}.
\end{equation}
There is no derivative of a new coordinate change in this difference:
both operators are expressed in the same coordinates and conjugated
by the same old transformation. Bootstrap the unitized norms of
$\mathcal T_{j-1}$ and its inverse by $2$. The algebra gives
$|E_j|^{\operatorname{Lip}(\lambda)}\le4q_j$ on the input strip
$a_{j-1}$.

Run the previous convergent inner scheme with initial remainder
$4q_j$, strip-loss sequence $h_j2^{-n}$, angle cutoffs
\[
 N_{j,n}=\left\lceil\lceil8/h_j\rceil\,3^n\right\rceil,
\]
and thresholds \eqref{ir-inner-thresholds}. The quadratic estimates
use the lower bound $\gamma$ as before. The estimates preserving old
inner cutoffs use
\[
 2\mathfrak r_{j,n}\le
      g_j2^{-n-1}\langle N_{j,n}\rangle^{-\tau};
\]
they follow from \eqref{ir-stagewise-smallness} by the same
superexponential-in-$n$ calculation as in
\eqref{ar-old-divisors}. Thus the inner scheme converges, loses only
$2h_j$ of angle width, and gives a relative transformation
$\mathcal U_j$ and a diagonal update satisfying
\[
 |\mathcal U_j-1|^{\operatorname{Lip}(\lambda)}
 +|\mathcal U_j^{-1}-1|^{\operatorname{Lip}(\lambda)}
 \le C\frac{q_j}{\gamma h_j^{p_*}},\qquad
 |\Lambda_j^\infty-\Lambda_{j-1}^\infty|_{\rm diag}^{\operatorname{Lip}(\lambda)}
 \le Cq_j.
\]
Set $\mathcal T_j=\mathcal T_{j-1}\mathcal U_j$.
The summable estimates close the unitized-norm bootstrap and prove
\eqref{ir-T-increments}--\eqref{ir-frequency-increments}.

At every inner step extend the independent real diagonal increments
by clipped scalar Lipschitz extension, copying their conjugate partners.
The sum of their global weighted norms is at most
$C(r_0+\sum_jq_j)\le C(r_0+q_*)$. In the original action variable,
the total Lipschitz error is at most $C(r_0+q_*)/\gamma$.
All ordinary reference transversality and fixed high-angle dominance
bounds therefore persist uniformly through both iteration indices.
The unmodified wave tail satisfies
$|\Omega^W_n-c|n||\le C\rho/|n|$ uniformly. No off-diagonal extensions
of $R_j$ outside its current Cantor domain are needed.

The transformation increments converge on the fixed interior strip
$a_\infty$; the frequency increments converge globally in their
weighted Lipschitz norm. On the final Cantor intersection the operator
differences converge on that strip by
\eqref{ir-increment-hypothesis}. Passing to the conjugation identities
on slightly smaller strips, using the bounded-commutator domain
argument, proves the limiting conjugation. The inverse bound
\eqref{ir-inverse} follows at every stage from the first Melnikov
constant at least $\gamma$ and the uniformly bounded transformations.
The limit has the same inverse bound.

\subsubsection{Only high angle indices can be newly excluded}
The limiting-vector set for $\omega_*,\omega_*\pm ck$ is fixed once.
In the block case, protect the finite reference core once with
\begin{equation}\label{ir-core-guard}
 |\Delta_D^B(\rho\xi)|
 \ge4\gamma+C_{\rm core}(r_0+q_*).
\end{equation}
The constant dominates the accumulated global frequency error and the
fixed tangential correction on this finite collection. Every core
divisor then remains at least $4\gamma$, and satisfies every inner
threshold at every stage. Its measure cost is at most
$C(\gamma/\rho)^{1/4}$ because $r_0+q_*\le c_*\gamma$.
There is no repeated finite-core exclusion.

At outer stage $j\ge1$, the initial diagonal is the preceding exact
diagonal. It satisfies all first and selected second conditions with
constant $\gamma_{j-1}=s_{j,0}$. The first inner cutoff therefore
imposes no new exclusion. Later inner steps preserve old cutoffs, so
they can exclude only indices larger than $N_{j,0}$. In particular
they cannot exclude $|\ell|_1\le M_{j-1}$, since
$M_{j-1}=\lceil h_j^{-1}\rceil<N_{j,0}$.

One can also check this from the cumulative diagonal increment:
the chosen smallness implies
\[
 Cq_j\le\tfrac12(\gamma_{j-1}-\gamma_j)
                     \langle M_{j-1}\rangle^{-\tau}.
\]
The zero initial update and this bound keep the protected outer indices
safe throughout the inner iteration. The factor $C$ includes both
normal-frequency changes in a second divisor. This direct check would
need a factor $\langle M_{j-1}\rangle^{-\tau-1}$ for a varying
tangential frequency; that case is not assumed here.

Within an outer stage, each angle index is newly tested in at most one
inner shell. The slab and counting estimates give
\[
 |\mathcal C_{j-1}\setminus\mathcal C_j|
 \le C\frac{\gamma}{\Gamma}
       \sum_{|\ell|_1>M_{j-1}}
          \langle\ell\rangle^{-(\tau+1-\tau_0)}
 \le C\frac{\gamma}{\Gamma}M_{j-1}^{-\kappa_*}.
\]
This is summable because $M_j$ grows geometrically. Adding the initial
linear exclusions, the single limiting-vector exclusion and the single
finite-core exclusion proves \eqref{ir-measure}. Finally
$\gamma_j\downarrow\gamma$ and uniform frequency convergence give the
limiting Melnikov inequalities on
$\mathcal C_\infty=\bigcap_j\mathcal C_j$.
This completes the proof of Proposition~\ref{ir-theorem}.

\section{The nonlinear iteration and Cantor family}
\label{ni:section}

We now combine the geometric inverse with the incremental
reducibility theorem. Each Newton step first produces an isotropic
approximate torus, then constructs its normal inverse, and finally
solves the linearized invariance equation. The small changes of the
normal operator allow the preceding diagonalization to be reused.
This is what makes the parameter exclusions summable along the
nonlinear iteration.

Fix $d\ge2$ and the prime-sublattice data with full first arithmetic.
Use the common finite preparation with the fixed weak order $L=12$.
The sparse offsets and large permitted translation are chosen for this
finite order. All constants below may depend on these fixed choices.
They are independent of the amplitude, the iteration index and the
parameters on the current Cantor set. Set
\[
 \rho=\varepsilon^2,\quad
 \gamma=\rho^{5/4}=\varepsilon^{5/2},\quad
 \Gamma=\rho^{9/8}=\varepsilon^{9/4},\quad
 \lambda=\gamma/\rho=\varepsilon^{1/2},
\]
\[
 \tau_0=2d+2,\qquad \tau=3d+3,\qquad
 \mu=2\tau+1=6d+7,\qquad p_*=\lceil2\tau+2\rceil,
\]
\[
 M_*=4\mu+48,\qquad N_*=5\mu+96,\qquad \nu_*=8\mu+100.
\]
The target frequency $\omega(\xi)=\nabla h_L(\rho\xi)$ is fixed
throughout the iteration. The action drift is solved together with
the embedding correction. It will vanish at the limiting torus.

\subsection{Norms, scales, and the convergence statement}
Write the scaled embedding and counterterm as
$x=(\vartheta,Y,Z,\kappa)$, with $i=(\varphi+\vartheta,Y,Z)$.
Use the joint analytic Wiener norm with $64$ coefficient weights,
and its weighted parameter norm $\|\cdot\|^\lambda$. The identity
angle map is not included in the norm of $\vartheta$.

The normal matrix algebra is used with the additional weight
$(1+|\ell|_1+|\nu-\nu'|)^{64}$ on its coefficient envelopes.
This weight is submultiplicative. The product proof for the weighted
algebra and the scalar homological division therefore remain valid,
with the same angle-loss exponent $\mu$ and constants depending on
the fixed weight. Such matrices act boundedly on the corresponding
vector $64$-jet norm. Consequently the KAM conjugacies preserve the fixed polynomial
weight of the embedding norm.

The inputs used below are the following already established estimates:
\begin{enumerate}
\item The scaled field jets and the seed defect are
\eqref{npu:field-jets} and \eqref{npu:initial-defect}. In particular
the nonlinear second derivative costs at most two analytic
derivatives and has coefficient $C_L\rho$, while
$e_0\le C_L\varepsilon^{L-1}=C_L\varepsilon^{11}$.
\item At an admissible approximate torus with its actual normal
inverse, the correction and right-inverse error satisfy
\eqref{ngi:T-bound}--\eqref{ngi:error-bound}, with the exponents
$M_*,N_*$ above and a total local width loss at most $16\delta$.
Both the chart defect and the original-to-isotropized defect error
are included.
\item For two isotropic embeddings the actual prepared normal
remainders and finite normal conjugacies satisfy
\eqref{npu:comparison} and \eqref{npu:conjugacy-comparison}, with
factor $C_L\rho\delta^{-48}$. Their operator spaces, reference
diagonal, momentum labels and frequency family are identical.
\item At the seed, the actual prepared normal remainder is
$r_0\le C_L\varepsilon^3$. The finite normal conjugacy and its inverse
have a fixed uniform $64$-jet bound on smaller fixed initial strips.
The full-forcing normal reducibility theorem and its incremental
version apply to this matrix algebra.
\end{enumerate}
All derivative losses in these inputs were fixed independently of
$L$. With $L=12$, the relevant amplitude scales are
\[
 e_0=O(\varepsilon^{11}),\qquad
 r_0=O(\varepsilon^3),\qquad
 \rho\gamma^{-2}=\varepsilon^{-3}.
\]
These scales will give a total embedding correction of order
$\varepsilon^8$ and normal-operator increments of order
$\varepsilon^{10}$.

\begin{theorem}[Convergence in the prepared coordinates]\label{ni:convergence}
For all sufficiently small $\varepsilon>0$, there is a compact set
$\mathcal C_\varepsilon\subset[1,2]^d$ satisfying
\[
 |[1,2]^d\setminus\mathcal C_\varepsilon|
       \le C_L\rho^{1/16},
\]
and a real analytic, equivariant, degree-one embedding
$i_\infty=(\varphi+\vartheta_\infty,Y_\infty,Z_\infty)$ of the
prepared Hamiltonian system, such that
\[
 \partial_\omega i_\infty=X_{\mathcal H_\varepsilon}(i_\infty).
\]
It is analytic on fixed positive angle and spatial strips. In the
scaled $64$-jet norm on those strips,
\begin{equation}\label{ni:limit-size}
 \|(\vartheta_\infty,Y_\infty,Z_\infty)\|^\lambda
       \le C_L\varepsilon^8.
\end{equation}
The embedding is isotropic and has positive actions. The limiting
action-drift counterterm is zero.
\end{theorem}

The rest of this section proves Theorem~\ref{ni:convergence}.
We first specify the domains of the successive operations, then
derive the defect and operator-increment bounds, and finally close
the parameter and domain estimates.

\subsection{Analytic widths}
Take positive working widths $a_0,b_0$, with the seed estimates
available on slightly larger fixed strips. Choose
\[
 \delta_*=\frac{\min\{a_0,b_0,1\}}{256},\qquad
 \delta_j=\delta_*2^{-j},
\]
\[
 a_j=a_0-32\sum_{h<j}\delta_h,\qquad
 b_j=b_0-32\sum_{h<j}\delta_h.
\]
Then $a_\infty=a_0-64\delta_*\ge3a_0/4$ and
$b_\infty=b_0-64\delta_*\ge3b_0/4$.
Below a width written as $s_j-c\delta_j$ means both
$(a_j-c\delta_j,b_j-c\delta_j)$. Put
$\widehat s_j=s_j+8\delta_j$.

The iterate and its defect will be controlled on $\widehat s_j$.
The operations at step $j$ use the following widths:
\begin{enumerate}
\item Isotropization from $\widehat s_j$ is controlled on
$s_j+6\delta_j$, using \eqref{ngi:isocorrection}.
\item The finite normal preparation and its comparisons are evaluated
on $s_j-2\delta_j$. For a comparison, the isotropic embeddings are
available on $s_j+2\delta_j$, and a loss $4\delta_j$ suffices.
\item The inner normal KAM iteration loses $2\delta_j$ in angle,
so its conjugacy and the actual normal inverse are available on
$s_j-4\delta_j$. It consumes no additional spatial width; restricting
to that width in both variables is harmless.
\item Apply the geometric inverse theorem with base width
$s_j-4\delta_j$ and local loss $\delta_j$. It supplies the correction
and the right-inverse residual on $s_j-20\delta_j$.
\item The nonlinear Taylor estimate is taken on
$s_j-22\delta_j$. This contains
$\widehat s_{j+1}=s_j-28\delta_j$, the next defect width.
The next base width is $s_{j+1}=s_j-32\delta_j$.
\end{enumerate}
The geometric construction therefore uses the normal inverse on
a strip where that inverse has already been constructed. Since the
Hodge formula is independent of the width used to estimate it, the
geometric and normal preparations use the same isotropic embedding.

Fix interior widths $a_\#,b_\#$ strictly below $a_\infty,b_\infty$,
with a fixed positive separation. The averaged Schur matrix is always
estimated there. Its estimate does not use the shrinking loss
$\delta_j$.

\subsection{Newton corrections and defect decay}
Let $x_0=0$, and write $E_j=\mathcal F(i_j,\kappa_j)$.
Choose $e_0=C_{\rm seed}\varepsilon^{11}$ to be an a priori
upper bound for the initial defect on the \emph{full} normalized
action box, before any parameter exclusion. For $j\ge1$ let
$e_j=\|E_j\|_{\widehat s_j,64}^{\lambda}$ on its current domain.
We use this a priori $e_0$ in every envelope below. In particular,
the bound $q_*$ in \eqref{ni:q-envelope} is fixed before the initial
finite-core exclusion is imposed.
The iterate $x_j$ is defined on the preceding parameter set
$\mathcal C_{j-1}$, with the initial set interpreted as the fixed
limiting-divisor and finite-core set. The construction at stage $j$
is as follows:
\begin{enumerate}
\item Form $i_j^\flat$ by the explicit Hodge isotropization and
check its action margin and low bounds.
\item Form its actual finite prepared normal operator
$\partial_\omega+i\Lambda^B+iR_j$ and its finite conjugacy
$\mathcal P_j$. At $j\ge1$, compare them with the previous
prepared operator and conjugacy.
\item Apply initial or incremental normal reducibility and restrict
to $\mathcal C_j\subset\mathcal C_{j-1}$. This gives the actual
normal inverse at $i_j^\flat$.
\item Use the effective Schur inverse and the geometric construction
to set
\[
 h_j=(\Delta i_j,\Delta\kappa_j)
       =-T_{i_j}E_j,\qquad x_{j+1}=x_j+h_j
       \quad\text{on }\mathcal C_j .
\]
\end{enumerate}
Restriction to a smaller parameter set never increases the weighted
Lipschitz norm. In particular estimates proved before a new exclusion
remain valid afterward.

Once the current admissibility and normal inverse have been established,
the local geometric estimates give
\begin{equation}\label{ni:correction}
 t_j:=\|h_j\|_{s_j-20\delta_j,64}^{\lambda}
 \le C_L\rho\gamma^{-2}\delta_j^{-M_*}e_j
 =C_L\varepsilon^{-3}\delta_j^{-M_*}e_j .
\end{equation}
The two right-inverse errors and the nonlinear Taylor remainder give
\begin{equation}\label{ni:quadratic}
 e_{j+1}\le C_L\varepsilon^{-6}\delta_j^{-\nu_*}e_j^2.
\end{equation}
Indeed the sharper geometric coefficient is
$\rho\gamma^{-3}=\varepsilon^{-11/2}$; the displayed weaker bound
also covers the nonlinear Taylor estimate. The target width
$\widehat s_{j+1}$ is narrower than the local residual widths just
specified.

Choose fixed constants
\[
 B=2^{\nu_*+2},\qquad
 K_\varepsilon=C_L\varepsilon^{-6}\delta_*^{-\nu_*},
 \qquad \alpha=K_\varepsilon B e_0,
\]
increasing $C_L$ once to dominate the constants in
\eqref{ni:quadratic}. For $\alpha\le1/4$, induction gives
\begin{equation}\label{ni:defect-envelope}
 e_j\le\frac{\alpha^{2^j}}{K_\varepsilon B^{j+1}}
       = e_0 B^{-j}\alpha^{2^j-1}.
\end{equation}
Substitution into \eqref{ni:quadratic} proves the first inequality at
$j+1$ exactly. Since $e_0=O_L(\varepsilon^{11})$,
$\alpha=O_L(\varepsilon^5)$ and the smallness holds for small amplitude.
Moreover $B$ dominates $2^{M_*}$, $2^{\mu+1}$ and
$2^{M_*+49}$.

Consequently
\begin{equation}\label{ni:sum-corrections}
 \sum_j t_j\le C_L\varepsilon^{-3}\delta_*^{-M_*}e_0
                  \le C_L\varepsilon^8 .
\end{equation}
The isotropization estimate gives
\begin{equation}\label{ni:iso-small}
 s_j^\flat:=
 \|i_j^\flat-i_j\|_{s_j+6\delta_j,64}^{\lambda}
 \le C_L\gamma^{-1}\delta_j^{-(\mu+1)}e_j,\qquad
 \sup_j s_j^\flat\le C_L\varepsilon^{17/2}.
\end{equation}
All these bounds are stronger than a scaled radius $c\varepsilon^2$.

\subsection{Changes of the prepared normal operator}
The normal operators are constructed at the isotropic embeddings,
so their comparison involves both the Newton and Hodge corrections. On the common comparison strip
$s_j+2\delta_j$, $j\ge1$, one has
\[
 \|i_j^\flat-i_{j-1}^\flat\|^\lambda
 \le t_{j-1}
   +C_L\gamma^{-1}\bigl[
       \delta_j^{-(\mu+1)}e_j+
       \delta_{j-1}^{-(\mu+1)}e_{j-1}\bigr].
\]
Both previous isotropization estimates are valid on that strip.
Since $\gamma\le\rho$, $\delta_j=\delta_{j-1}/2$,
$M_*>\mu+1$ and $e_j\le e_{j-1}$, this yields
\begin{equation}\label{ni:isotropic-increment}
 \|i_j^\flat-i_{j-1}^\flat\|_{s_j+2\delta_j,64}^{\lambda}
 \le C_L\rho\gamma^{-2}
       \delta_{j-1}^{-M_*}e_{j-1}.
\end{equation}
For the raw increment the required strip is available because
$s_j+2\delta_j=s_{j-1}-31\delta_{j-1}$ is narrower than the
correction width $s_{j-1}-20\delta_{j-1}$.

Apply the finite comparisons with loss $4\delta_j$. They give
\begin{align}
 |R_j-R_{j-1}|_{s_j-2\delta_j,\mathsf w,64}^{\lambda}
 &\le q_j,\label{ni:R-increment}\\
 |\mathcal P_j^{\pm1}-\mathcal P_{j-1}^{\pm1}|
       _{s_j-2\delta_j,\mathsf w,64}^{\lambda}
 &\le q_j,\label{ni:P-increment}\\
 q_j&\le C_L\rho^2\gamma^{-2}
       \delta_j^{-48}\delta_{j-1}^{-M_*}e_{j-1}.
       \label{ni:q-bound}
\end{align}
Increasing $C_L$ absorbs the two finite-map bounds.
Using \eqref{ni:defect-envelope} and the choice of $B$, there is a
fixed constant such that
\begin{equation}\label{ni:q-envelope}
 q_j\le q_*\exp\{1-(3/2)^j\},\qquad
 q_*=C_L\rho^2\gamma^{-2}
              \delta_*^{-(M_*+48)}e_0
       =O_L(\varepsilon^{10}).
\end{equation}
To verify the envelope explicitly, factor out $e_0$ in
\eqref{ni:q-bound}. The remaining geometric factor is bounded by a
constant times
$\alpha^{2^{j-1}-1}$, because
$B\ge2^{M_*+49}$. For $\alpha\le1/4$,
\[
 \sup_{j\ge1}
    (1/4)^{2^{j-1}-1}\exp\{(3/2)^j-1\}<\infty.
\]
This proves \eqref{ni:q-envelope} without an iteration-dependent
constant.

The high-jet norms of the finite normal conjugacies are now controlled
by telescoping from their seed values:
\[
 |\mathcal P_j^{\pm1}|_{\rm unital,64}^{\lambda}
 \le C_{L,0}+\sum_{h=1}^j q_h\le C_{L,0}+Cq_* .
\]
Every previous increment restricts to the narrower current strip.
The same telescoping estimate controls $R_j$ from $R_0$. In both
cases, summability compensates for the successive width losses in
the comparison estimates.

\subsection{Normal inverses and measure estimates}
For small amplitude,
\[
 \frac{r_0}{\gamma}=O_L(\varepsilon^{1/2}),\qquad
 \frac{q_*}{\gamma}=O_L(\varepsilon^{15/2}).
\]
Hence the initial and incremental linear smallness conditions hold
with the fixed initial strip scale $\delta_*$.
Use outer constants $\gamma_j=\gamma(1+2^{-j})$ and the
inner thresholds
\[
 s_{j,n}=\gamma_j+(\gamma_{j-1}-\gamma_j)2^{-n}
 \quad(j\ge1).
\]
At the first outer step use final constant $2\gamma$.
The requirement $8\gamma\le\Gamma$ holds for small $\rho$.
The superexponential envelope \eqref{ni:q-envelope} implies
$q_j\le c(\gamma_{j-1}-\gamma_j)\delta_j^{p_*}$
at every later stage after the amplitude is decreased once.
Thus the inner KAM cutoff stability is valid despite the decreasing
outer threshold.

The incremental proof applies to the available strips
$s_j-2\delta_j$, with inner loss scale $\delta_j$.
These strips decrease more than the minimal schedule in that theorem;
previous transformations are simply restricted before reuse.
The spatial widths also decrease by a summable amount, as permitted
by its spatial-width variant. All KAM conjugacies and inverses are
uniformly bounded in the jet-weighted matrix algebra. The globally
extended diagonal corrections have total weighted norm
$C_L(r_0+q_*)$.

The finite reference core is excluded once with margin
$4\gamma+C_{\rm core}(r_0+q_*)$; its cost is
$C_L(\gamma/\rho)^{1/4}$. The three limiting-vector conditions
for the fixed $\omega,\omega\pm ck$ are also imposed once.
At outer stage $j\ge1$ the first inner cutoff starts at the preceding
Melnikov constant and excludes nothing. Only
$|\ell|>\lceil\delta_j^{-1}\rceil$ can subsequently be excluded.
With $\kappa_*=\tau+1-\tau_0-d>0$, the new exclusion has measure at most
\[
 C_L\frac{\gamma}{\Gamma}
            \lceil\delta_j^{-1}\rceil^{-\kappa_*}.
\]
Summation of this geometric tail, together with the initial linear
exclusion, gives
\[
 |[1,2]^d\setminus\mathcal C_\varepsilon|
 \le C_L\left[
 \frac{\Gamma}{\rho}+\frac{\gamma}{\Gamma}
               +\left(\frac{\gamma}{\rho}\right)^{1/4}\right]
 \le C_L\rho^{1/16}.
\]
The finite-core estimate is thus paid only once.

The finite conjugacy bound just proved and the bounded KAM conjugacy
give the actual inverse at $i_j^\flat$, in its tube normal coordinates,
with
\[
 \|L_{N,j}^{-1}f\|_{a-\sigma,b-\sigma,64}^{\lambda}
 \le C_L\gamma^{-1}\sigma^{-\mu}\|f\|_{a,b,64}^{\lambda}.
\]
The inverses are compatible on overlapping analytic strips, since
they are conjugates of the same nonresonant Fourier multiplier.
Thus \eqref{ngi:normal-admissible} is supplied at this specific
iterate before its geometric approximate inverse is used.

\subsection{Closing the induction}
Here is the order of the quantitative choices. First fix the finite
preparation, reference constants, initial strips and seed high-jet
normal-conjugacy bound. Choose a bootstrap bound larger than twice
that seed bound for $\mathcal P_j^{\pm1}$ and a bound $2$ for the
incremental KAM conjugacies in the unitized algebra. These give a
fixed candidate constant for the actual normal inverse and hence for
the local geometric estimates. Then decrease $\varepsilon$ so that
all the following inequalities hold:
\begin{enumerate}
\item $\alpha\le1/4$;
\item $\sum_jt_j+\sup_j s_j^\flat<c\varepsilon^2$ with the
constant required for the positive action and tube domain;
\item $r_0+q_*$ satisfies the initial and incremental normal-KAM
smallness bounds, and $Cq_*<1$ closes the finite-conjugacy bound;
\item the fixed-interior Schur conditions
\eqref{ngi:schur-small} hold for $r=c\varepsilon^2$.
\end{enumerate}
Each requirement follows from a positive power of $\varepsilon$.
For the last one,
$b_r=C_L(\varepsilon^{11}+\rho r)=O_L(\varepsilon^4)$, so
\[
 \rho^{-1}\bigl[\rho(\rho+r)+\gamma^{-1}b_r^2\bigr]
       =O_L(\varepsilon^2+\varepsilon^{7/2})\longrightarrow0,
 \qquad \frac{b_r^2}{\rho\gamma}=O_L(\varepsilon^{7/2}).
\]
The smallest singular value of the fixed twist matrix is positive;
its possibly small size only changes the amplitude threshold.

Equation \eqref{ni:sum-corrections} controls the embedding on every
expanded strip $\widehat s_j$: every earlier correction was obtained
on a wider strip, since
$\widehat s_{j+1}=s_j-28\delta_j$ is inside its
$s_j-20\delta_j$ correction domain.
The jet norm controls $D\vartheta$ on the same strip, so
$\|D\vartheta_j\|<1/4$ and $D\Theta_j$ remains invertible there.
The action perturbation is smaller than a fixed fraction of the
positive normalized actions $\xi_i\ge1$.
The isotropic correction obeys the same strict margin by
\eqref{ni:iso-small}.
The underlying normalized parameter Lipschitz norms are bounded as
well: removing the weight costs only
$\lambda^{-1}=\varepsilon^{-1/2}$, whereas the embedding and
isotropization bounds are $O_L(\varepsilon^8)$ and
$O_L(\varepsilon^{17/2})$.
Thus every low-jet and domain requirement in the uniform preparation
and the geometric inverse is maintained.

This closes the induction in the required order. The preceding
Newton step controls the defect and the embedding. These bounds give
the isotropic correction and the new prepared operator. Incremental
reducibility then supplies the normal inverse, the fixed-interior
estimate supplies the Schur inverse, and the next Newton correction
is defined. Its quadratic defect bound gives the hypotheses at the
next stage.

\subsection{The limit and removal of the counterterm}
On $\mathcal C_\varepsilon=\bigcap_j\mathcal C_j$ the increments
converge in the weighted $64$-jet norm on the fixed limiting strips.
Their sum proves \eqref{ni:limit-size}, including the same bound for
$\kappa_\infty$ before its removal. The defect tends to zero
superexponentially. Continuity of the vector field on any slightly
smaller positive strip, using its two-derivative bound, gives
\[
 \mathcal F(i_\infty,\kappa_\infty)=0.
\]
Reality and equivariance hold at every defined step by the covariance
of the preparation and geometric inverse, so they pass to the limit.
The angle map remains a degree-one diffeomorphism on the real torus,
and the actions remain positive. Since
$\|i_j^\flat-i_j\|\to0$, the limit is isotropic as well.

Finally the counterterm vanishes. At an exact degree-one torus,
pairing the invariance equation with $\partial_j i_\infty$ yields
\[
 \sum_k\omega_k(i_\infty^*\Omega_0)_{kj}
 =\partial_j(\mathcal H_\varepsilon\circ i_\infty)
                   +\kappa_\infty\cdot\partial_j\Theta_\infty.
\]
The pulled-back two-form is exact and has zero average coefficient.
The first term on the right averages to zero, and
$\langle D\Theta_\infty\rangle=\mathrm{Id}$.
Therefore $\kappa_{\infty,j}=0$ for every $j$.
This proves Theorem~\ref{ni:convergence}.

The loss exponents depend on the fixed dimension through $\mu$,
whereas the powers $\varepsilon^{11}$, $\varepsilon^8$ and
$\varepsilon^{10}$ are independent of that dimension. Thus the same
choice $L=12$ works for every fixed finite $d\ge2$; only the amplitude
threshold and the fixed tangential set depend on $d$.

\section{Reconstruction of the solution and frequency rank}
\label{nl:reconstruction}

Theorem~\ref{ni:convergence} gives an exact invariant torus of the
prepared Hamiltonian, with vanishing auxiliary drift. We now undo the
finite canonical preparation and prove the assertions about the
physical density and the frequency module.

\subsection{Convergence through the finite canonical preparation}
The iteration gives, on fixed positive limiting strips,
\begin{equation}\label{nl:embedding-small}
 \|i_\infty-i_*\|^{\mathrm{Lip}(\rho^{1/4})}_{64}
     \le C\varepsilon^8,
 \qquad i_*=(\varphi,0,0).
\end{equation}
Thus the raw action correction is $O(\varepsilon^{10})$ and the raw
normal correction is $O(\varepsilon^9)$. Changing the tangential
angles or the scaled actions by $O(\varepsilon^8)$ changes the raw
tangential amplitudes by $O(\varepsilon^9)$. The conformal chart and
the common finite canonical map are analytic on a neighborhood
containing these tori with a fixed margin. Their composition therefore
maps the exact prepared invariant torus into an exact invariant torus
of $H_2+H_3$. The normal transformations used to prove invertibility
are linear analysis tools; they are not additional unaccounted
coordinate changes in this reconstruction.

All maps commute with the real involution, gauge rotations, and
spatial translations. The wave zero coordinate was removed at the
outset. These facts give the stated reality, periodicity, and zero-mean
conditions for the reconstructed fields. The analytic limit solves
the invariance equation on every slightly smaller strip; consequently
substitution of $\varphi=\omega t+\varphi^0$ gives a classical solution
for every real $t$. There is no finite-time continuation issue because
this expression defines the solution globally.

\subsection{The leading density is nonzero and nonstationary}
Only the global cubic preparation can contribute a quadratic physical
wave component at the seed. Its generator has one wave factor and
two Schr\"odinger factors. Evaluating its vector field at the seed
therefore produces only the angle--space labels
$(-e_i+e_j,k_i-k_j)$ with $i\ne j$. The other preparation maps and
the correction \eqref{nl:embedding-small} contribute terms of higher
amplitude degree. Write the resulting quadratic density as $N_2$.

Its coefficient is determined without a sign convention ambiguity
by the physical wave equation. With $r=k_i-k_j$ and
$\nu=k_i^2-k_j^2$, that equation at order $\varepsilon^2$ reads
\[
 (-\nu^2+c^2r^2)(N_2)_{ij}
           =-c^2r^2\rho\sqrt{\xi_i\xi_j}.
\]
The denominator is nonzero for the chosen distinct positive modes,
and hence
\[
 (N_2)_{ij}
    =\frac{c^2\rho\sqrt{\xi_i\xi_j}}{(k_i+k_j)^2-c^2}.
\]
Conjugate pairs make $N_2$ real. Analytic Taylor estimates for the
finite preparation give $N=N_2+O(\varepsilon^3)$ on a fixed smaller
strip. The leading Schr\"odinger field is likewise the stated $U_1$,
with an error at most $O(\varepsilon^2)$. In fact it is
$O(\varepsilon^3)$ here: the quadratic correction to $U$ from the
cubic flow vanishes at the normal-zero seed. These estimates also hold
for one normalized parameter difference with the fixed weight.

Since $\xi_i\in[1,2]$, every displayed leading density coefficient
is bounded away from zero after division by $\rho$, with a constant
depending only on the fixed modes and speed. The $O(\varepsilon^3)$
remainder cannot cancel it for small $\varepsilon$. Moreover
$\omega_i-\omega_j=k_i^2-k_j^2+O(\rho)\ne0$. Thus the corresponding
coefficient of $\partial_\omega N$ is nonzero, proving
$N_t\not\equiv0$. This proves \eqref{nl:n-expansion} as well as the
nonstationarity assertion.

\subsection{Frequency rank and the travelling-wave distinction}
The fixed limiting-divisor conditions imply
$\omega\cdot\ell\ne0$ for all $0\ne\ell\in\Z^d$. Therefore
the map $\ell\mapsto\omega\cdot\ell$ is injective. The $d$ surviving
Fourier coefficients of $U$ at $(-e_i,k_i)$ generate a rank-$d$
frequency module. The pair of fields has exactly that rank since all
its harmonics are integer combinations of $\omega$.

Gauge equivariance forces every density harmonic to satisfy
$\sum_i\ell_i=0$. The nonzero coefficients just found include all
$e_i-e_j$, which generate this rank-$(d-1)$ lattice. Hence the density
has rank exactly $d-1$, not merely at most $d-1$.

For $d=2$, write $\omega=\alpha\boldsymbol 1+v k$, which is possible
because $k_1\ne k_2$. The exact gauge and translation equivariances
then give
\[
 U(t,y)=e^{-i\alpha t}V(y-vt),\qquad N(t,y)=W(y-vt)
\]
for suitable periodic profiles. The density is periodic and
nonstationary, while the pair can have two rationally independent
frequencies. This construction does not prove existence of a
nontravelling two-angle family.

For $d\ge3$, a relative travelling solution of this form would have
all temporal frequencies in the module generated by $\alpha$ and
$v$, of rank at most two. The rank-$d$ conclusion rules this out.
Equivalently, three leading tangential modes would require the
distinct limiting slopes $k_i+k_j$ to coincide. Thus the higher
dimensional solutions are not a single travelling profile with one
gauge phase.

Finally apply \eqref{nl:rescale-physical}. It preserves reality and
zero means and multiplies the temporal frequency vector by the fixed
number $M^2$, which preserves its rational rank. Its fixed spatial and
amplitude factors preserve convergence to zero in every fixed Sobolev
norm. Together with the Cantor estimate from the coupled induction,
this completes the proof of Theorem~\ref{nl:existence}.

\appendix

\section{Exact symplectic identities for moving tori}

This section constructs the geometric reduction. Its inverse formula is
conditional on a normal inverse and an effective finite-dimensional twist;
neither condition is silently inferred from regularization.

\subsection{Conventions and the isotropy correction}
Use canonical coordinates $(\theta,y,z)\in\mathbb T^d\times\mathbb R^d
\times\mathcal H_N$, where $\mathcal H_N$ is the real normal Hilbert
space of complex Schr\"odinger and wave coordinates. Write
\[
 \Omega=\sum_{j=1}^d d\theta_j\wedge dy_j+\Omega_N,
 \qquad \Omega_N(v,w)=\langle v,Jw\rangle,
 \quad J^*=-J,\quad J^2=-\mathrm{Id}.
\]
The convention is $\iota_{X_H}\Omega=dH$; hence
$X_H=(H_y,-H_\theta,J\nabla_zH)$.
For the complex normal coordinates one may take the real inner product
$2\operatorname{Re}\int v\bar w\,dx/(2\pi)$ on each component and
$J=-i$. This matches the complex symplectic form
$i\,dz\wedge d\bar z$ and the canonical Zakharov equations.
A primitive is
\[
 \lambda=-y\cdot d\theta+\tfrac12\langle z,J\,dz\rangle,
 \qquad d\lambda=\Omega.
\]
The canonical angle--action chart for the selected Schr\"odinger modes is
$u_{k_j}=\sqrt{I_j+y_j}\,e^{-i\theta_j}$, with $I_j+y_j>0$.
This sign gives $i\,du_{k_j}\wedge d\overline{u_{k_j}}
=d\theta_j\wedge dy_j$.

Let
\[
 i_0(\varphi)=(\Theta(\varphi),Y(\varphi),Z(\varphi)),
 \quad \Theta(\varphi)=\varphi+\vartheta(\varphi),
 \quad M=D_\varphi\Theta,
\]
where $\|D\vartheta\|_{L^\infty}<1/2$ and $\Theta$ has degree one.
Assume sufficient regularity for the identities below. Set
\[
 E=\partial_\omega i_0-X_H(i_0),\qquad
 \alpha=i_0^*\lambda,\qquad B=i_0^*\Omega=d\alpha,
 \qquad B_{jk}=\Omega(\partial_j i_0,\partial_k i_0).
\]
The coefficients of $B$ have zero average, since $B$ is exact.
Define the one-form
$\beta_j=\Omega(E,\partial_j i_0)$.

\begin{lemma}[Defect-controlled isotropization]
Assume
$|\omega\cdot\ell|\ge\gamma\langle\ell\rangle^{-\tau}$ for all
$0\ne\ell\in\mathbb Z^d$.
With $\Delta_\varphi=\sum_k\partial_k^2$, define
\begin{equation}\label{geom:rho}
 \rho_j=\Delta_\varphi^{-1}\sum_k\partial_kB_{kj},\qquad
 Y_\delta=Y+M^{-T}\rho.
\end{equation}
The zero-average inverse is intended. Then
$i_\delta=(\Theta,Y_\delta,Z)$ is isotropic. The correction is controlled
by the invariance defect through one Diophantine inverse.
\end{lemma}
\begin{proof}
For the family $i_t(\varphi)=i_0(\varphi+t\omega)$, the derivative of
the pulled-back closed two-form gives
\[
 \partial_\omega B
 =d\bigl[\Omega(\partial_\omega i_0,Di_0\,\cdot)\bigr]
 =d\bigl[d(H\circ i_0)+\beta\bigr]=d\beta.
\]
Thus, on zero-average coefficients,
\begin{equation}\label{geom:cohomology}
 B=\partial_\omega^{-1}d\beta.
\end{equation}
The Hodge formula \eqref{geom:rho} satisfies $d\rho=B$ for an exact
two-form. Explicitly, on a nonzero Fourier index, if
$B_{jk}=i\ell_j\alpha_k-i\ell_k\alpha_j$, it gives
$\rho_j=\alpha_j-\ell_j(\ell\cdot\alpha)/|\ell|^2$; taking its
exterior derivative recovers $B$.
The change in the pulled-back primitive is exactly
$i_\delta^*\lambda-i_0^*\lambda=-\rho\cdot d\varphi$.
Consequently $i_\delta^*\Omega=B-d\rho=0$.
\end{proof}

Here are explicit safe tame bounds. For a fixed normal spatial Sobolev
level $r\ge0$, use $H^s_\varphi$ for finite-dimensional components and
$H^s_\varphi H_x^r$ for normal components, and denote their product norm
by $\|\cdot\|_{s,r}$. Let $s_0>d/2+1$ and
$\mathfrak I_0=(\vartheta,Y,Z)$. The Fourier multiplier
$\Delta^{-1}\operatorname{div}\,\partial_\omega^{-1}d$ has order
at most $\tau$, so
\begin{equation}\label{geom:rho-bound}
 \|\rho\|_{H^s_\varphi}
 \le C\gamma^{-1}\|\beta\|_{H^{s+\tau}_\varphi}.
\end{equation}
The finite-dimensional and Hilbert-valued product estimates give
\[
 \|\beta\|_{H^a_\varphi}
 \le C_a\bigl[
 \|E\|_{a,r}(1+\|\mathfrak I_0\|_{s_0+1,r})
 +\|E\|_{s_0,r}\|\mathfrak I_0\|_{a+1,r}\bigr].
\]
On a bounded low-regularity ball, multiplication by $M^{-T}$ is tame.
Enlarging the fixed low index if necessary, a sufficient bound is
\begin{equation}\label{geom:correction-bound}
 \|Y_\delta-Y\|_{H^s_\varphi}
 \le C_s\gamma^{-1}\bigl[
 \|E\|_{s+\tau,r}
 +\|\mathfrak I_0\|_{s+\tau+1,r}
                         \|E\|_{s_0+\tau,r}\bigr].
\end{equation}
The low-ball constant includes a bound for
$\|\mathfrak I_0\|_{s_0+\tau+1,r}$ and the inverse of $M$.
The correction is entirely in actions; it does not alter $Z$.
At amplitudes $I=\rho_*\xi$, positivity of the action chart requires,
in addition, $\|Y_\delta-Y\|_{L^\infty}\ll\rho_*$. This is a genuine
defect smallness condition, not an automatic consequence of geometry.

For varying frequency, the parameter estimate follows from
\[
 \left|\frac1{\omega\cdot\ell}
       -\frac1{\omega'\cdot\ell}\right|
 \le\gamma^{-2}|\omega-\omega'|
                        \langle\ell\rangle^{2\tau+1}.
\]
Thus an unweighted Lipschitz bound uses a possible $\gamma^{-2}$
factor and at most $2\tau+1$ cohomological derivatives; with the usual
$\gamma$-weighted Lipschitz norm and bounded frequency Lipschitz norm,
it can be written with a $\gamma^{-1}$ prefactor and this enlarged loss.
No uniform estimate as $\gamma\to0$ is claimed.

\subsection{An explicit symplectic tubular chart}
Define $C(\psi):\mathcal H_N\to\mathbb R^d$ by
\[
 C=-M^{-T}(D_\psi Z)^*J.
\]
The chart is
\begin{equation}\label{geom:G}
 G(\psi,\eta,w)=
 \left(\Theta(\psi),\;
 Y_\delta(\psi)+M(\psi)^{-T}\eta+C(\psi)w,\;
 Z(\psi)+w\right).
\end{equation}
It maps $(\psi,0,0)$ onto $i_\delta$. It is locally invertible:
first invert $\Theta$, then subtract $Z$, then solve the finite linear
action equation. It is defined on a tube small enough to remain inside
the positive action chart.

\begin{proposition}[Canonical tube and pullback identity]
The map \eqref{geom:G} is symplectic from
$d\psi\wedge d\eta+\Omega_N$ to $\Omega$.
\end{proposition}
\begin{proof}
Using $M^TC=-(DZ)^*J$ and the skew-adjointness of $J$, one computes
\[
 G^*\lambda
 =i_\delta^*\lambda-\eta\cdot d\psi
   +\tfrac12\langle w,J\,dw\rangle
   +\tfrac12 d\langle Z,Jw\rangle.
\]
The first term is closed by isotropy. Taking the exterior derivative
proves the assertion with the stated signs.
\end{proof}

The closed form $i_\delta^*\lambda$ may have nonzero periods.
Consequently the chart is symplectic, but the difference between its
pulled-back primitive and the standard primitive is exact only if
$[i_\delta^*\lambda]=0$ in $H^1(\mathbb T^d;\mathbb R)$.
No such vanishing is needed here.

This formula involves a finite number of angle derivatives and products.
For example,
\[
 \|Cw\|_{H^s_\psi}
 \le C_s\bigl(
 \|Z\|_{H^{s+1}_\psi L_x^2}\|w\|_{H^{s_0}_\psi L_x^2}
 +\|Z\|_{H^{s_0+1}_\psi L_x^2}\|w\|_{H^s_\psi L_x^2}
 +\|\vartheta\|_{H^{s+1}_\psi}
   \|Z\|_{H^{s_0+1}_\psi L_x^2}\|w\|_{H^{s_0}_\psi L_x^2}\bigr)
\]
on a bounded low norm. The derivatives $DG,D^2G$ and their inverse
coordinate derivatives satisfy the corresponding tame bounds obtained
by differentiating \eqref{geom:G}. There is no spatial differential
operator in $J$ in canonical Zakharov coordinates.

\subsection{The normal Hessian is a fixed compression plus finite rank}
Let $K=H\circ G$, and evaluate derivatives of $H$ at $i_\delta(\psi)$.
Because $G$ is affine in $(\eta,w)$ at fixed $\psi$,
\begin{equation}\label{geom:normal-hessian}
 K_{ww}
 =H_{zz}+H_{zy}C+C^*H_{yz}+C^*H_{yy}C.
\end{equation}
Thus the correction to $H_{zz}$ has spatial rank at most $2d$:
its range is contained in the span of the columns of $H_{zy}$ and
$C^*$. All terms together form a real self-adjoint Hessian correction.

In the unmodified Schr\"odinger action--angle chart, the normal physical
variables enter linearly. Therefore $H_{zz}$ is exactly the fixed
normal Fourier compression of the physical Hamiltonian Hessian at
the corresponding background. If a finite-coordinate weak normal-form
map has first been applied, the same conclusion holds modulo further
finite-rank terms. Indeed the derivative of that map is identity plus
finite rank and its second derivative depends on finitely many input
functionals. The Hessian chain rule proves the claim.

This last observation applies to finite-coordinate maps only. The global
cubic normal-form flow is infinite-dimensional; its Hessian cannot be
identified with the physical compression modulo finite rank. After that
flow, $H_{zz}$ in \eqref{geom:normal-hessian} is the actual prepared
Hamiltonian Hessian, controlled by the block-class proof in the common
preparation section. The rank-at-most-$2d$ correction created by the
tubular chart itself remains exactly as stated.

Smooth finite rank does not mean smoothing at no regularity cost. For
$Fh=\sum_a f_a\langle g_a,h\rangle_{L_x^2}$,
\[
 \|Fh\|_{H_x^{s+M}}
 \le\sum_a\|f_a\|_{H_x^{s+M}}
               \|g_a\|_{H_x^{-s_0}}\|h\|_{H_x^{s_0}}.
\]
Angle derivatives obey Leibniz estimates. In Zakharov, applying the
physical Hessian to a finite Fourier vector uses at most its second
spatial order and the half-order coupling; sufficiently high background
norms therefore control the displayed finite-rank coefficients. The
factors from differentiating $\sqrt{I_j+y_j}$ must be retained: constants
can contain negative powers of the minimal action. This reduction by
itself makes no amplitude-uniform inverse claim.

\subsection{Defect-dependent linearization and conditional inversion}
For $\mathcal F_H(i)=\partial_\omega i-X_H(i)$, canonicality gives
the exact covariance identity
\[
 \mathcal F_H(G\circ u)=DG(u)\mathcal F_K(u).
\]
At $u_*(\varphi)=(\varphi,0,0)$, differentiation yields
\begin{equation}\label{geom:linear-defect}
 D\mathcal F_H(i_\delta)DG(u_*)h
 =DG(u_*)D\mathcal F_K(u_*)h
   +D^2G(u_*)[h,e],\qquad e=\mathcal F_K(u_*).
\end{equation}
The last term is exactly proportional to the invariance defect. It
must not be discarded for an approximate torus.

Write the Taylor coefficients of $K$ at $(\psi,0,0)$ as
$K_{00},K_{10}=K_\eta,K_{01}=K_w,K_{20}=K_{\eta\eta}$,
$K_{11}=K_{w\eta},K_{02}=K_{ww}$. If
$e=(e_\theta,e_\eta,e_w)$, then
\[
 K_{10}=\omega-e_\theta,\qquad
 \partial_\psi K_{00}=e_\eta,\qquad K_{01}=Je_w.
\]
Consequently the linearization is the triangular operator
\begin{equation}\label{geom:triangular}
 \mathbb D
 \begin{pmatrix}\widehat\psi\\\widehat\eta\\\widehat w\end{pmatrix}
 =\begin{pmatrix}
 \partial_\omega\widehat\psi-K_{20}\widehat\eta-K_{11}^*\widehat w\\
 \partial_\omega\widehat\eta\\
 (\partial_\omega-JK_{02})\widehat w-JK_{11}\widehat\eta
 \end{pmatrix}
\end{equation}
plus a remainder whose coefficients are angle derivatives of $e$.
Explicitly that remainder is
\[
 \begin{pmatrix}
 D e_\theta\,\widehat\psi\\
 D e_\eta\,\widehat\psi-(D e_\theta)^T\widehat\eta
                              +(D(Je_w))^*\widehat w\\
 D e_w\,\widehat\psi
 \end{pmatrix}.
\]
This has ordinary tame product estimates with one derivative of the
defect. Combined with \eqref{geom:linear-defect}, it provides the
required geometric source of defect-proportional inverse errors.

Here is an explicit conditional inverse reduction. Suppose the real
normal operator $L_N=\partial_\omega-JK_{02}$ has an inverse on the
chosen normal function space. For $g=(g_\theta,g_\eta,g_w)$ with
$\langle g_\eta\rangle=0$, put
\[
 \eta^{\rm osc}=\partial_\omega^{-1}g_\eta,
 \quad W_0=L_N^{-1}(g_w+JK_{11}\eta^{\rm osc}),
 \quad W_c=L_N^{-1}JK_{11}.
\]
Here $W_c$ maps a constant vector into a normal function. Define
\begin{equation}\label{geom:effective-twist}
 \mathcal M=\left\langle K_{20}+K_{11}^*W_c\right\rangle.
\end{equation}
If $\mathcal M$ is invertible, then
\begin{align*}
 \eta_0&=-\mathcal M^{-1}
       \left\langle g_\theta+K_{20}\eta^{\rm osc}+K_{11}^*W_0\right\rangle,\\
 \widehat\eta&=\eta^{\rm osc}+\eta_0,\qquad
 \widehat w=W_0+W_c\eta_0,\\
 \widehat\psi&=\partial_\omega^{-1}
       (g_\theta+K_{20}\widehat\eta+K_{11}^*\widehat w)
\end{align*}
solves \eqref{geom:triangular}, with zero mean chosen for
$\widehat\psi$. The mean-zero condition in the final line follows
exactly from the definition of $\eta_0$.

General forcing is handled by a constant action-drift counterterm.
Use the globally defined vector field associated locally with
$H_\zeta=H+\zeta\cdot\theta$; the function $\zeta\cdot\theta$ itself
need not be single-valued. The pullback closed one-form
$d(H\circ i)+\zeta\cdot d\Theta$ has zero exterior derivative,
so the isotropization identity is unchanged. In the new coordinates
$K_\zeta=K+\zeta\cdot\Theta(\psi)$, and the linearized counterterm
enters the middle row of \eqref{geom:triangular} as $M^T\widehat\zeta$.
Since $\langle M\rangle=\mathrm{Id}$, the exact choices are
\[
 \widehat\zeta=\langle g_\eta\rangle,\qquad
 \eta^{\rm osc}=\partial_\omega^{-1}
       (g_\eta-M^T\widehat\zeta).
\]
The displayed formulas for $W_0,W_c,\eta_0,\widehat w,\widehat\psi$
then apply without a compatibility restriction on $g$.

The counterterm vanishes at an exact torus of degree one. Indeed, if
$\partial_\omega i=X_{H_\zeta}(i)$, pairing with $\partial_j i$ gives
\[
 \sum_k\omega_k B_{kj}
 =\partial_j(H\circ i)+\zeta\cdot\partial_j\Theta.
\]
All $B_{kj}$ have zero average because the pulled-back two-form is
exact, and the first term on the right also averages to zero.
Averaging therefore yields $\zeta_j=0$. This argument does not require
assuming isotropy of the exact torus in advance.

If $K_{02}$ is self-adjoint, $L_N^{-1}J$ is self-adjoint whenever the
inverse exists on compatible domains: $L_N=J(-J\partial_\omega-K_{02})$
and the operator in parentheses is self-adjoint on angle--space
$L^2$. Hence $\mathcal M$ is symmetric. Its invertibility nevertheless
requires a bound for the correction involving $L_N^{-1}$; the original
quartic twist alone is not sufficient.

Thus the moving-torus geometry and the algebraic approximate-inverse
reduction are explicit. The normal inverse, effective twist, and parameter conditions
appearing in this algebraic reduction are verified in the
nonlinear sections above.

\vspace{2em}
\noindent\rule{\linewidth}{0.4pt}
\vspace{8pt}

\begin{minipage}{\linewidth}
\textbf{Huining XUE}

College of Artificial Intelligence, Lishui University, 323000, Lishui, Zhejiang, China

Email: \href{mailto:xhn\_lsxy627@lsu.edu.cn}{xhn\_lsxy627@lsu.edu.cn}

%Funding: supported by the research initiation project of Lishui University(Grant No.QDZK112026001)\vspace{6pt}

\textbf{Xiaoping YUAN}

School of Mathematical Sciences, Fudan University
Shanghai, 200433, China

Email: \href{mailto:xpyuan@fudan.edu.cn}{xpyuan@fudan.edu.cn}

%Funding: supported by National Natural Science Foundation of China (Grant No.12371189)\vspace{6pt}

\textbf{Jing ZHANG}

Shanghai Key Laboratory of Pure Mathematics and Mathematical Practice, School of Mathematical Sciences, East China
Normal University, Shanghai 200241, China

Email: \href{mailto:jzhang@math.ecnu.edu.cn }{jzhang@math.ecnu.edu.cn }

%Funding: supported by National Natural Science Foundation of China (Grant No.12671203) and Guangdong Basic and Applied Basic Research Foundation (Grant No. 2026A1515012159)

\end{minipage}

\end{document}